\documentclass[11pt]{amsart}

\usepackage{amscd, amsfonts, amsmath, amssymb, amsthm, mathrsfs, appendix, enumerate, graphicx, epsfig, float, graphicx, hyperref, pdfpages, tikz, mathtools, comment, tikz-cd, epstopdf, xcolor, multicol}
\usepackage[all,cmtip]{xy}
\usepackage{dynkin-diagrams}
\usetikzlibrary{shapes,shadows,arrows,trees}

\makeatletter
\@namedef{subjclassname@2020}{Mathematics Subject Classification \textup{2020}}

\newsavebox{\@brx}
\newcommand{\llangle}[1][]{\savebox{\@brx}{\(\m@th{#1\langle}\)}%
  \mathopen{\copy\@brx\kern-0.5\wd\@brx\usebox{\@brx}}}
\newcommand{\rrangle}[1][]{\savebox{\@brx}{\(\m@th{#1\rangle}\)}%
  \mathclose{\copy\@brx\kern-0.5\wd\@brx\usebox{\@brx}}}

\newtheorem{theorem}[equation]{Theorem}
\newtheorem{corollary}[equation]{Corollary}
\newtheorem{lemma}[equation]{Lemma}
\newtheorem{proposition}[equation]{Proposition}
\newtheorem{definition}[equation]{Definition}

\newtheorem{remark}[equation]{Remark}
\numberwithin{equation}{section}
\newtheorem*{theoremintro}{Theorem}
\newtheorem{assumption}[equation]{Assumption}

\newcommand{\Aut}{\operatorname{Aut}}

\newcommand{\Inn}{\operatorname{Inn}}
\newcommand{\Out}{\operatorname{Out}}

\DeclareRobustCommand{\A}{\mathcal{A}}
\DeclareRobustCommand{\B}{\mathcal{B}}
\DeclareRobustCommand{\D}{\mathcal{D}}
\DeclareRobustCommand{\E}{\mathcal{E}}

\newcommand{\GL}{\operatorname{GL}}
\newcommand{\SL}{\operatorname{SL}}

\newcommand{\Prod}{\operatorname{Prod}}
\newcommand{\SK}{\mathcal{S}_K}
\newcommand{\Sk}{\mathcal{S}_K} 

\newcommand{\TS}{\tilde{S}}

\newcommand{\id}{\mathrm{id}}

\begin{document}

\title{Automorphisms of virtual Artin groups of spherical type}

\author{Pravin Kumar}
\email{pravin444enaj@gmail.com}
\address{Beijing Institute of Mathematical Sciences and Applications, Beijing 101408, China.}

\author{Mahender Singh}
\email{mahender@iisermohali.ac.in}
\address{Department of Mathematical Sciences, Indian Institute of Science Education and Research (IISER) Mohali, Sector 81,  S. A. S. Nagar, P. O. Manauli, Punjab 140306, India.}


\begin{abstract}
Virtual Artin groups $VA[\Gamma]$ extend the virtual braid groups from type $\mathcal{A}_n$ to arbitrary Coxeter graphs $\Gamma$, and decompose as semidirect products $KVA[\Gamma]\rtimes W[\Gamma]$, where $W[\Gamma]$ is the corresponding Coxeter group and $KVA[\Gamma]$ is an Artin group whose standard generators are indexed by the root system of $\Gamma$. We develop a fixed-point and twisted fixed-point calculus for the action of reflections of $W[\Gamma]$ on $KVA[\Gamma]$. As a first application, we prove that for spherical $\Gamma$, every embedding of $W[\Gamma]$ into $VA[\Gamma]$ is standard up to conjugation and an automorphism of $W[\Gamma]$. We then prove that $\Out(VA[\Gamma])\cong\mathbb{Z}_2\times\Aut(\Gamma)$ for $\Gamma$ of type $\B_n$, $\D_n$ $(n\ge5)$, $\E_6$, $\E_7$ or $\E_8$. Next, we show that the twisted virtual braid group $TVB_n$ embeds in $VA[\B_n]$ as a retract, and deduce that $\Out(TVB_n)\cong\mathbb{Z}_2$ for $n\ge5$, in contrast with $\Out(VB_n)\cong\mathbb{Z}_2\times\mathbb{Z}_2$. As further consequences, we show that $TVB_n$ has trivial centre and solvable word problem, and that its kure and pure subgroups are characteristic.
\end{abstract}

\maketitle

\section{Introduction}
Virtual knot theory, introduced by Kauffman \cite{MR1721925}, is a generalisation of classical knot theory which studies knot diagrams in the plane having, besides the classical crossings, virtual crossings. These virtual crossings are artefacts of drawing on the plane a diagram that actually lives on an orientable surface of positive genus. Equivalently, virtual links are stable equivalence classes of links in thickened closed orientable surfaces. The braid-theoretic counterparts of virtual links are the virtual braid groups $VB_n$, which are generated by the classical generators $\sigma_1,\dots,\sigma_{n-1}$ of the Artin braid group $B_n$ together with the virtual generators $\rho_1,\dots,\rho_{n-1}$, which generate a copy of the symmetric group $S_n$. Further, analogues of the Alexander and the Markov theorems relate virtual braids and virtual links \cite{MR2351010}.
\par

Bellingeri, Paris, and Thiel \cite{MR4753773} observed that the standard presentation of $VB_n$ is assembled from the presentation of the Artin group of type $\mathcal{A}_{n-1}$, the presentation of the Coxeter group of type $\mathcal{A}_{n-1}$, and mixed relations mimicking the action of $S_n$ on its root system. Motivated by this observation, they introduced the virtual Artin group $VA[\Gamma]$ associated with any Coxeter graph $\Gamma$. They proved that $VA[\Gamma]=KVA[\Gamma]\rtimes W[\Gamma]$, where the subgroup $KVA[\Gamma]$ is itself an Artin group whose standard generators $\delta_\beta$ are indexed by the root system $\Phi[\Gamma]$. They also proved that the centre of $VA[\Gamma]$ is trivial for every $\Gamma$, and that for $\Gamma$ spherical $KVA[\Gamma]$ satisfies the $K(\pi,1)$-conjecture and is torsion-free \cite[Theorem 3.3, Corollary 3.4, Theorem 6.3, Corollary 6.5]{MR4753773}. Since then, virtual Artin groups have received considerable attention. For instance, their decomposability \cite{MR5059913}, parabolic subgroups and word problem \cite{GGP}, and linear representations, crystallographic quotients and twisted conjugacy \cite{DKNS} have been investigated. Further, finite subgroups of virtual Artin groups with locally reducible defining graphs have been classified in \cite{GM} using a Deligne-type complex.
\par
Bourgoin \cite{MR2443243} generalised virtual knot theory by allowing the surface to be non-orientable. A twisted link is a stable equivalence class of links in oriented three-manifolds that are $I$-bundles over closed, not necessarily orientable, surfaces. Diagrammatically, a twisted link diagram is a virtual link diagram decorated with bars, short arcs transverse to the diagram that record the passage of the link through an orientation-reversing loop of the surface, and the equivalence is generated by the classical, the virtual and three additional twisted Reidemeister moves. Twisted links contain the virtual links and Drobotukhina's links in the projective space, and they carry a twisted Jones polynomial and a twisted knot group \cite{MR2443243}. Recently, the braid groups corresponding to twisted links have been introduced in \cite{MR4812005}. A twisted virtual braid on $n$ strands is a virtual braid diagram whose strands may carry bars. The twisted virtual braids form a group $TVB_n$, which is generated by the classical crossings $\sigma_i$, the virtual crossings $\rho_i$ and the bars $r_j$ on the $j$-th strand. Every twisted link is the closure of a twisted virtual braid, with an analogue of Markov's theorem describing when two closures are equivalent \cite{MR4812005}. Algebraically, the bars generate an elementary abelian group $(\mathbb{Z}_2)^n$ which is permuted by the virtual crossings, so that $\langle \rho_i, r_j\rangle$ is the Coxeter group $W[\B_n]$ of type $\B_n$. Further, the structure of $TVB_n$ and some of its subgroups has been investigated in \cite{MR4926128}.
\par

Except for the case of virtual braid groups, the automorphism groups of virtual Artin groups have not yet been determined. Gavazzi \cite{MR5059913} showed that $\Aut(VA[\Gamma])$ is, up to finite index, the product of the automorphism groups of the virtual Artin groups of the connected components of $\Gamma$, which reduces the problem to the case of connected graphs. Bellingeri and Paris \cite{MR4117062} determined the automorphisms of virtual braid groups and proved that $\Out(VB_n)\cong \mathbb{Z}_2\times\mathbb{Z}_2$ for $n\ge 5$. Their approach relies on a careful analysis of the fixed points and the twisted fixed points of transpositions acting on the Artin group $KVA[\mathcal{A}_{n-1}]$, together with Bass--Serre theory for amalgamated free products. The purpose of this paper is to extend this approach to virtual Artin groups of spherical type and twisted virtual braid groups.
\smallskip

The layout of the paper is as follows. In Section~\ref{sec:prelim}, we recall the necessary background on Coxeter groups, root systems and virtual Artin groups. In Section~\ref{sec:technical}, we prove that the technical lemmas of \cite{MR4117062} hold for an arbitrary Coxeter graph $\Gamma$ and an arbitrary reflection $r_\alpha$ with $\alpha\in\Phi[\Gamma]$, rather than only for the simple reflections (Lemmas~\ref{TL1}, \ref{TL2} and \ref{TL3}; the last two under the hypothesis that $KVA[\Gamma]$ is torsion-free). Using these results, in Section~\ref{sec:sections}, we prove that, for every spherical Coxeter graph $\Gamma$, every section of $\pi_K$ is conjugate to the standard one (more generally, this holds whenever $\Gamma$ satisfies Assumption~\ref{ass1} and $KVA[\Gamma]$ is torsion-free, for instance for every connected affine $\Gamma$ other than $\tilde{\mathcal{A}}_n$; see Corollary~\ref{cor:affine}).

\begin{theoremintro}[Theorem~\ref{ML1} and Corollary~\ref{rmk:injtsn}]
Let $\Gamma$ be a spherical Coxeter graph and let $\phi:W[\Gamma]\to VA[\Gamma]$ be an injective homomorphism. Then there exist $g\in VA[\Gamma]$ and $\psi\in\Aut(W[\Gamma])$ such that $\phi=c_g\circ\iota_W\circ\psi$, where $c_g$ is the inner automorphism of $VA[\Gamma]$ induced by $g$.
\end{theoremintro}

If each connected component of $\Gamma$ has at most two vertices, then $\Gamma$ is locally reducible in the sense of \cite{GM}. In this case, the preceding theorem also follows from \cite[Theorem D]{GM}, which asserts that every finite subgroup of $VA[\Gamma]$ is conjugate into $\iota_W(W[\Gamma])$. We note that spherical graphs having a component of rank at least $3$, such as $\mathcal{A}_n$ and $\B_n$ for $n\geq 3$, are not locally reducible, and hence the preceding theorem is not covered by \cite[Theorem D]{GM} for such graphs. As our main application, we determine the automorphisms of the virtual Artin groups of spherical type.

\begin{theoremintro}[Theorem~\ref{thm:outer-spherical}]
Let $\Gamma$ be one of $\B_n$ $(n\ge5)$, $\D_n$ $(n\ge 5)$, $\E_6$, $\E_7$, $\E_8$. Then $\Out(VA[\Gamma])\cong\mathbb{Z}_2\times\Aut(\Gamma)$, where the factor $\mathbb{Z}_2$ is generated by the class of the mirror involution $\zeta_\Gamma$ given by $\zeta_\Gamma(\sigma_s)=\sigma_s^{-1}$ and $\zeta_\Gamma(\tau_s)=\tau_s$ for $s\in S$, and $\Aut(\Gamma)$ acts by permuting the generators. In particular, for $n\geq5$, $\Out(VA[\B_n])\cong\mathbb{Z}_2$, generated by the class of $\zeta_{\B_n}$.
\end{theoremintro}

Since $VA[\Gamma]$ has trivial centre \cite[Corollary 3.4]{MR4753773}, we deduce that 
$$
\Aut(VA[\Gamma]) \cong \Inn(VA[\Gamma]) \rtimes \mathrm{Out}(VA[\Gamma])\cong  VA[\Gamma] \rtimes \big(\mathbb{Z}_2\times\mathrm{Aut}(\Gamma) \big)
$$
where $\Gamma$ is one of $\B_n$ $(n\geq5)$, $\D_n$ $(n\geq5)$, $\E_6$, $\E_7$ and $\E_8$ (Theorem \ref{thm:auto-spherical}). Next, we establish the following relationship between twisted virtual braid groups $TVB_n$ and virtual Artin groups $VA[\B_n]$ of type $\B_n$.

\begin{theoremintro}[Theorem~\ref{prop:tvbnvabn} and Proposition~\ref{prop:ktvbn}]
For each $n\ge 2$, the assignment $\sigma_i\mapsto\sigma_i$, $\rho_i\mapsto\tau_i$ $(1\le i\le n-1)$, $r_n\mapsto \tau_n$ extends to an injective homomorphism $TVB_n\hookrightarrow VA[\B_n]$ whose image is a retract of $VA[\B_n]$. Under this embedding $KTVB_n$ is identified with the standard parabolic subgroup of the Artin group $KVA[\B_n]$ generated by the $\delta_\beta$ with $\beta$ a long root. In particular, $KTVB_n$ is a torsion-free Artin group and $TVB_n$ is virtually torsion-free.
\end{theoremintro}

Using this identification, we adapt the proof of Theorem~\ref{thm:outer-spherical} to $TVB_n$ and obtain the following result.

\begin{theoremintro}[Theorem~\ref{thm:TVBn-outer} and Corollary~\ref{cor:Aut}]
For each $n\ge 5$, we have $\Out(TVB_n)\cong\mathbb{Z}_2$, generated by the class of the automorphism $\sigma_i\mapsto\sigma_i^{-1}$, $\rho_i\mapsto\rho_i$ and $r_j\mapsto r_j$. Moreover, $\Aut(TVB_n)\cong TVB_n\rtimes\mathbb{Z}_2$.
\end{theoremintro}

It is worth noting that, geometrically, the non-trivial outer automorphism of $TVB_n$ is the mirror image which switches all the classical crossings. As consequences, we obtain the following results on centres and characteristic subgroups.

\begin{theoremintro}[Proposition~\ref{prop:centre} and Corollaries~\ref{corollary charVA} and~\ref{cor:Aut}]
The following assertions hold:
\begin{enumerate}
\item For each $n\geq 2$, the centre of $TVB_n$ is trivial.
\item If $\Gamma$ is one of $\B_n$ $(n\geq5)$, $\D_n$ $(n\geq5)$, $\E_6$, $\E_7$, $\E_8$, then the subgroups $KVA[\Gamma]$ and $PVA[\Gamma]$ are characteristic in $VA[\Gamma]$. 
\item For each $n\ge 5$, $KTVB_n$ and $TVB_n\cap PVA[\B_n]$ (by identifying $TVB_n$ with its image in $VA[\B_n]$) are characteristic in $TVB_n$.
\end{enumerate}
\end{theoremintro}
\medskip

\section{Preliminaries}\label{sec:prelim}
A {\it Coxeter matrix} on a countable set $S$ is a symmetric  matrix $(m_{s,t})_{s,t\in S}$ with entries $m_{s,t} \in \mathbb{N} \cup\{\infty\}$ satisfying $m_{s,s}=1$ for all $s\in S$ and $m_{s,t}=m_{t,s}\ge2$ for all $s,t\in S$ with $s\neq t$. Each such matrix can be represented by its {\it Coxeter graph} $\Gamma$, which is the labelled simple graph with vertex set $S$ in which two vertices $s,t \in S$ are joined by an edge if $m_{s,t}\ge3$, and such an edge is labelled with $m_{s,t}$ if $m_{s,t}\ge 4$.
\par

Given elements $x,y$ of a group $G$ and an integer $m\ge1$,  we denote by $\text{Prod}_{R}(x,y,m)$ the word $\cdots yxy$ of length $m$ and by $\text{Prod}_{L}(x,y,m)$ the word $ xyx \cdots$ of length $m$.  Let $\Gamma$ be a Coxeter graph and $(m_{s,t})_{s,t\in S}$ be its Coxeter matrix.  Then, the {\it Artin group} $A[\Gamma]$ associated with $\Gamma$ is the group defined by the presentation
$$
A[\Gamma]=\Bigg\langle S ~\mid~ \text{Prod}_{R}(t,s,m_{s,t})=\text{Prod}_{R}(s,t,m_{s,t})~\text{for all}~s,t\in S~\text{with}~s\neq t~\text{and}~m_{s,t}<\infty \Bigg\rangle.
$$
Further, the {\it Coxeter group} $W[\Gamma]$ associated with $\Gamma$ is the quotient of $A[\Gamma]$ defined by the presentation
\begin{eqnarray*}
W[\Gamma] &=& \Bigg\langle S ~\mid~\text{Prod}_{R}(t,s,m_{s,t})=\text{Prod}_{R}(s,t,m_{s,t})~\text{for all}~s,t\in S~\text{with}~s\neq t~\text{and}~m_{s,t}<\infty, \\
&&  s^2=1~\text{for all}~s\in S~ \Bigg\rangle.
\end{eqnarray*}
Observe that the standard presentation of the virtual braid group $VB_n$ combines the standard presentation of the Artin braid group $B_n$ with that of the  symmetric group $S_n$, along with mixed relations that imitate the action of $S_n$ on its root system. Using this observation, Bellingeri, Paris, and Thiel introduced in \cite{MR4753773} the virtual Artin group $VA[\Gamma]$ associated with a Coxeter graph $\Gamma$.

\begin{definition}\label{def_virtual_artin_group}
Let $\Gamma$ be a Coxeter graph  with Coxeter matrix $(m_{s,t})_{s,t\in S}$. Let $\mathcal{S}=\{\sigma_s\mid s\in S\}$ and $\mathcal{T}=\{\tau_s\mid s\in S\}$ be two sets that are in one-to-one correspondence with $S$. The {\it virtual Artin group} $\text{VA}[\Gamma]$ associated with $\Gamma$ is the group defined by the presentation with generating set $\mathcal{S}\sqcup \mathcal{T}$ and defining relations:
\begin{enumerate}
\item $\text{Prod}_{R}(\sigma_t,\sigma_s,m_{s,t})=\text{Prod}_{R}(\sigma_s,\sigma_t,m_{s,t})$ for all $s,t\in S$ with $s\neq t$ and $m_{s,t} < \infty$,
\item $\text{Prod}_{R}(\tau_t,\tau_s,m_{s,t})=\text{Prod}_{R}(\tau_s,\tau_t,m_{s,t})$ for all $s,t\in S$ with $s\neq t$ and $m_{s,t} < \infty$, and $\tau_s^2=1$ for all $s\in S$,
\item $\text{Prod}_{R}(\tau_s,\tau_t,m_{s,t}-1)\sigma_s=\sigma_{u}\text{Prod}_{R}(\tau_s,\tau_t,m_{s,t}-1)$, where $u=s $ if $m_{s,t}$ is even and $u=t $ if $m_{s,t}$ is odd, for all $s,t\in S$ with $s\neq t$ and $m_{s,t} < \infty$.
\end{enumerate}
\end{definition}

For simplicity of notation, we will occasionally write $A[S]$, $W[S]$ and $VA[S]$ to denote  $A[\Gamma]$, $W[\Gamma]$ and $VA[\Gamma]$, respectively. We use the notation $VB_n$ and $VA[\mathcal{A}_{n-1}]$ interchangeably for the virtual braid group on $n$ strands.
\par

Let $\Pi=\{\alpha_s\mid s\in S\}$ be a set in one-to-one correspondence with $S$, whose elements we refer to  as {\it simple roots}. Let $V$ be the real vector space having $\Pi$ as its basis. Let $\langle\cdot,\cdot\rangle:V\times V\to \mathbb{R}$ be the symmetric bilinear form defined on the basis by
$$
\langle \alpha_s,\alpha_t\rangle=\left\{\begin{array}{ll}
-2\cos(\pi/m_{s,t})&\text{if}~m_{s,t}<\infty,\\
-2&\text{if}~m_{s,t}=\infty.
\end{array}\right.
$$
This gives a faithful linear representation $$\rho: W[\Gamma]\hookrightarrow\GL(V),$$ called the {\it Tits representation} of $W[\Gamma]$, defined by
$$
\rho(s)(v)=v-\langle v,\alpha_s\rangle\alpha_s
$$
for $v\in V$ and $s\in S$. A direct check shows that 
$$\langle \beta, \gamma \rangle = \langle \rho(w)(\beta), \rho(w)(\gamma) \rangle$$
 for all $\beta, \gamma \in V$ and $w \in W[\Gamma]$. The set $\Phi[\Gamma]=\{\rho(w)(\alpha_s)\mid s\in S\text{ and }w\in W[\Gamma]\}$ is called the {\it root system} of $\Gamma$.  It is known that $\Phi[\Gamma]$ is finite if and only if $W[\Gamma]$ is finite (see \cite[\S 5.4]{MR1066460} and \cite{MR0647210}).   
 We say that $\Gamma$ or $A[\Gamma]$ or $W[\Gamma]$ or $VA[\Gamma]$ is {\it spherical} if the Coxeter group  $W[\Gamma]$ is finite. Further, it is called  {\it right-angled} if for each $s \ne t$, we have $m_{s, t}=2$ or $\infty$. 
\par

For each $\beta\in\Phi[\Gamma]$, let $r_\beta:V\to V$ be the linear reflection defined by $$r_\beta(v)=v-\langle v,\beta\rangle\beta$$
for all $v \in V$. By definition, we have $r_{\alpha_s}=\rho(s)$ and
$r_\beta=r_{-\beta}$ for all $s\in S$ and $\beta\in\Phi[\Gamma]$.  If $s\in S$ and $w\in W[\Gamma]$ are such that $\beta= \rho(w)(\alpha_s)$, then $r_\beta= \rho(wsw^{-1})$. Since $\rho$ is faithful, we sometimes identify $r_\beta$ with an element of $W[\Gamma]$ for each $\beta\in\Phi[\Gamma]$. 
\par

Let $\Gamma$ be a Coxeter graph  with Coxeter matrix $(m_{s,t})_{s,t\in S}$. There are two natural surjective group homomorphisms $\pi_K: \mathrm{VA}[\Gamma] \rightarrow W[\Gamma]$ and  $\pi_P: \mathrm{VA}[\Gamma] \rightarrow W[\Gamma]$ given by 
$$\pi_K(\sigma_s) =1, \quad \text{ } \quad   \pi_K(\tau_s)= s \quad \text{ and } \quad \pi_P(\sigma_s) = \pi_P(\tau_s)= s$$ 
for all $s \in S.$

 The kernel $KVA[\Gamma]$  of $\pi_K$ is called the {\it kure virtual Artin group} and the kernel $PVA[\Gamma]$  of $\pi_P$ is called the {\it pure virtual Artin group}. Both $\pi_K$ and $\pi_P$ admit the section $\iota_W: W[\Gamma] \rightarrow \mathrm{VA}[\Gamma]$ given by $\iota_W(s)=\tau_s$ for all $s \in S$. Hence, we have the semidirect product decomposition 
\begin{equation}\label{decomposition of VA Gamma}
\mathrm{VA}[\Gamma]=\mathrm{KVA}[\Gamma] \rtimes W[\Gamma] \quad \text{ and } \quad \mathrm{VA}[\Gamma]=\mathrm{PVA}[\Gamma] \rtimes W[\Gamma].
\end{equation}
 We denote the usual action of $W[\Gamma]$ on $KVA[\Gamma]$ by 
\begin{equation}\label{conjugation action of coxeter group}
w\cdot g=\iota_W(w)\,g\,\iota_W(w)^{-1}
\end{equation}
 for $w\in W[\Gamma]$ and $g\in KVA[\Gamma]$.
\par 
Define a new Coxeter matrix $\widehat M=(\widehat m_{\beta,\gamma})_{\beta,\gamma\in\Phi[\Gamma]}$ as follows:
\begin{itemize}
\item[(a)] $\widehat m_{\beta,\beta}=1$ for all $\beta\in\Phi[\Gamma]$.
\item[(b)] Let $\beta,\gamma\in\Phi[\Gamma]$ be such that $\beta\neq\gamma$. If there exist $w\in W[\Gamma]$ and $s,t\in S$ such that $\beta= \rho(w)(\alpha_s)$, $\gamma=\rho(w)(\alpha_t)$ and $m_{s,t}<\infty$, then $\widehat m_{\beta,\gamma}=m_{s,t}$.
\item[(c)]  $\widehat m_{\beta,\gamma}=\infty$ otherwise.
\end{itemize}
Note that, in (b),  the definition of $\widehat m_{\beta,\gamma}$ does not depend on the choice of $w$, $s$ and $t$ \cite[\S 2]{MR4753773}. For $\beta\in\Phi[\Gamma]$, if $s\in S$ and $w\in W[\Gamma]$ are such that $\beta=\rho(w)(\alpha_s)$, then we set 
\begin{equation}\label{defdeltabeta}
\delta_\beta :=w\cdot(\sigma_s)\in KVA[\Gamma].\end{equation}
The group  $KVA[\Gamma]$ is an Artin group with Artin generating set $\SK=\{\delta_\beta \mid \beta\in\Phi[\Gamma] \}$ and with Coxeter matrix $\widehat M$ \cite[Theorem 2.3]{MR4753773}.

Note that $w\cdot \delta_\beta=\delta_{\rho(w)(\beta)}$ for all $w\in W[\Gamma]$ and $\beta\in\Phi[\Gamma]$, so that $W[\Gamma]$ acts on $KVA[\Gamma]$ by permuting the Artin generators. In particular, for each root $\alpha$, the reflection $r_\alpha\in W[\Gamma]$ acts on $KVA[\Gamma]$ as the automorphism $\delta_\beta\mapsto\delta_{r_\alpha(\beta)}$, which is conjugation by $\iota_W(r_\alpha)$. Further, if $\Gamma$ is spherical, then $KVA[\Gamma]$ satisfies the $K(\pi,1)$-conjecture and is torsion-free \cite[Theorem 6.3 and Corollary 6.5]{MR4753773}.
\par

For a subset $\mathcal{X}\subseteq \SK$ we denote by $K[\mathcal{X}]$ the subgroup of $KVA[\Gamma]$ generated by $\mathcal{X}$. We shall use the following result of van der Lek on standard parabolic subgroups of Artin groups \cite[Chapter II, Theorem 4.13]{VDL}.

\begin{lemma}\label{lem:VDL-intersection}
Let $A$ be the Artin group of a Coxeter matrix $M=(m_{s,t})_{s,t\in S}$, and for $X\subseteq S$ let $A[X]$ be the subgroup of $A$ generated by $X$. Then $A[X]$ is the Artin group on $X$ with Coxeter matrix the restriction of $M$ to $X$, and $A[X]\cap A[Y]=A[X\cap Y]$ for all $X,Y\subseteq S$.
\end{lemma}

Although van der Lek proved this result for Artin groups with finitely many generators, the general case follows since every element and every relation involves only finitely many generators. Applied to $KVA[\Gamma]$, Lemma~\ref{lem:VDL-intersection} shows that $K[\mathcal{X}]$ is the Artin group on $\mathcal{X}$ with Coxeter matrix the restriction of $\widehat M$ to $\mathcal{X}$, and that $K[\mathcal{X}]\cap K[\mathcal{Y}]=K[\mathcal{X}\cap\mathcal{Y}]$ for all $\mathcal{X},\mathcal{Y}\subseteq\SK$. We shall use these standard parabolic subgroups throughout the paper without further mention. Further, $c_g$ denotes the inner automorphism $h\mapsto ghg^{-1}$, and $\pi_K$ also denotes the restriction of $\pi_K$ to any subgroup of the form $K[\mathcal{X}]\rtimes\iota_W(W[\Gamma])$.
\medskip

\subsection{Virtual Artin groups of type \texorpdfstring{$\B_n$}{B\_n}}\label{subsec:Bn}
In this subsection, we fix notation for the type $\B_n$, which will be used in the rest of the paper. The Coxeter group of type $\B_n$ has the presentation
$$
W[\B_n]
=
\langle
b_1, \dots, b_{n}
\;\mid\;
b_i^2 = 1,\;
(b_i b_j)^2 = 1 \ (|i-j|\ge 2),\;
(b_i b_{i+1})^3 = 1 \ (i\leq n-2),\;
(b_{n-1} b_{n})^4 = 1
\rangle.
$$

Further, its Coxeter graph is given by
$$
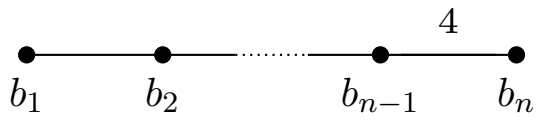
\begin{aligned}
\B_n\quad\quad &\begin{dynkinDiagram}[labels={b_1,b_2,b_{n-1},b_n}, edge length=0.9cm]{A}{}
    \draw (root 3) -- node[above=0.3pt] {\tiny 4} (root 4);
\end{dynkinDiagram}&
\end{aligned}
$$

For each $n \ge 2$, the group of signed permutations $\TS_n$ is the group generated by $\{s_1,\dots,s_{n-1},t_1,\dots,t_n\}$ subject to the following relations:
\begin{enumerate}
\item $s_i^2 = 1$  for  $1\leq i \leq n-1$ and $t_i^2=1$ for $1\leq i \leq n$,
\item $s_is_js_i=s_js_is_j$ for $|i-j|=1$,
\item $s_is_j=s_js_i$ for $|i-j|\geq 2$,
\item $t_it_j = t_j t_i$ for all $i,j$,
\item  $t_j s_i  = s_i t_j$ for $j\neq i, i+1$,
\item  $t_{i+1} s_i  = s_i t_i$.
\end{enumerate}

The group $\TS_n$ acts on the set $N = \{\pm 1, \pm 2, \dots, \pm n\}$. We use one-line notation $w = [w(1), w(2), \dots, w(n)]$, subject to the condition $w(-k) = -w(k)$. Maps are composed from right to left, so that $(w_1 w_2)(k) = w_1(w_2(k))$. 

\begin{remark}\label{tsncongwbn}
There is an explicit isomorphism between $W[\B_n]$ and $\TS_n$ given by $b_n \mapsto t_n$ and $b_i \mapsto s_i$ for all $1\leq i \leq n-1$.
\end{remark}
Note that the generator $b_i$ corresponds to the vertex $s_i$ of the graph $\B_n$ in Figure~\ref{fincoxgraph}. We write $b_i$ to avoid confusion with the generators $s_i$ of $\TS_n$.
\par

Consider the vector space $\mathbb{R}^n$ with standard basis $\{e_1, \ldots, e_n\}$. The group $W[\B_n]$ acts on $\mathbb{R}^n$ via signed permutations. The simple roots are given by $\Pi = \{\alpha_1, \dots, \alpha_n\}$, where $\alpha_i = e_i - e_{i+1}$ for $1 \leq i \leq n-1$, and $\alpha_n = \sqrt{2}e_n$. The complete root system is $$ \Phi = \{\pm(e_i \pm e_j) \mid 1 \leq i < j \leq n\} \cup \{\pm \sqrt{2}e_i \mid 1 \leq i \leq n\}.$$
The long roots $\pm(e_i\pm e_j)$ and the short roots $\pm\sqrt2e_i$ form the two $W[\B_n]$-orbits in $\Phi$. Although all roots have the same length for the normalisation $\langle\alpha_s,\alpha_s\rangle=2$, we follow the usual convention for $\B_n$ and call the roots $\pm(e_i\pm e_j)$ \emph{long} and the roots $\pm\sqrt2e_i$ \emph{short}.
\par

Let $z$ be the unique non-trivial central element of $W[\B_n]$, that is, the longest element $w_0$, which acts as $-\id$ on $\mathbb{R}^n$. Under the isomorphism of Remark~\ref{tsncongwbn}, $b_i=s_i$ for $1\leq i\leq n-1$ and $b_n=t_n$. By iteratively applying the relation $s_i t_{i+1} s_i = t_i$, we obtain
$$
t_i=b_i b_{i+1}\cdots b_{n-1}\,b_n\,b_{n-1}\cdots b_i \quad (1\le i\le n),
$$
and $z=t_1t_2\cdots t_n$. Note that $t_i$ is the reflection in the short root $\sqrt2e_i$, and that $b_n$ fixes $\alpha_1,\dots,\alpha_{n-2}$.
\par

The virtual Artin group $VA[\B_n]$ is generated by $\{\sigma_1, \ldots, \sigma_{n}, \tau_1, \ldots, \tau_{n} \}$ and admits the following defining relations:

    \begin{align}
         \sigma_i \sigma_j & = \sigma_j \sigma_i  & \text{ for } & |i-j| > 1, \label{VBA1}\\
        \sigma_i \sigma_{i+1} \sigma_i & = \sigma_{i+1} \sigma_i \sigma_{i+1} & \text{ for } & 1 \le i  \le n-2, \label{VBA2}\\
	\sigma_{n-1}\sigma_n\sigma_{n-1}\sigma_n&=\sigma_n\sigma_{n-1}\sigma_n\sigma_{n-1}, && \label{VBA3}\\
	        \tau_i^2 & = 1  & \text{ for } & 1 \le i \le n, \label{VBC1}\\
                \tau_i \tau_j & = \tau_j \tau_i & \text{ for } & |i-j| > 1, \label{VBC2}\\
                        \tau_i \tau_{i+1} \tau_i & = \tau_{i+1} \tau_i \tau_{i+1} & \text{ for } & 1 \le i \le n-2, \label{VBC3}\\
	\tau_{n-1}\tau_n\tau_{n-1}\tau_n&=\tau_n\tau_{n-1}\tau_n\tau_{n-1}, & &\label{VBC4}\\
                \sigma_i \tau_j & = \tau_j \sigma_i & \text{ for } & |i-j| > 1, \label{VBM1}\\
                   \tau_i \tau_{i+1} \sigma_i & = \sigma_{i+1} \tau_i \tau_{i+1} & \text{ for } & 1 \le i \le n-2, \label{VBM2}\\
	\tau_{n-1}\tau_n\tau_{n-1}\sigma_n&=\sigma_n\tau_{n-1}\tau_n\tau_{n-1}, & &\label{VBM3}\\
	\tau_n\tau_{n-1}\tau_n\sigma_{n-1}&=\sigma_{n-1}\tau_n\tau_{n-1}\tau_n. & &\label{VBM4}
\end{align}
\medskip

\section{Technical lemmas}\label{sec:technical}
The computation of the outer automorphism groups of virtual braid groups in \cite{MR4117062} is based on three technical lemmas \cite[Lemmas 3.7, 3.10 and 3.12]{MR4117062}. In this section, we prove that these lemmas hold for any Coxeter graph and any reflection, and not just for the simple reflections. We note that Lemmas~\ref{TL2} and~\ref{TL3} require $KVA[\Gamma]$ to be torsion-free, which is the case, for instance, when $\Gamma$ is spherical or affine \cite[Corollary 6.5 and Theorem 6.6]{MR4753773}. We begin with the following lemma, which is a direct consequence of \cite[Lemma 3.3]{MR4117062}, the latter being the case $p=2$.

\begin{lemma}\label{decompostion-artin}
Let $A$ be an Artin group associated with a Coxeter matrix $M=(m_{s,t})_{s,t\in S}$ with $S$ finite. Let $\mathcal{X}_1,\dots,\mathcal{X}_{p}$ be subsets of $S$ such that $\mathcal{X}_1\cup\cdots\cup\mathcal{X}_{p}=S$ and $\mathcal{X}_i\cap\mathcal{X}_j=\mathcal{Y}:=\bigcap_{k=1}^{p}\mathcal{X}_k$ for all $i\neq j$. For all $i \ne j$, suppose that $m_{s,t}=\infty$ for all $s\in\mathcal{X}_i\setminus \mathcal{Y}$ and $t\in\mathcal{X}_j\setminus \mathcal{Y}$. Then, writing $A[\mathcal{X}]$ for the subgroup generated by $\mathcal{X}$, we have
$$
  A = A[\mathcal{X}_1]*_{A[\mathcal{Y}]}A[\mathcal{X}_2]*_{A[\mathcal{Y}]}\cdots*_{A[\mathcal{Y}]}A[\mathcal{X}_{p}].
$$
\end{lemma}

\begin{proof}
For $p=2$, the assertion is \cite[Lemma 3.3]{MR4117062}. For $p\ge3$, we set $\mathcal{X}'=\mathcal{X}_2\cup\cdots\cup\mathcal{X}_p$. Then $\mathcal{X}_1\cap\mathcal{X}'=\mathcal{Y}$ and $m_{s,t}=\infty$ for $s\in\mathcal{X}_1\setminus\mathcal{Y}$ and $t\in\mathcal{X}'\setminus\mathcal{Y}$, so $A=A[\mathcal{X}_1]*_{A[\mathcal{Y}]}A[\mathcal{X}']$ by \cite[Lemma 3.3]{MR4117062}. Since $A[\mathcal{X}']$ is the Artin group on $\mathcal{X}'$ by Lemma~\ref{lem:VDL-intersection}, the assertion now follows by induction on $p$.
\end{proof}

\begin{definition}
The {\it support} of an element $g \in A[\Gamma]$ is
$$ \mathrm{supp}(g) = \bigcap \{ X \subseteq S \mid g \in A[X] \}.$$
 \end{definition}
 
Note that, since $g$ is a word in finitely many generators, $g\in A[F]$ for some finite $F\subseteq S$, and $g\in A[X]$ implies $g\in A[X\cap F]$ by Lemma~\ref{lem:VDL-intersection}. Thus, $\mathrm{supp}(g)$ is an intersection of subsets of $F$, so it is finite, and $g\in A[\mathrm{supp}(g)]$ by Lemma~\ref{lem:VDL-intersection}. Hence, $\mathrm{supp}(g)$ is the smallest subset $X\subseteq S$ with $g\in A[X]$.

\begin{lemma}\label{3.6}\cite[Lemma 3.6]{MR4117062}
Let $G_1$ and $G_2$ be groups with a common subgroup $H$, and let $G = G_1 *_{H} G_2$. Let $\tau$ be an automorphism of $G$ of order two such that $\tau(G_1) = G_2$, and let $G^{\tau} = \{w \in G \mid \tau(w) = w\}$. Then $G^{\tau} \subset H$.
\end{lemma}
 
Throughout this section, for a fixed Coxeter graph $\Gamma$, we denote the kure virtual Artin group $KVA[\Gamma]$ by $K$. We set $\Sk^{r_{\alpha}}=\{\delta_\beta \mid r_\alpha(\beta)=\beta\}$. By abuse of notation, we denote by $r_{\alpha}:K \to K$ the automorphism of order two which maps the generator $\delta_\beta$ to the generator $\delta_{r_\alpha (\beta)}$. We say that $\mathcal{X}$ is invariant under a subgroup $D\le W[\Gamma]$ if $\{\delta_{\rho(d)(\beta)}\mid \delta_\beta\in\mathcal{X}\}=\mathcal{X}$ for all $d\in D$.

\begin{remark}\label{rmk:infty}
Let $\alpha, \beta \in \Phi[\Gamma]$  be roots such that $r_{\alpha}(\beta)\neq \beta$. Then $\hat{m}_{\beta, \gamma} = \infty$, where $\gamma= r_{\alpha}(\beta)$. Indeed, suppose that there exist $w \in W[\Gamma]$ and $s, t \in S$ such that $\beta=\rho(w)(\alpha_s)$ and $\gamma=\rho(w)(\alpha_t)$ with $m_{s,t} < \infty$. Then $$w^{-1}r_\alpha w (\alpha_t)= \alpha_s,$$ which implies that $$r_{\rho(w)^{-1}(\alpha)}(\alpha_t)=\alpha_s.$$ Using the definition of a reflection, we get $$\alpha_t-\alpha_s=\langle  \alpha, \gamma \rangle \rho(w)^{-1}(\alpha).$$
Since $\beta\neq\gamma$, we have $s\neq t$ and $\langle\alpha,\gamma\rangle\neq0$. Hence, $\alpha_t-\alpha_s$ is a non-zero real multiple of the root $\rho(w)^{-1}(\alpha)$. But every root has all its coefficients with respect to $\Pi$ either $\ge 0$ or $\le 0$ \cite[\S 5.4]{MR1066460}, and hence so does every real multiple of a root, whereas $\alpha_t-\alpha_s$ has coefficients $1$ and $-1$. This is a contradiction. Hence, case (b) of the definition of $\widehat M$ does not occur, and $\hat m_{\beta,\gamma}=\infty$; that is, $\delta_\beta$ and $\delta_\gamma$ satisfy no defining relation in $K$. In particular, $\hat m_{\beta,-\beta}=\infty$ for every root $\beta$.
\end{remark}

\begin{remark}\label{rmk:finite}
Let $D$ be a finite subgroup of $W[\Gamma]$ and let $g\in K$. Then the set $\mathcal{X}_0=\bigcup_{d\in D}d\cdot\mathrm{supp}(g)$ is finite, $D$-invariant, and $g\in K[\mathcal{X}_0]$. Moreover, $K[\mathcal{X}_0]\cap K[\mathcal{X}]=K[\mathcal{X}_0\cap\mathcal{X}]$ by Lemma~\ref{lem:VDL-intersection}. Hence, in the statements of Lemmas~\ref{TL1}, \ref{TL2} and \ref{TL3} below, which concern finitely many elements and the finite group $D$ generated by one or two reflections, we may assume that $\mathcal{X}$ is finite. This guarantees that the inductive procedures in their proofs terminate, even when $\Phi[\Gamma]$ is infinite.
\end{remark}

\begin{lemma}\label{TL1}
 Let $\mathcal{X}$ be a subset of $\SK$ invariant under the action of $r_\alpha$, where $\alpha \in \Phi[\Gamma]$. Then 
$$
K[\mathcal{X}]^{r_\alpha} = K[\mathcal{X} \cap \Sk^{r_{\alpha}}].
$$
\end{lemma}

\begin{proof}
By Remark~\ref{rmk:finite}, we may assume that $\mathcal{X}$ is finite. Suppose that there exists $\delta_\beta \in \mathcal{X}$ such that $r_{\alpha}(\delta_\beta)\neq \delta_\beta$. Set $\mathcal{Y} = \mathcal{X} - \{\delta_\beta, \delta_{r_{\alpha}(\beta)}\} $. Note that $\mathcal{Y}$ is invariant under the action of $r_{\alpha}$. Set $\mathcal{Y}'=\mathcal{X}-\{\delta_\beta\}$ and $\mathcal{Y}''=\mathcal{X}-\{\delta_{r_{\alpha}(\beta)}\}$. 
By Lemma~\ref{decompostion-artin} and Remark~\ref{rmk:infty}, we have
$$
K[\mathcal{X}]=K[\mathcal{Y}']*_{K[\mathcal{Y}]}K[\mathcal{Y}''].
$$
Furthermore, $r_{\alpha}(K[\mathcal{Y}'])=K[\mathcal{Y}'']$ and $r_{\alpha}(K[\mathcal{Y}''])=K[\mathcal{Y}']$. So, by Lemma~\ref{3.6}, 
$$
K[\mathcal{X}]^{r_{\alpha}}\subset K[\mathcal{Y}].
$$
We iterate this process by replacing $\mathcal{X}$ with $\mathcal{Y}$ as long as there exists $\delta_\beta \in \mathcal{X}$ with $r_{\alpha}(\delta_\beta)\neq \delta_\beta$. The process terminates when no such $\delta_\beta$ remains, that is, when $\mathcal{X} \subseteq \Sk^{r_\alpha}$, and we obtain $$K[\mathcal{X}]^{r_\alpha} \subseteq K[\mathcal{X} \cap \Sk^{r_\alpha}].$$ The reverse inclusion $K[\mathcal{X} \cap \Sk^{r_\alpha}] \subseteq K[\mathcal{X}]^{r_\alpha}$ is immediate, since $\mathcal{X} \cap \Sk^{r_\alpha} \subseteq \mathcal{X}$ and every element of $K[\Sk^{r_\alpha}]$ is fixed by $r_\alpha$.  This completes the proof of the lemma.
\end{proof}

\begin{corollary}\label{corollary fix W}
Let $\mathcal{X}\subseteq\SK$ be $W[\Gamma]$-invariant and let $R$ be a set of reflections of $W[\Gamma]$. Then the subgroup of $K[\mathcal{X}]$ of elements fixed by every $r\in R$ is $K\big[\mathcal{X}\cap\bigcap_{r\in R}\Sk^{r}\big]$. In particular, the only element of $K$ fixed by all of $W[\Gamma]$ is $1$.
\end{corollary}
\begin{proof}
By Lemma~\ref{TL1}, the fixed subgroup is $\bigcap_{r\in R}K[\mathcal{X}\cap\Sk^{r}]$, which equals $K[\mathcal{X}\cap\bigcap_{r\in R}\Sk^{r}]$ by Lemma~\ref{lem:VDL-intersection} (for $R$ infinite, use that every element has finite support). The last assertion is equivalent to the fact that the centraliser of $\iota_W(W[\Gamma])$ in $VA[\Gamma]$ meets $KVA[\Gamma]$ trivially, which follows from \cite[Theorem 3.3]{MR4753773}. Alternatively, the last assertion can be deduced from the first one, since a root $\beta$ fixed by all $r_{\alpha_s}$ would satisfy $\langle\beta,\beta\rangle=0$.
\end{proof}

\begin{lemma}[{\cite[Lemma 3.9]{MR4117062}}]\label{3.9}    
Let $G_1$ and $G_2$ be groups with a common subgroup $H$, and let $G = G_1 *_{H} G_2$. Let $\tau$ be an automorphism of $G$ of order two such that $\tau(G_1) = G_2$, and let $w \in G$ be such that $\tau(w) = w^{-1}$. Then there exist
$w' \in G$ and $h \in H$ such that $\tau(h) = h^{-1}$ and
$w = w'h\tau({w'}^{-1})$.
\end{lemma}
\begin{lemma}\label{TL2}
Let $\Gamma$ be a Coxeter graph such that $K=KVA[\Gamma]$ is a torsion-free group. Let $\mathcal{X}$ be a subset of $\SK$ invariant under the action of $r_\alpha$. Let $w \in K[\mathcal X]$ be such that $r_{\alpha}(w) = w^{-1}$. Then there exists $w' \in K[\mathcal X]$ such that $ w = w' r_{\alpha}({w'}^{-1}).$
\end{lemma}

\begin{proof}
By Remark~\ref{rmk:finite}, we may assume that $\mathcal{X}$ is finite. Let $w \in K[\mathcal X]$ be such that $r_{\alpha}(w) = w^{-1}$. Suppose that there exists $\delta_\beta \in \mathcal{X}$ such that $r_{\alpha}(\delta_\beta)\neq \delta_\beta$.
Set $\mathcal{Y} = \mathcal{X} - \{\delta_\beta, \delta_{r_{\alpha}(\beta)}\} $. Note that $\mathcal{Y}$ is invariant under the action of $r_{\alpha}$. Set $\mathcal{Y}'=\mathcal{X}-\{\delta_\beta\}$ and $\mathcal{Y}''=\mathcal{X}-\{\delta_{r_{\alpha}(\beta)}\}$. 
By Lemma~\ref{decompostion-artin} and Remark~\ref{rmk:infty}, we have
$$
K[\mathcal{X}]=K[\mathcal{Y}']*_{K[\mathcal{Y}]}K[\mathcal{Y}''].
$$
Furthermore, $r_{\alpha}(K[\mathcal{Y}'])=K[\mathcal{Y}'']$ and $r_{\alpha}(K[\mathcal{Y}''])=K[\mathcal{Y}']$. Applying Lemma~\ref{3.9} to $G_1=K[\mathcal{Y}']$, $G_2=K[\mathcal{Y}'']$, and $H=K[\mathcal{Y}]$, there exist $w_1 \in K[\mathcal{X}]$ and $w_2 \in K[\mathcal{Y}]$ such that $r_{\alpha}(w_2)=w_2^{-1}$ and $w=w_1w_2r_{\alpha}(w_1^{-1})$.
\par
We iterate this process by replacing $\mathcal{X}$ with $\mathcal{Y}$ (and $w$ with $w_2$) as long as there exists $\delta_\beta \in \mathcal{X}$ with $r_{\alpha}(\delta_\beta)\neq \delta_\beta$. The process terminates when no such $\delta_\beta$ remains, and we obtain that there exist $w_1 \in K[\mathcal{X}]$ and $w_2 \in K[\mathcal{X}\cap \Sk^{r_{\alpha}}]$ such that $r_{\alpha}(w_2)=w_2^{-1}$ and $w=w_1w_2r_{\alpha}(w_1^{-1})$. Since $w_2=r_{\alpha}(w_2)=w_2^{-1}$, we have $w_2^2=1$, and because $K$ is torsion-free by hypothesis, it follows that $w_2=1$.  Consequently, $w=w_1r_{\alpha}(w_1^{-1})$ with $w_1 \in K[\mathcal{X}]$, which completes the proof.
\end{proof}

\begin{remark}
If $KVA[\Gamma]$ is not torsion-free, then the proof of the previous lemma shows that there exist $w_1 \in K[\mathcal{X}]$ and $w_2 \in K[\mathcal{X}\cap \Sk^{r_{\alpha}}]$ with $w_2^2=1$    such that $r_{\alpha}(w_2)=w_2^{-1}$ and $w=w_1w_2r_{\alpha}(w_1^{-1})$. 
\end{remark}

We now explain the origin of the twisted braid equation that will be used below. Let $G$ be a group and let $\tau_1,\tau_2\in\Aut(G)$ satisfy $\tau_1^2=\tau_2^2=1$ and $\Prod_R(\tau_1,\tau_2,m)=\Prod_R(\tau_2,\tau_1,m)$ for some $m\ge2$. Let $D_m=\langle t_1,t_2\mid t_1^2=t_2^2=1,\ \Prod_R(t_1,t_2,m)=\Prod_R(t_2,t_1,m)\rangle$ be the dihedral group of order $2m$, acting on $G$ via $t_i\mapsto\tau_i$, and consider the semidirect product $G\rtimes D_m$. For $r\geq 1$ put $\mu_r=\Prod_{L}(\tau_2,\tau_1,r)$ and $\nu_r= \Prod_{L}(\tau_1,\tau_2,r)$, and put $\mu_0=\nu_0=\id$.

\begin{lemma}\label{lem:braid-equation}
For every $w\in G$, the following are equivalent:
\begin{enumerate}
\item $w \mu_1(w^{-1}) \mu_2(w) \cdots \mu_m(w^{(-1)^m}) \nu_{m-1}(w^{(-1)^{m-1}}) \cdots \nu_1(w^{-1}) =1$;
\item $(w t_2 w^{-1}t_1)^m=1$ in $G\rtimes D_m$, that is, $t_1$ and $wt_2w^{-1}$ satisfy the braid relation of length $m$.
\end{enumerate}
Consequently, if $w$ satisfies (1) and $w',w''\in G$ satisfy $\tau_1(w')=w'$ and $\tau_2(w'')=w''$, then $w'ww''$ satisfies (1), and so does ${w'}^{-1}w{w''}^{-1}$.
\end{lemma}
\begin{proof}
Moving all letters $t_1,t_2$ to the right in $(wt_2w^{-1}t_1)^m$ using $t\,g=\tau(g)\,t$ gives
$$(wt_2w^{-1}t_1)^m=w\,\mu_1(w^{-1})\,\mu_2(w)\cdots\mu_{2m-1}(w^{-1})\,(t_2t_1)^m,$$
where $\mu_r=\Prod_L(\tau_2,\tau_1,r)$ for all $r\geq 1$. Since $(t_2t_1)^m=1$, and since the braid relation gives $\mu_{2m-r}=\nu_r$ for $1\le r\le m-1$, the right-hand side equals the left-hand side of (1). For the last assertion, note that $w''t_2{w''}^{-1}=t_2$ and $w't_1{w'}^{-1}=t_1$, so $(w'ww'')t_2(w'ww'')^{-1}t_1=w'(wt_2w^{-1}t_1){w'}^{-1}$. The assertion for ${w'}^{-1}w{w''}^{-1}$ follows by applying this to ${w'}^{-1}$ and ${w''}^{-1}$.
\end{proof}

\begin{theorem}[{\cite[Chapter I, \S 1.2, Theorem 1]{MR0607504}}]\label{thm:normalform}
Let $G_1, \ldots, G_p,H$ be groups such that $H$ is a subgroup of each $G_j$. Let $G = G_1 *_H G_2 *_H \cdots *_H G_p$ be their amalgamated free product. For each $1 \le j \le p$, choose a left transversal $T_j$ of $H$ in $G_j$ with $1\in T_j$. Then each $g \in G$ can be uniquely expressed in the form $g = g_1 g_2 \cdots g_\ell h$, where $h \in H$ and the following hold:
\begin{enumerate}
\item  for each $i \in \{1, \dots, \ell\}$, there exists a unique $j = j(i) \in \{1, \dots, p\}$ such that $g_i \in  T_j \setminus \{1\}$,
  \item $j(i) \neq j(i+1)$ for all $i \in \{1, \dots, \ell - 1\}$.
  \end{enumerate}
\end{theorem}

The expression of $g$ obtained in the preceding theorem is called the \textit{normal form} of $g$. Note that the normal form depends on the choice of the transversal of $H$ in each $G_j$.

The following result generalises \cite[Lemma 3.11]{MR4117062} from braid relations of length $3$ to braid relations of arbitrary length $m\geq2$. 

\begin{lemma}\label{TL3-1}
Let $G_1,G_2,\ldots,G_p,H$ be groups such that $H$ is a subgroup of each $G_j$. Consider the amalgamated free product $G=G_1 *_H G_2 *_H \cdots *_H G_p$. Let $\tau_1,\tau_2:G\to G$ be two automorphisms satisfying the following properties:
\begin{enumerate}
\item $\tau_1^2=\tau_2^2=1$ and $\text{Prod}_{R}(\tau_1,\tau_2,m)=\text{Prod}_{R}(\tau_2,\tau_1,m)$ for some integer $m\ge2$.
\item For each $i\in\{1,2\}$ and $j\in\{1,\ldots,p\}$ there exists $k\in\{1,\ldots,p\}$ such that $\tau_i(G_j)=G_k$.
\item For each $j\in\{1,\ldots,p\}$ there exists $i\in\{1,2\}$ such that $\tau_i(G_j)\neq G_j$.
\item For each $i\in\{1,2\}$ we have $\tau_i(H)=H$.
\item For each $i\in\{1,2\}$ and $y\in H$ such that $\tau_i(y)=y^{-1}$ there exists $z\in H$ such that $y=z \tau_i(z^{-1})$.
\end{enumerate}
Let $w\in G$ satisfy the equation
\begin{equation}\label{3.1}
w \mu_1(w^{-1}) \mu_2(w) \cdots \mu_m(w^{(-1)^m}) \nu_{m-1}(w^{(-1)^{m-1}}) \cdots \nu_1(w^{-1}) =1,
\end{equation}
where $\mu_r=\text{Prod}_{L}(\tau_2,\tau_1,r)$ and $\nu_r= \text{Prod}_{L}(\tau_1,\tau_2,r)$. Then there exist $w',w''\in G$ and $h\in H$ such that $w=w'hw''$, $\tau_1(w')=w'$, $\tau_2(w'')=w''$ and $h$ satisfies (\ref{3.1}).
\end{lemma}

\begin{proof}
Let $w\in G$ satisfy~\eqref{3.1}. Without loss of generality, assume $w \not\in H$; otherwise, set $h=w$ and $w'=w''=1$. Let $w=w_1\cdots w_n$ be a reduced form of $w$ in $G$ (with $w_i\in G_{j(i)}\setminus H$ and $j(i)\neq j(i+1)$).
\par

We proceed by induction on $n$. Suppose that $n=1$. After relabelling the factors, we may assume that $w \in G_1\setminus H$. If we set $$g_1=\mu_0(w), g_2=\mu_1(w^{-1}), \cdots, g_{m+1}=\mu_m(w^{(-1)^m}), g_{m+2} = \nu_{m-1}(w^{(-1)^{m-1}}),\cdots, g_{2m} = \nu_{1}(w^{-1}),$$
then $g_1 \cdots g_{2m}=1$ and, for each $i \in \{1, \dots, 2m\}$, there exists $j = j(i) \in \{1, \dots, p\}$ such that $g_i \in G_j \setminus H$. If we had $\tau_1 (G_1) \neq G_1$ and $\tau_2 (G_1) \neq G_1$, then we would have $j(i) \neq j(i+1)$ for all $i \in \{1, \dots, 2m-1\}$. Hence, $g_1\cdots g_{2m}$ would be a reduced word, and so $g_1\cdots g_{2m}\neq1$ by Theorem~\ref{thm:normalform}, which is a contradiction. Thus, either $\tau_1 (G_1) = G_1$ or $\tau_2 (G_1) = G_1$. Moreover, by condition (3), exactly one of the following holds: either $\tau_1 (G_1) = G_1$ and $\tau_2 (G_1) \neq G_1$, or $\tau_1 (G_1) \neq G_1$ and $\tau_2 (G_1) = G_1$.
\par

Suppose first that $\tau_1 (G_1) = G_1$ and $\tau_2 (G_1) \neq G_1$. In this case, the only pairs $(g_i,g_{i+1})$ lying in a common factor are 
$$
(g_2, g_3), (g_4, g_5), \ldots, (g_{2m-2}, g_{2m-1}).
$$
If none of the products $g_{2r}g_{2r+1}$ $(1\le r\le m-1)$ belong to $H$, then $g_1(g_2g_3)\cdots(g_{2m-2}g_{2m-1})g_{2m}$ would be a reduced word of length $m+1$, hence non-trivial. So some $g_{2r}g_{2r+1}$ lies in $H$. Since $g_{2r}g_{2r+1}=\mu_{2r-1}\big(w^{-1}\tau_1(w)\big)$ and $\mu_{2r-1}(H)=H$ by condition (4), we get $y=w^{-1}\tau_1(w) \in H$, and $\tau_1(y)=y^{-1}$. Now, condition (5) implies that there exists $z\in H$ such that $y=z \tau_1(z^{-1})$.  If we set  $w' = wz$, $w'' = 1$ and $h = z^{-1}$, then $w = w' h w''$,  $\tau_1 (w') = w'$, $\tau_2 (w'') = w''$ and $h \in H$. By Lemma~\ref{lem:braid-equation}, $h={w'}^{-1}w$ satisfies~\eqref{3.1}.  The case $\tau_1 (G_1) \neq G_1$ and $\tau_2 (G_1) = G_1$ is proved in a similar way. 
\par

Suppose that $n\ge 2$ and that the assertion holds for elements of reduced length $n-1$. Put $a=w_n\tau_2(w_n^{-1})$ and $b=w_1^{-1}\tau_1(w_1)$. Since $\mu_{2m-r}=\nu_r$ for $1\le r\le m-1$ (see the proof of Lemma~\ref{lem:braid-equation}), the left-hand side of~\eqref{3.1} equals $\prod_{i=1}^{2m}\mu_{i-1}\big(w^{(-1)^{i-1}}\big)$. By conditions (2) and (4), each factor has a reduced form of length $n$, namely $\mu_{i-1}(w_1)\cdots\mu_{i-1}(w_n)$ or $\mu_{i-1}(w_n^{-1})\cdots\mu_{i-1}(w_1^{-1})$. At the junction between the $i$-th and the $(i+1)$-st factor, the product of the two adjacent syllables is $\mu_{i-1}(a)$ if $i$ is odd and $\mu_{i-1}(b)$ if $i$ is even. Suppose that $a\notin H$ and $b\notin H$. Then at every junction the two adjacent syllables either lie in different factors, or lie in the same $G_j$ with product in $G_j\setminus H$. Since $n\ge 2$, merges at different junctions involve disjoint pairs of syllables, and consecutive syllables of the resulting word lie in different factors. Hence, the left-hand side of~\eqref{3.1} has a reduced form of length at least $2mn-(2m-1)\geq 1$, so it is non-trivial, a contradiction. Thus, $a\in H$ or $b\in H$. We consider the case $a\in H$; the case $b\in H$ is analogous (with $b=z\tau_1(z^{-1})$, put $x'=w_1z$, $x''=1$ and replace $w_2$ by $z^{-1}w_2$). In this case, if we set $y=w_n \tau_2(w_n^{-1}) $, then we have $\tau_2(y)=y^{-1}$ and by condition~(5), there exists $z\in H$ such that $y=z\tau_2(z^{-1})$. If we set  $x' = 1$, $x'' = z^{-1}w_n$ and $w_{n-1}' = w_{n-1} z$, then $w = x' (w_1\cdots w_{n-2}w_{n-1}') x''$,  $\tau_1 (x') = x'$, $\tau_2 (x'') = x''$ and by Lemma~\ref{lem:braid-equation} this shorter reduced word $w_1\cdots w_{n-2}w_{n-1}'$ satisfies~\eqref{3.1}. By induction, there exist $a',a''\in G$ and $h\in H$ such that $w_1\cdots w_{n-2}w_{n-1}'=a'ha''$, $\tau_1(a')=a'$, $\tau_2(a'')=a''$ and $h$ satisfies (\ref{3.1}). If we set $w'=x'a'$ and $w''=a''x''$, then $w = w' h w''$,  $\tau_1 (w') = w'$, $\tau_2 (w'') = w''$. This completes the proof of the lemma. 
\end{proof}

\begin{lemma}\label{TL3}
Let $\Gamma$ be a Coxeter graph such that $K=KVA[\Gamma]$ is a torsion-free group, and let $\alpha\neq\pm\beta$ be roots such that $m=\hat m_{\alpha,\beta}<\infty$. Let $\mathcal{X}$ be a subset of $\SK$ invariant under the action of $r_\alpha$ and $r_\beta$. Let $w \in K[\mathcal{X}]$ be such that
\begin{equation}\label{3.2}
w \mu_1(w^{-1}) \mu_2(w) \cdots \mu_m(w^{(-1)^m}) \nu_{m-1}(w^{(-1)^{m-1}}) \cdots \nu_1(w^{-1}) =1,
\end{equation}
where $\mu_r=\text{Prod}_{L}(r_{\beta},r_{\alpha},r)$ and $\nu_r= \text{Prod}_{L}(r_{\alpha},r_{\beta},r)$. Then there exist $w', w'' \in K[\mathcal{X}]$ such that $r_\alpha(w') = w'$, $r_\beta(w'') = w''$, and $ w = w' w''$.
\end{lemma}

\begin{proof}
Let $D=\langle r_\alpha,r_\beta\rangle\le W[\Gamma]$. Choose $u\in W[\Gamma]$ and $s,t\in S$ with $\alpha=\rho(u)(\alpha_s)$, $\beta=\rho(u)(\alpha_t)$ and $m_{s,t}=m$. Then $r_\alpha r_\beta=u\,st\,u^{-1}$ has order $m$, so that $D$ is the dihedral group of order $2m$ and $r_\alpha,r_\beta$ satisfy hypothesis (1) of Lemma~\ref{TL3-1}. By Remark~\ref{rmk:finite} we may assume that $\mathcal{X}$ is finite. The group $D$ permutes $\mathcal{X}$.
\smallskip

Let $P=\mathrm{span}(\alpha,\beta)$. The restriction of $\langle\cdot,\cdot\rangle$ to $P$ has the matrix $\left(\begin{smallmatrix}2&-2\cos(\pi/m)\\-2\cos(\pi/m)&2\end{smallmatrix}\right)$, which is positive definite, so that $V=P\oplus P^\perp$, $D$ acts trivially on $P^\perp$, and $D$ acts on $P$ as the dihedral group of order $2m$. A non-trivial rotation of $P$ fixes no non-zero vector of $P$. Hence, if the stabiliser $D_\gamma$ of a root $\gamma$ contains a non-trivial rotation, then the component of $\gamma$ in $P$ is zero. Thus,  $\gamma\perp\alpha,\beta$ and $D_\gamma=D$. Hence, a $D$-orbit $O$ of roots is of one of the following types:
\begin{enumerate}
\item[(i)] $|O|=1$, that is, $\gamma$ is fixed by $r_\alpha$ and $r_\beta$.
\item[(ii)] $|O|=m$, and the stabiliser of each point is generated by a reflection of $D$.
\item[(iii)] $|O|=2m$, and the stabilisers are trivial.
\end{enumerate}
Every reflection of $D$ is $D$-conjugate to $r_\alpha$ or to $r_\beta$. Hence, each orbit of type (ii) contains a root fixed by exactly one of $r_\alpha,r_\beta$. Since every reflection $r\in D$ is a reflection $r_\varepsilon$ of $W[\Gamma]$ with $\varepsilon\in\Phi[\Gamma]$, Remark~\ref{rmk:infty} yields the following:

\smallskip
$(\ast)$ \emph{if $\gamma'\neq\gamma''$ lie in one $D$-orbit and $\gamma''=r(\gamma')$ for some reflection $r\in D$, then $\hat m_{\gamma',\gamma''}=\infty$.}
\smallskip

If $O$ is of type (ii), $\gamma'\in O$ has stabiliser $\langle r'\rangle$ and $\gamma''=g(\gamma')\in O$, then $\gamma''=gr'(\gamma')$ as well, and one of $g,gr'$ is a reflection of $D$. Hence, any two distinct points of $O$ are related by a reflection of $D$. If $O=D\gamma$ is of type (iii), let $O_0$ (resp.\ $O_1$) be the set of $g(\gamma)$ with $g$ of even (resp.\ odd) length in $D$. Since stabilisers are trivial, $O=O_0\sqcup O_1$. Two points $g(\gamma)\in O_0$ and $g'(\gamma)\in O_1$ are related by $g'g^{-1}$, which has odd length and is therefore a reflection of $D$. Moreover $r_\alpha$ and $r_\beta$ interchange $O_0$ and $O_1$.
\smallskip

\textbf{Step 1 (orbits of type (ii)).} Let $O=\{\gamma_1,\dots,\gamma_m\}\subseteq\mathcal{X}$ be an orbit of type (ii) (we identify $\delta_\gamma$ with $\gamma$), let $\mathcal{Y}=\mathcal{X}\setminus O$, $H=K[\mathcal{Y}]$ and $G_j=K[\mathcal{Y}\cup\{\delta_{\gamma_j}\}]$. By $(\ast)$ and Lemma~\ref{decompostion-artin}, $K[\mathcal{X}]=G_1*_H\cdots*_HG_m$. We now verify the hypotheses of Lemma~\ref{TL3-1} with $\tau_1=r_\alpha$ and $\tau_2=r_\beta$. Condition (2) holds since $D$ permutes $O$ and preserves $\mathcal{Y}$. Condition (3) holds since no $\gamma_j$ is fixed by both $r_\alpha$ and $r_\beta$. Condition (4) is clear. Condition (5) is Lemma~\ref{TL2} applied to $\mathcal{Y}$. Hence, $w=w'hw''$ with $r_\alpha(w')=w'$, $r_\beta(w'')=w''$, $h\in K[\mathcal{Y}]$, and $h$ satisfies~\eqref{3.2}.

\smallskip
\textbf{Step 2 (orbits of type (iii)).} Let $O=O_0\sqcup O_1\subseteq\mathcal{X}$ be an orbit of type (iii), $\mathcal{Y}=\mathcal{X}\setminus O$, $H=K[\mathcal{Y}]$, $G_1=K[\mathcal{Y}\cup O_0]$ and $G_2=K[\mathcal{Y}\cup O_1]$. By $(\ast)$ and Lemma~\ref{decompostion-artin}, $K[\mathcal{X}]=G_1*_HG_2$. Since $r_\alpha$ and $r_\beta$ interchange $G_1$ and $G_2$ and preserve $H$, Lemma~\ref{TL3-1} applies as in Step 1.

\smallskip
\textbf{Step 3.} Applying Steps 1 and 2 repeatedly to the element $h$ obtained at the previous stage, we remove all orbits of types (ii) and (iii), since $\mathcal{X}$ is finite. Collecting the factors, we obtain $w=w'hw''$ with $r_\alpha(w')=w'$, $r_\beta(w'')=w''$ and $h\in K[\mathcal{X}^D]$, where $\mathcal{X}^D$ is the set of elements of $\mathcal{X}$ fixed by $D$. In particular, $r_\beta(h)=h$, and hence $w=w'(hw'')$ with $r_\alpha(w')=w'$ and $r_\beta(hw'')=hw''$. This completes the proof of the lemma.
\end{proof}

\medskip

\section{Sections of \texorpdfstring{$\pi_K$}{pi\_K} and embeddings of Coxeter groups}\label{sec:sections}

Let $\Gamma$ be a Coxeter graph and $VA[\Gamma]$ the corresponding virtual Artin group. Then we have $VA[\Gamma]=KVA[\Gamma]\rtimes W[\Gamma]$ and $KVA[\Gamma]$ is an Artin group with generating set $\SK=\{\delta_\beta \mid \beta \in \Phi[\Gamma]\}$. Let $X \subseteq \Phi[\Gamma]$ be a $W[\Gamma]$-invariant set  and let $\mathcal{X}:=\{\delta_\beta ~|~ \beta \in X\}$. Consider the standard parabolic subgroup $K[\mathcal{X}]$ of $KVA[\Gamma]$ generated by $\mathcal{X}$. Clearly, $K[\mathcal{X}]$ is a $W[\Gamma]$-invariant subgroup. 
\par

Let $\iota=\iota_W: W[\Gamma]\to K[\mathcal{X}]\rtimes W[\Gamma]$ be the standard section of $\pi_K: K[\mathcal{X}]\rtimes W[\Gamma]\to W[\Gamma]$. Recall that a \emph{$1$-cocycle} of $W[\Gamma]$ with values in the (non-abelian) $W[\Gamma]$-group $K[\mathcal{X}]$ is a map $f:W[\Gamma]\to K[\mathcal{X}]$ with $f(uv)=f(u)\,(u\cdot f(v))$, and that two cocycles $f,f'$ are cohomologous if there is $k\in K[\mathcal{X}]$ such that $f'(u)=k^{-1}f(u)\,(u\cdot k)$ for all $u$. The set of equivalence classes is denoted by $H^1(W[\Gamma];K[\mathcal{X}])$ \cite[I.\S 5]{MR1466966}. The map $f\mapsto \phi_f$, where $\phi_f(u)=f(u)\iota(u)$, is a bijection between $1$-cocycles and sections of $\pi_K$, and $f,f'$ are cohomologous if and only if $\phi_{f'}=c_{k^{-1}}\circ\phi_f$. Hence, $H^1(W[\Gamma];K[\mathcal{X}])$ is trivial if and only if every section $\phi$ of $\pi_K$ is conjugate to $\iota$ by an element of $K[\mathcal{X}]$.
\par

 It was proved in \cite[Lemma 5.1]{MR4117062} that $H^1(S_{n+1};KVA[\mathcal{A}_n])$ is trivial for all $n\geq 2$, which is the case $\Gamma=\A_{n}$ and $\mathcal{X}=\SK$. The key property used in its proof is that, for every $k\geq 3$, a root fixed by $r_{\alpha_i}$ for all $i\in\{1,\dots,k\}\setminus\{k-1\}$ is also fixed by $r_{\alpha_{k-1}}$. However, this property does not hold for general Coxeter graphs. For example, for $\B_n$ and $k=3$, in the notation of Subsection~\ref{subsec:Bn}, the root $e_1+e_2$ is fixed by $r_{\alpha_1}$ and $r_{\alpha_3}$ but not by $r_{\alpha_2}$.
 
\par
 
 In this section, we prove an analogous result for the following class of Coxeter graphs. 
 
\begin{assumption}\label{ass1}
The Coxeter graph $\Gamma$ is finite, has no edge labelled $\infty$, and its vertices admit an ordering $(v_1,\dots,v_n)$ such that, for every $k\ge2$, the vertex $v_k$ is adjacent to at most one of $v_1,\dots,v_{k-1}$.
\end{assumption}
 \par
If such an adjacent vertex exists, we denote it by $v_{p(k)}$. Otherwise, we say that $v_k$ has no predecessor (with respect to the chosen ordering). Note that such a graph $\Gamma$ must be a forest. Conversely, every finite forest without edges labelled $\infty$ satisfies Assumption~\ref{ass1} (order the vertices of each component by a breadth-first search). In particular, every spherical Coxeter graph satisfies Assumption~\ref{ass1}. Let $N(v)$ denote the set of all vertices adjacent to $v$ in $\Gamma$. For each $k$ such that $v_k$ has a predecessor, let $\bar{N}(v_k) = N (v_{p(k)}) \cap \{v_1, v_2, \ldots, v_{k-1}\}$.

\par

Let $\alpha_1, \ldots, \alpha_n$ be the simple roots corresponding to the vertices $v_1, \ldots , v_n$ and let $a_1, \ldots, a_n$ be the Coxeter generators of $W[\Gamma]$, so that $\iota(a_i)=\tau_{v_i}$. By abuse of notation, we also denote $a_i$ by $r_{\alpha_i}$, and we write $r_i=r_{\alpha_i}$. For a reflection $r$, let $\mathcal{L}^{r}$ denote the subset of $\mathcal{X}$ consisting of elements fixed by $r$, and for $I\subseteq\{1,\dots,n\}$ put $\mathcal{L}_I=\bigcap_{l\in I}\mathcal{L}^{r_l}$ (with $\mathcal{L}_\emptyset=\mathcal{X}$). For $k\geq 2$, we set (the condition $l\neq p(k)$ being void if $v_k$ has no predecessor) $$\mathcal{L}_k=\bigcap_{\substack{l=1 \\ l \neq {p(k)}}}^{k-1} \mathcal{L}^{r_{\alpha_l}}.$$

Note that $r_{\alpha_k}(\mathcal{L}_k)=\mathcal{L}_k$, since $r_k$ commutes with $r_l$ for all $l<k$ with $l\neq p(k)$. When $v_k$ has a predecessor, let $D_k=\langle r_{p(k)},r_k\rangle$ and let $\bar{\mathcal{L}}_k$ be the smallest set containing $\mathcal{L}_k$ that is invariant under both $r_{\alpha_{p(k)}}$ and $r_{\alpha_k}$. In this case, it is easy to see that 
$$ \bar{\mathcal{L}}_k = \bigcup_{w \in \langle r_{\alpha_{p(k)}},  r_{\alpha_k}\rangle } w(\mathcal{L}_k)  = \left( \bigcap_{\substack{l=1 \\ l \neq {p(k)}\\ v_l \not \in \bar{N}(v_k)}}^{k-1} \mathcal{L}^{r_{\alpha_l}}\right) \cap \left( \bigcup_{i=0}^{m-1} d_i\left(\bigcap_{ v_l \in \bar{N}(v_k)} \mathcal{L}^{r_{\alpha_{l}}}\right) \right), $$
where $d_i=\text{Prod}_{R}(r_{\alpha_k},r_{\alpha_{p(k)}},i)$ and $m=m_{v_k, v_{p(k)}}$. Note that if $v_l \in  \bar{N}(v_k)$, then  we have $r_{\alpha_{k}}(\mathcal{L}^{r_{\alpha_{l}}})=\mathcal{L}^{r_{\alpha_{l}}}$. Also, if $v_l \not\in \bar{N}(v_k) \cup \{v_{p(k)}\}$ and $l \leq k-1$, then $r_{\alpha_{k}}(\mathcal{L}^{r_{\alpha_{l}}}) = \mathcal{L}^{r_{\alpha_{l}}}$ and $r_{\alpha_{p(k)}}(\mathcal{L}^{r_{\alpha_{l}}}) = \mathcal{L}^{r_{\alpha_{l}}}$. In particular, $\bar{\mathcal{L}}_k\subseteq \mathcal{L}^{r_l}$ for such $l$. The elements $d_0,\dots,d_{m-1}$ represent the cosets $D_k/\langle r_k\rangle$, and $r_k$ preserves $\bigcap_{v_l\in\bar N(v_k)}\mathcal{L}^{r_{\alpha_l}}$.

\begin{lemma}\label{lem:O123}
Let $\Gamma$ be a finite Coxeter graph with vertices ordered as $(v_1,\dots,v_n)$ and notation as above, such that $KVA[\Gamma]$ is torsion-free, let $X\subseteq\Phi[\Gamma]$ be $W[\Gamma]$-invariant, and let $\phi:W[\Gamma] \to K[\mathcal{X}] \rtimes W[\Gamma]$ be a homomorphism such that $\pi_{K} \circ \phi = \id$. Then the following assertions hold.
\begin{itemize}
\item[(O1)] For each $i$, there exists a unique element $w_i \in K[\mathcal{X}]$ such that $\phi(a_i)=w_i \, \iota(a_i)$, and $r_i(w_i)=w_i^{-1}$.
\item[(O2)] Let $k\in\{1,\dots,n\}$ and let $I$ be a set of indices $l$ such that $\phi(a_l)= \iota(a_l)$ and $a_la_k=a_ka_l$. Then $w_k \in K[\mathcal{L}_I]$, and there exists $x_k \in K[\mathcal{L}_I]$ with $w_k=x_k\, r_k(x_k^{-1})$, and hence $\phi(a_k)=x_k \iota(a_k) x_k^{-1}$.
\item[(O3)] Let $i,j$ be such that $3\le m_{i,j}<\infty$, where $m_{i,j}=m_{v_i,v_j}$. Suppose that $\phi(a_i) = \iota(a_i)$ and $\phi(a_j)=x_j \iota(a_j) x_j^{-1}$ with $x_j \in K[\mathcal{L}_I]$, where $I$ is as in (O2) for $k=j$. Let $\bar{\mathcal{L}}$ be the smallest subset of $\mathcal{X}$ containing $\mathcal{L}_I$ that is invariant under both $r_i$ and $r_j$. Then there exists $x_j' \in K[\bar{\mathcal{L}} \cap \mathcal{L}^{r_i} ]$ such that $\phi(a_j)=x_j' \iota(a_j) {x_j'}^{-1}$.
\end{itemize}
\end{lemma}
\begin{proof}
(O1) Since $\pi_K\circ\phi=\id$, we have $\phi(a_i)\iota(a_i)^{-1}\in K[\mathcal{X}]$. Applying $\phi$ to $a_i^2=1$ gives $w_i\,r_i(w_i)=1$.
\par

(O2) For $l\in I$, applying $\phi$ to $a_la_ka_l=a_k$ gives $r_l(w_k)\,\iota(a_la_ka_l)=w_k\iota(a_k)$, so $r_l(w_k)=w_k$. By Corollary~\ref{corollary fix W}, $w_k\in K[\mathcal{L}_I]$. The set $\mathcal{L}_I$ is $r_k$-invariant because $r_k$ commutes with each $r_l$, $l\in I$. By (O1) and Lemma~\ref{TL2}, there is $x_k\in K[\mathcal{L}_I]$ with $w_k=x_kr_k(x_k^{-1})$, and then $x_k\iota(a_k)x_k^{-1}=x_kr_k(x_k^{-1})\iota(a_k)=\phi(a_k)$.
\par

(O3) Put $m=m_{i,j}$ and $w=x_j$. Applying $\phi$ to $(a_ja_i)^m=1$ gives $(w\iota(a_j)w^{-1}\iota(a_i))^m=1$. Since $\langle a_i,a_j\rangle\le W[\Gamma]$ is dihedral of order $2m$, the subgroup $K[\mathcal{X}]\rtimes\langle a_i,a_j\rangle$ of $K[\mathcal{X}]\rtimes W[\Gamma]$ is the group $G\rtimes D_m$ of Lemma~\ref{lem:braid-equation} with $G=K[\mathcal{X}]$. By Lemma~\ref{lem:braid-equation} (with $\tau_1=r_i$, $\tau_2=r_j$), $w$ satisfies~\eqref{3.2} for $\alpha=\alpha_i$ and $\beta=\alpha_j$; note that $\hat m_{\alpha_i,\alpha_j}=m$. Since $w\in K[\bar{\mathcal{L}}]$ and $\bar{\mathcal{L}}$ is invariant under $r_i$ and $r_j$, Lemma~\ref{TL3} gives $w=w'w''$ with $w',w''\in K[\bar{\mathcal{L}}]$, $r_i(w')=w'$ and $r_j(w'')=w''$. Then $\phi(a_j)=w'w''\iota(a_j){w''}^{-1}{w'}^{-1}=w'\iota(a_j){w'}^{-1}$, and $w'\in K[\bar{\mathcal{L}}]^{r_i}=K[\bar{\mathcal{L}}\cap\mathcal{L}^{r_i}]$ by Lemma~\ref{TL1}. Put $x_j'=w'$.
\end{proof}

\begin{lemma}\label{assu2}
Let $\Gamma$ be a Coxeter graph satisfying Assumption \ref{ass1} and let $k\geq 2$ be such that $v_k$ has a predecessor. Then for every $v_i\in\bar{N}(v_k)$ we have $$\Big(\big(\bar{\mathcal{L}}_k \cap \mathcal{L}^{r_{p(k)}}\big) \cup r_{\alpha_i}\big(\bar{\mathcal{L}}_k \cap \mathcal{L}^{r_{p(k)}}\big) \Big) \cap \mathcal{L}^{r_k}=\bigcap_{l=1}^{k}\mathcal{L}^{r_{\alpha_l}}.$$ In particular,  this set is contained in  $\mathcal{L}^{r_i}$ and is invariant under the action of $r_{\alpha_{i}}.$
\end{lemma}
\begin{proof}
Put $A_k:=\bar{\mathcal{L}}_k\cap\mathcal{L}^{r_{\alpha_{p(k)}}}$, $D_k:=\langle r_{\alpha_{p(k)}},r_{\alpha_k}\rangle$ and $\mathcal{M}_k:=\bigcap_{l=1}^{k}\mathcal{L}^{r_{\alpha_l}}$.
\par

If $x\in\mathcal{M}_k$, then $x$ is fixed by $r_{\alpha_l}$ for all $l<k$ with $l\neq p(k)$. Therefore, $x\in\mathcal{L}_k\subseteq\bar{\mathcal{L}}_k$. Since $x$ is also fixed by $r_{\alpha_{p(k)}}$ and $r_{\alpha_k}$, we have $x\in A_k\cap\mathcal{L}^{r_{\alpha_k}}$.
\par

Conversely, let $x\in A_k\cap\mathcal{L}^{r_{\alpha_k}}$. Then $x$ is fixed by both generators of $D_k$, and hence by $D_k$, and since $x\in \bar{\mathcal{L}}_k=\bigcup_{w\in D_k}w(\mathcal{L}_k)$, we have $x=w(y)$ for some $w\in D_k$ and $y\in\mathcal{L}_k$. Therefore $y=w^{-1}(x)=x$, so $x\in\mathcal{L}_k$, i.e.\ $x$ is fixed by $r_{\alpha_l}$ for all $l<k$ with $l\neq p(k)$. Additionally, since $x$ is  fixed by $r_{\alpha_{p(k)}}$ and $r_{\alpha_k}$,  we get $x\in\mathcal{M}_k$. This proves that $A_k\cap\mathcal{L}^{r_{\alpha_k}}=\mathcal{M}_k.$
\par

Now $v_i\in\bar N(v_k)$ implies $i<k$ and $i\neq p(k)$, so $v_i$ and $v_k$ are not adjacent and $r_{\alpha_i}(\mathcal{L}^{r_{\alpha_k}})=\mathcal{L}^{r_{\alpha_k}}$. Hence, $r_{\alpha_i}(A_k)\cap\mathcal{L}^{r_{\alpha_k}}=r_{\alpha_i}(A_k\cap\mathcal{L}^{r_{\alpha_k}})=r_{\alpha_i}(\mathcal{M}_k)=\mathcal{M}_k$. This completes the proof of the lemma.
\end{proof}

\begin{remark}
We shall use Lemma~\ref{assu2} in the induction step of the proof of Theorem~\ref{ML1} to identify the set $(A_k\cup r_{\alpha_l}(A_k))\cap\mathcal{L}^{r_{\alpha_k}}$ that controls the correction term $w'$. Note that the lemma holds for every graph satisfying Assumption~\ref{ass1}.
\end{remark}

\begin{theorem}\label{ML1}
Let $\Gamma$ be a Coxeter graph such that $KVA[\Gamma]$ is torsion-free and Assumption~\ref{ass1} holds. Let $X\subseteq\Phi[\Gamma]$ be $W[\Gamma]$-invariant and let $\phi:W[\Gamma] \to K[\mathcal{X}] \rtimes W[\Gamma]$ be a homomorphism such that $\pi_K \circ \phi = \id$. Then $\phi$ is conjugate to $\iota: W[\Gamma] \to K[\mathcal{X}] \rtimes W[\Gamma]$ by an element of $K[\mathcal{X}]$. In other words, $H^1(W[\Gamma];K[\mathcal{X}])$ is trivial.
\end{theorem}

\begin{proof}
We prove by induction on $k\in\{0,1,\dots,n\}$ that, after replacing $\phi$ by $c_y\circ\phi$ for a suitable $y\in K[\mathcal{X}]$, we have $\phi(a_l)=\iota(a_l)$ for all $l\leq k$. There is nothing to prove for $k=0$. Let $k\geq1$ and assume that $\phi(a_l)=\iota(a_l)$ for $l<k$. Put $I=\{l<k\mid l\neq p(k)\}$ (so $I=\{1,\dots,k-1\}$ if $v_k$ has no predecessor). Each $a_l$ with $l\in I$ commutes with $a_k$, because $v_k$ is adjacent to no earlier vertex other than $v_{p(k)}$. By Lemma~\ref{lem:O123}(O2), $\phi(a_k)=x\iota(a_k)x^{-1}$ with $x\in K[\mathcal{L}_I]$.
\par

If $v_k$ has no predecessor, then $x$ is fixed by $r_l$ for every $l<k$. Hence, $\phi'=c_{x^{-1}}\circ\phi$ satisfies $\phi'(a_l)=x^{-1}\iota(a_l)x=\iota(a_l)$ for $l<k$, and $\phi'(a_k)=\iota(a_k)$.
\par

Suppose that $v_k$ has a predecessor $v_{p(k)}$. Then $\mathcal{L}_I=\mathcal{L}_k$ and $3\le m_{p(k),k}<\infty$. By Lemma~\ref{lem:O123}(O3), with $i=p(k)$, $j=k$ and $\bar{\mathcal{L}}=\bar{\mathcal{L}}_k$, there is $y\in K[A_k]$, where $A_k=\bar{\mathcal{L}}_k\cap\mathcal{L}^{r_{p(k)}}$, such that $\phi(a_k)=y\iota(a_k)y^{-1}$. Put $\phi'=c_{y^{-1}}\circ\phi$. Then $\phi'(a_k)=\iota(a_k)$ and $\phi'(a_{p(k)})=\iota(a_{p(k)})$, since $r_{p(k)}(y)=y$. For $l<k$ with $v_l\notin\bar N(v_k)\cup\{v_{p(k)}\}$, we have $\bar{\mathcal{L}}_k\subseteq\mathcal{L}^{r_l}$, so $r_l(y)=y$ and $\phi'(a_l)=\iota(a_l)$. Let $l$ be such that $v_l\in\bar N(v_k)$. Then $\phi'(a_l)=y^{-1}r_l(y)\iota(a_l)=w'\iota(a_l)$, where $w'=y^{-1}r_l(y)\in K[A_k\cup r_l(A_k)]$. Since $v_l$ and $v_k$ are not adjacent, $a_l$ commutes with $a_k$. Applying $\phi'$ to this relation and using $\phi'(a_k)=\iota(a_k)$, we get $r_k(w')=w'$. By Lemmas~\ref{TL1} and~\ref{lem:VDL-intersection},
$$w'\in K[A_k\cup r_l(A_k)]\cap K[\mathcal{L}^{r_k}]=K\big[(A_k\cup r_l(A_k))\cap\mathcal{L}^{r_k}\big]=K\Big[\bigcap_{t=1}^k\mathcal{L}^{r_t}\Big],$$
the last equality by Lemma~\ref{assu2}. In particular $r_l(w')=w'$. On the other hand, $r_l(w')=r_l(y)^{-1}y={w'}^{-1}$. Hence, ${w'}^2=1$, and since $K$ is torsion-free, $w'=1$. Thus, $\phi'(a_l)=\iota(a_l)$ for all $l\leq k$, which completes the induction. The case $k=n$ gives the theorem.
\end{proof}

\begin{corollary}\label{rmk:injtsn}
Let $\Gamma$ be a spherical Coxeter graph and let $X\subseteq\Phi[\Gamma]$ be $W[\Gamma]$-invariant. Let $\phi:W[\Gamma] \to K[\mathcal{X}] \rtimes W[\Gamma]$ be an injective group homomorphism. Then there exist $\psi\in\Aut(W[\Gamma])$ and $g\in K[\mathcal{X}]$ such that $\phi=c_g\circ\iota\circ\psi$.
\end{corollary}

\begin{proof}
Since $\Gamma$ is spherical, it satisfies Assumption~\ref{ass1} and $KVA[\Gamma]$ is torsion-free. Since $\phi$ is injective and $W[\Gamma]$ is finite, $\phi$ maps $\ker(\pi_K\circ\phi)$ injectively into the finite subgroup $\phi(W[\Gamma])\cap K[\mathcal{X}]$ of the torsion-free group $K[\mathcal{X}]$, so this kernel is trivial. Hence, $\pi_K\circ\phi$ is an injective endomorphism of the finite group $W[\Gamma]$, and hence an automorphism. Therefore,  $\pi_{K} \circ \phi = \psi$ for some automorphism $\psi$ of $W[\Gamma]$. By Theorem~\ref{ML1}, the section $\phi \circ \psi^{-1}$ is conjugate to $\iota$ by an element $g\in K[\mathcal{X}]$. Thus, $\phi = c_g \circ \iota \circ  \psi$, and hence $\phi$ is conjugate to $\iota \circ \psi$. 
\end{proof}

\begin{corollary}\label{cor:affine}
Let $\Gamma$ be a connected Coxeter graph of affine type other than $\tilde{\mathcal{A}}_n$ $(n\geq1)$, and let $X\subseteq\Phi[\Gamma]$ be $W[\Gamma]$-invariant. Then $H^1(W[\Gamma];K[\mathcal{X}])$ is trivial, that is, every section of $\pi_K:K[\mathcal{X}]\rtimes W[\Gamma]\to W[\Gamma]$ is conjugate to $\iota$ by an element of $K[\mathcal{X}]$.
\end{corollary}
\begin{proof}
The connected affine Coxeter graphs other than $\tilde{\mathcal{A}}_n$ are trees without edges labelled $\infty$, so they satisfy Assumption~\ref{ass1}, and $KVA[\Gamma]$ is torsion-free by \cite[Theorem 6.6]{MR4753773}. The assertion now follows from Theorem~\ref{ML1}.
\end{proof}

We note that, for $\Gamma=\tilde{\mathcal{A}}_n$, the group $KVA[\Gamma]$ is still torsion-free \cite[Theorem 6.6]{MR4753773}. However, Assumption~\ref{ass1} fails ($\tilde{\mathcal{A}}_1$ has an edge labelled $\infty$ and $\tilde{\mathcal{A}}_n$, for $n\geq2$, is a cycle), and hence Theorem~\ref{ML1} does not apply.
\medskip
\section{Automorphisms of virtual Artin groups of spherical type}\label{sec:VAAA}
\begin{figure}[H]
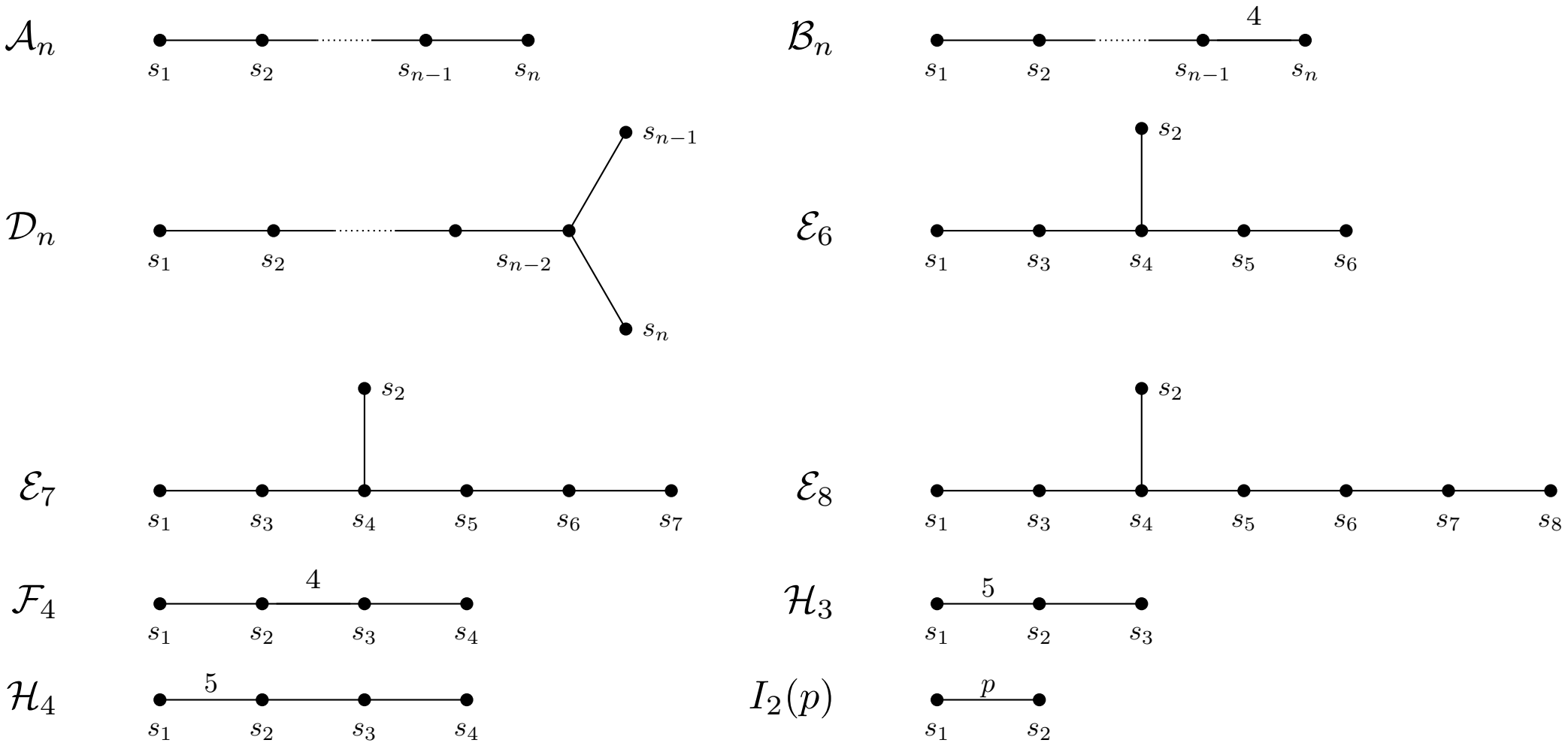

\begin{small}
$$
\begin{aligned}
\A_n\quad\quad &\begin{dynkinDiagram}[labels={s_1,s_2,s_{n-1},s_n}, edge length=0.9cm]{A}{}
\end{dynkinDiagram}& 
\B_n\quad\quad &\begin{dynkinDiagram}[labels={s_1,s_2,s_{n-1},s_n}, edge length=0.9cm]{A}{}
    \draw (root 3) -- node[above=0.3pt] {\tiny 4} (root 4);
\end{dynkinDiagram}&\\
\D_n\quad\quad &\begin{dynkinDiagram}[labels={s_1, s_{2},  ,{~~~s_{n-2}},s_{n-1}, s_{n}}, edge length=1.0cm]{D}{}
\end{dynkinDiagram}&
\E_6 \quad\quad&\begin{dynkinDiagram}[labels={s_1,s_2,s_3,s_4,s_5,s_6}, edge length=0.9cm]{E}{6}
\end{dynkinDiagram}&\\
\E_7 \quad\quad&\begin{dynkinDiagram}[labels={s_1,s_2,s_3,s_4,s_5,s_6,s_7}, edge length=0.9cm]{E}{7}
\end{dynkinDiagram}&
\E_8 \quad\quad&\begin{dynkinDiagram}[labels={s_1,s_2,s_3,s_4,s_5,s_6,s_7,s_8}, edge length=0.9cm]{E}{8}
\end{dynkinDiagram}&\\
\mathcal{F}_4\quad\quad& \begin{dynkinDiagram}[labels={s_1,s_2,s_3,s_4}, edge length=0.9cm]{A}{4}
    \draw (root 2) -- node[above=0.3pt] {\tiny 4} (root 3);
\end{dynkinDiagram}
&
\mathcal{H}_3\quad\quad &\begin{dynkinDiagram}[labels={s_1,s_2,s_3},edge length=0.9cm]{H}{3}
\end{dynkinDiagram}
&\\
\mathcal{H}_4\quad\quad & \begin{dynkinDiagram}[labels={s_1,s_2,s_3,s_4},edge length=0.9cm]{H}{4}
\end{dynkinDiagram}
&
I_2(p)\quad\quad &\dynkin [Coxeter,gonality=p, edge length=0.9cm, labels={s_1,s_2}]I{}&
\end{aligned}
$$
\end{small}
\caption{Coxeter graphs of irreducible finite Coxeter groups.}
\label{fincoxgraph}
\end{figure}

Recall that the finite irreducible Coxeter groups consist of four families: $ \A_n $ for $ n \geq 1 $, $ \B_n $ for $ n \geq 2 $, $ \D_n $ for $ n \geq 4 $, and $ I_2(p) $ for $ p \geq 5 $. Additionally, there are six exceptional groups: $ \E_6 $, $ \E_7 $, $ \E_8 $, $ \mathcal{F}_4 $, $ \mathcal{H}_3 $, and $ \mathcal{H}_4 $ (see Figure~\ref{fincoxgraph}). We note that the labelling of vertices in Figure~\ref{fincoxgraph} is the same as in \cite{MR1890629}.

Further, every finite Coxeter group is a direct product of finitely many of these irreducible groups.
%From now on, $\Gamma$ denotes one of the Coxeter graphs $\A_n$, $\B_n$, $\D_n$ $(n\ge 4)$, $\E_6$, $\E_7$ or $\E_8$, with vertices $s_1,\dots,s_n$ labelled as in Figure~\ref{fincoxgraph}.
 Throughout this section, $\Gamma$ is a connected spherical Coxeter graph, $K=KVA[\Gamma]$, $\Phi=\Phi[\Gamma]$, $\iota=\iota_W$, and $r_s=r_{\alpha_s}=s$ for $s\in S$. Since $\Gamma$ is spherical, $\langle\cdot,\cdot\rangle$ is positive definite, $W=W[\Gamma]$ is a finite reflection group of the Euclidean space $V$, and $\Phi$ is a (possibly non-crystallographic) root system with simple system $\Pi$ in the sense of \cite[Chapter 1]{MR1066460}. For $\alpha\in\Phi$ we write
$$W_\alpha=\{w\in W\mid w(\alpha)=\alpha\}\quad\text{and}\quad\Phi_\alpha=\{\gamma\in\Phi\mid\langle\gamma,\alpha\rangle=0\}.$$
For $J\subseteq S$ we write $\Pi_J=\{\alpha_s\mid s\in J\}$, $W_J=\langle J\rangle$ and $\Phi_J=\Phi\cap\mathrm{span}(\Pi_J)$, which is the root system of $W_J$ with simple system $\Pi_J$ \cite[\S 1.10]{MR1066460}.

If $\Gamma$ is of type $\A_n$, $\D_n$, $\E_6$, $\E_7$, or $\E_8$, then $\Phi$ is a single $W[\Gamma]$-orbit. If $\Gamma=\B_n$, then $\Phi$ has two $W[\Gamma]$-orbits, the long roots and the short roots (Subsection~\ref{subsec:Bn}).

\begin{proposition}[{\cite[pp.~28--29]{thesis}}]\label{proposition autW}
The following assertions hold:
\begin{enumerate}
    \item If $n\geq 3$ is odd, then the outer automorphism group of $W[\B_n]$ is cyclic of order 2 generated by the class of $\theta$.
    \item If $n\geq 4$ is even, then the outer automorphism group of $W[\B_n]$ is the Klein four-group generated by the classes of $\theta$ and $\theta'$.
    \item If $n\geq 5$ is odd, then every automorphism of $W[\D_n]$ is inner, i.e., the outer automorphism group of $W[\D_n]$ is trivial.
    \item If $n\geq 6$ is even, then the outer automorphism group of $W[\D_n]$ is the Klein four-group generated by the classes of $\kappa$ and $\theta'$.
    \item Every automorphism of $W[\E_6]$ and of $W[\E_7]$ is inner, i.e., the outer automorphism groups of $W[\E_6]$ and $W[\E_7]$ are trivial.
    \item The outer automorphism group of $W[\E_8]$ is cyclic of order 2 generated by the class of $\theta'$.
\end{enumerate}
Here, $\theta$ (defined for type $\B_n$) and $\theta'$ are given by
$$
\theta(w)= w\,z^{m(\pi(w))} \quad \text{ and } \quad \theta'(w)=z^{\ell(w)}w,
$$
and $\kappa$ is the graph automorphism of $W[\D_n]$ interchanging $s_{n-1}$ and $s_n$. Further, $\pi(w)$ is the underlying permutation of $w$, $m(\pi(w))=0$ if $\pi(w)$ is even, and $m(\pi(w))=1$ if $\pi(w)$ is odd, and $\ell(w)$ is the length of $w$ with respect to the Coxeter generators $s_1,\dots,s_n$. Here $z=w_0$ is the longest element, which is central for $\B_n$, $\D_n$ ($n$ even), $\E_7$ and $\E_8$. Moreover,
$$
\ell(z)=\begin{cases}
n^2 &\text{ for } \B_n\\
n(n-1) &\text{ for } \D_n\\
63 &\text{ for } \E_7\\
120 &\text{ for } \E_8. \end{cases}
$$
Hence $\theta'$ is an automorphism for $\B_n$ ($n$ even), $\D_n$ ($n$ even) and $\E_8$, since $\ell(z)$ is even in these cases. It is not an automorphism for $\B_n$ ($n$ odd) and $\E_7$, since $\ell(z)$ is odd and hence $\theta'(z)=1$.
\medskip

In terms of the Coxeter generators $s_i$, we have
$$
\theta(s_k)=\begin{cases}
s_k z &\text{ for } k\leq n-1\\
s_k &\text{ for } k=n \end{cases} \quad \text{ and } \quad \theta'(s_k)=z s_k \text{ for all } k,
$$
and
$$
\kappa(s_k)=\begin{cases}
s_n &\text{ for } k=n-1\\
s_{n-1} &\text{ for } k=n\\
s_k &\text{ for } k\leq n-2. \end{cases}
$$
\end{proposition}

\begin{lemma}\label{lem:stab}
Let $\Gamma$ be an irreducible spherical Coxeter graph and $\alpha\in\Phi$. Then $W_\alpha$ is generated by the reflections $r_\gamma$ with $\gamma\in\Phi_\alpha$, the reflection $r_\alpha$ commutes with every element of $W_\alpha$, and $r_\alpha\notin W_\alpha$. Assume moreover that
\begin{itemize}
\item[(H)] the only roots orthogonal to every root of $\Phi_\alpha$ are $\pm\alpha$.
\end{itemize}
Then the following hold.
\begin{enumerate}
\item The only roots fixed by $W_\alpha$ are $\pm\alpha$. Consequently, every $x\in KVA[\Gamma]$ with $y\cdot x=x$ for all $y\in W_\alpha$ lies in $K[\{\delta_\alpha,\delta_{-\alpha}\}]$, which is a free group of rank 2 generated by $\delta_\alpha,\delta_{-\alpha}$.
\item $C_W(W_\alpha)=\langle r_\alpha\rangle\times Z(W_\alpha)$.
\item Let $\Phi_\alpha=\Phi_\alpha^{(1)}\sqcup\cdots\sqcup\Phi_\alpha^{(k)}$ be the decomposition of $\Phi_\alpha$ into irreducible components, let $V_i=\mathrm{span}\bigl(\Phi_\alpha^{(i)}\bigr)$ for $1\le i\le k$, and let $V_0$ be the orthogonal complement of $\mathrm{span}(\Phi_\alpha)$ in $V$. Then
$$
V=V_0\oplus V_1\oplus\cdots\oplus V_k
\qquad\text{and}\qquad \alpha\in V_0 .
$$
Moreover, every $y\in Z(W_\alpha)$ fixes $V_0$ pointwise and acts on each $V_i$ as the scalar $+1$ or the scalar $-1$. In particular, $y$ is determined by the signs $\varepsilon_1,\dots,\varepsilon_k\in\{+1,-1\}$ by which it acts on $V_1,\dots,V_k$. 
\end{enumerate}
\end{lemma}

\begin{proof}
The first assertion is \cite[\S 1.12, Theorem (c)]{MR1066460}. If $y\in W_\alpha$, then $yr_\alpha y^{-1}=r_{y(\alpha)}=r_\alpha$. Moreover, $r_\alpha\notin W_\alpha$ since $r_\alpha(\alpha)=-\alpha$.

(1) A root $\beta$ is fixed by $W_\alpha$ if and only if $\langle\beta,\gamma\rangle=0$ for all $\gamma\in\Phi_\alpha$, hence $\beta=\pm\alpha$ by (H). The second assertion follows from Corollary~\ref{corollary fix W} (applied to $\mathcal{X}=\SK$ and the set of reflections of $W_\alpha$), and $K[\{\delta_\alpha,\delta_{-\alpha}\}]$ is free by Remark~\ref{rmk:infty}.

(2) An element $v\in C_W(W_\alpha)$ preserves the set of roots fixed by $W_\alpha$, which is $\{\pm\alpha\}$ by (1). So $v(\alpha)=\pm\alpha$, and hence $v$ or $r_\alpha v$ lies in $W_\alpha$. Both $v$ and $r_\alpha$ commute with every element of $W_\alpha$, so whichever of $v$, $r_\alpha v$ lies in $W_\alpha$ also lies in $Z(W_\alpha)$. Thus, $v\in\langle r_\alpha\rangle\, Z(W_\alpha)$. The reverse inclusion is clear. Since $r_\alpha\notin W_\alpha$, we have $\langle r_\alpha\rangle\cap Z(W_\alpha)=1$, and the product is direct.

(3) Since the form is positive definite, $V=V_0\oplus\mathrm{span}(\Phi_\alpha)$. The irreducible components of $\Phi_\alpha$ are mutually orthogonal, so $\mathrm{span}(\Phi_\alpha)=V_1\oplus\cdots\oplus V_k$, and hence $V=V_0\oplus V_1\oplus\cdots\oplus V_k$. Moreover, $\alpha\in V_0$, because $\alpha$ is orthogonal to every root in $\Phi_\alpha$.

Let $y\in Z(W_\alpha)$. If $\gamma\in\Phi_\alpha$ and $u\in V_0$, then $\langle u,\gamma\rangle=0$, so $r_\gamma(u)=u-\langle u,\gamma\rangle\gamma=u$. Since $W_\alpha$ is generated by the reflections $r_\gamma$ with $\gamma\in\Phi_\alpha$, every element of $W_\alpha$ fixes $V_0$ pointwise. In particular, $y$ fixes $V_0$ pointwise.

Let $\gamma\in\Phi_\alpha$. Since $r_\gamma\in W_\alpha$ and $y$ is central in $W_\alpha$, we have $r_{y(\gamma)}=y\,r_\gamma\,y^{-1}=r_\gamma$. A reflection determines its root up to sign, so $y(\gamma)=\pm\gamma$. Now let $\gamma,\gamma'\in\Phi_\alpha$ be two roots that are not orthogonal, and write $y(\gamma)=\varepsilon\gamma$ and $y(\gamma')=\varepsilon'\gamma'$ with $\varepsilon,\varepsilon'\in\{\pm1\}$. As $y$ preserves the form,
$$
\langle\gamma,\gamma'\rangle=\langle y(\gamma),y(\gamma')\rangle=\varepsilon\varepsilon'\langle\gamma,\gamma'\rangle .
$$
Since $\langle\gamma,\gamma'\rangle\neq0$, we get $\varepsilon\varepsilon'=1$, that is, $\varepsilon=\varepsilon'$.

Fix $i$ and define a graph on $\Phi_\alpha^{(i)}$ by joining two roots when they are not orthogonal. This graph is connected. Otherwise $\Phi_\alpha^{(i)}$ would be the disjoint union of two nonempty subsets, with every root of one orthogonal to every root of the other, which contradicts the irreducibility of $\Phi_\alpha^{(i)}$. Since the sign is the same for any two adjacent roots, it is the same for all roots of $\Phi_\alpha^{(i)}$. So there is $\varepsilon_i\in\{\pm1\}$ with $y(\gamma)=\varepsilon_i\gamma$ for all $\gamma\in\Phi_\alpha^{(i)}$. These roots span $V_i$ and $y$ is linear, so $y(v)=\varepsilon_i v$ for all $v\in V_i$.

Finally, $y$ is the identity on $V_0$ and multiplication by $\varepsilon_i$ on $V_i$. Since $V=V_0\oplus V_1\oplus\cdots\oplus V_k$ and $W$ acts faithfully on $V$, the element $y$ is determined by $(\varepsilon_1,\dots,\varepsilon_k)$.
\end{proof}

The next lemma determines the Coxeter matrix $\widehat M$ of $KVA[\Gamma]$ for each spherical $\Gamma$.
\begin{lemma}\label{lem:mhat-general}
Let $\Gamma$ be spherical, let $\beta\neq\gamma$ be roots and put $P=\mathrm{span}(\beta,\gamma)$. Then $\hat m_{\beta,\gamma}<\infty$ if and only if $\{\beta,\gamma\}$ is a simple system of the root system $\Phi\cap P$, and in that case $\hat m_{\beta,\gamma}$ is the order of $r_\beta r_\gamma$. In particular, if $\Gamma$ is simply laced and $\beta\neq\pm\gamma$, then $\langle\beta,\gamma\rangle\in\{0,\pm1\}$ and
$$\hat m_{\beta,\gamma}=\begin{cases}2&\text{if }\langle\beta,\gamma\rangle=0,\\ 3&\text{if }\langle\beta,\gamma\rangle=-1,\\ \infty&\text{if }\langle\beta,\gamma\rangle=1,\end{cases}$$
while $\hat m_{\beta,-\beta}=\infty$ for every root $\beta$.
\end{lemma}

\begin{proof}
Suppose that $\hat m_{\beta,\gamma}<\infty$, so that $\beta=\rho(w)(\alpha_s)$ and $\gamma=\rho(w)(\alpha_t)$ with $s\neq t$ and $m_{s,t}<\infty$. Then $\Phi\cap\mathrm{span}(\alpha_s,\alpha_t)=\Phi_{\{s,t\}}$ has simple system $\{\alpha_s,\alpha_t\}$, and applying $\rho(w)$ shows that $\{\beta,\gamma\}$ is a simple system of $\Phi\cap P$. Moreover $r_\beta r_\gamma=w\,st\,w^{-1}$ has order $m_{s,t}=\hat m_{\beta,\gamma}$.

Conversely, suppose that $\{\beta,\gamma\}$ is a simple system of $\Phi\cap P$. Since $\Phi$ is finite and $\delta^\perp\cap P^\perp$ is a proper subspace of $P^\perp$ for every $\delta\in\Phi\setminus P$, there is $\lambda\in P^\perp$ with $\langle\lambda,\delta\rangle\neq0$ for all $\delta\in\Phi\setminus P$, so that $\{\delta\in\Phi\mid\langle\lambda,\delta\rangle=0\}=\Phi\cap P$. Choose $w\in W$ such that $\mu=\rho(w)(\lambda)$ lies in the closed fundamental chamber, that is, $\langle\mu,\alpha_s\rangle\geq0$ for all $s\in S$ \cite[\S 1.12]{MR1066460}. As every positive root is a non-negative combination of simple roots, a root is orthogonal to $\mu$ if and only if it lies in $\Phi_J$, where $J=\{s\in S\mid\langle\mu,\alpha_s\rangle=0\}$. Hence $\rho(w)(\Phi\cap P)=\Phi_J$, and $|J|=2$. Now $\{\rho(w)(\beta),\rho(w)(\gamma)\}$ and $\Pi_J$ are two simple systems of $\Phi_J$, so there is $u\in W_J$ with $\rho(uw)(\beta)=\alpha_{s'}$ and $\rho(uw)(\gamma)=\alpha_{t'}$, where $J=\{s',t'\}$ \cite[\S 1.8]{MR1066460}. By part (b) of the definition of $\widehat M$, $\hat m_{\beta,\gamma}=m_{s',t'}<\infty$.

Let $\Gamma$ be simply laced and $\beta\neq\pm\gamma$. Since $\langle\alpha_s,\alpha_t\rangle\in\{2,0,-1\}$ and roots are integral combinations of simple roots, $\langle\beta,\gamma\rangle\in\mathbb{Z}$, and $|\langle\beta,\gamma\rangle|<2$ by the Cauchy--Schwarz inequality. A simple system has pairwise non-positive inner products \cite[\S 1.3]{MR1066460}, which gives $\hat m_{\beta,\gamma}=\infty$ if $\langle\beta,\gamma\rangle=1$. Let $\delta=a\beta+b\gamma\in\Phi\cap P$, and put $p=\langle\delta,\beta\rangle$, $q=\langle\delta,\gamma\rangle\in\{0,\pm1,\pm2\}$. If $\langle\beta,\gamma\rangle=0$, then $a=p/2$, $b=q/2$ and $a^2+b^2=1$, so $\delta\in\{\pm\beta,\pm\gamma\}$, and $\{\beta,\gamma\}$ is a simple system of $\Phi\cap P$; thus $\hat m_{\beta,\gamma}=2$. If $\langle\beta,\gamma\rangle=-1$, then $a=(2p+q)/3$, $b=(p+2q)/3$ and $\langle\delta,\delta\rangle=2$ gives $p^2+pq+q^2=3$, whence $\delta\in\{\pm\beta,\pm\gamma,\pm(\beta+\gamma)\}$. This is a root system of type $\A_2$ with simple system $\{\beta,\gamma\}$, so $\hat m_{\beta,\gamma}=3$. The last assertion is Remark~\ref{rmk:infty}.
\end{proof}
The following remark describes Lemma~\ref{lem:mhat-general} explicitly for $\Gamma=\B_n$.

\begin{remark}\label{rmk:mhat}
Let $\beta,  \gamma \in \Phi[\B_n]$ be roots such that $\beta \neq \pm \gamma$. Then the possible values for $\langle \beta, \gamma \rangle  $ are $0, \pm 1,$ and  $\pm \sqrt{2}$. If $\langle \beta, \gamma \rangle =-1 $, then $\beta = \eta_1 e_i + \eta_2 e_j$ and $\gamma = -\eta_2 e_j + \eta_3 e_k$, where $i,j,k$ are distinct and $\eta_1,\eta_2,\eta_3 \in \{1, -1\}$. Let $w\in W[\B_n]$ be given by
$$ w(e_i) = \eta_1 e_1, \quad w(e_j) = -\eta_2 e_2, \quad w(e_k) = -\eta_3 e_3.$$
Then $w(\beta)=e_1-e_2=\alpha_1$ and $w(\gamma)=e_2-e_3=\alpha_2$, so $\hat{m}_{\beta,\gamma}=m_{b_1,b_2}=3$.
\par

If $\langle \beta, \gamma \rangle =-\sqrt{2}$, then $\beta = \eta_1 e_i + \eta_2 e_j$ and $\gamma = - \eta_2 \sqrt{2} e_j$, where $\eta_1,\eta_2 \in \{1, -1\}$ (the case where $\beta$ is short and $\gamma$ is long is symmetric). Let $w\in W[\B_n]$ be given by $$ w(e_i) = \eta_1 e_{n-1}, \quad w(e_j) = - \eta_2 e_n.$$
Then $w(\beta)=e_{n-1}-e_n=\alpha_{n-1}$ and $w(\gamma)=\sqrt2\,e_n=\alpha_n$, so $\hat{m}_{\beta,\gamma}=m_{b_{n-1},b_n}=4$.
\par
Since the inner product of two distinct simple roots is non-positive, if $\langle \beta, \gamma \rangle >0$, then $\hat{m}_{\beta, \gamma} = \infty$. Now let $\langle\beta,\gamma\rangle=0$. If the indices of $\beta$ and $\gamma$ are disjoint and at least one of them is long, then $\hat{m}_{\beta, \gamma}=2$; otherwise, $\hat{m}_{\beta, \gamma}=\infty$.  Indeed, as in the previous cases, if the indices are disjoint and at least one root is long, we can find a signed permutation $w\in W[\B_n]$ that sends $(\beta,\gamma)$ to $(\alpha_1,\alpha_3)$ when both roots are long (here $n\geq 4$), and to $(\alpha_{n-2},\alpha_n)$ when $\gamma$ is short, and $m_{b_1,b_3}=m_{b_{n-2},b_n}=2$.   Conversely, if $\langle\beta,\gamma\rangle=0$ and $\hat m_{\beta,\gamma}<\infty$, then $\langle \beta,\gamma\rangle=\langle w\alpha_s,w\alpha_t\rangle = \langle \alpha_s,\alpha_t \rangle$ with $\langle\alpha_s,\alpha_t\rangle=0$, that is, $|s-t|\ge2$. Such a pair has disjoint supports and at most one short root. In particular, two distinct short roots always satisfy $\hat m=\infty$, and $\hat m_{\beta,\gamma}\in\{2,4,\infty\}$ whenever $\beta$ is short.
\end{remark}

We shall follow the labelling of \cite{MR1890629}. More precisely, for $\A_n$, $\alpha_i=e_i-e_{i+1}$ $(1\le i\le n)$; for $\B_n$, $\alpha_i=e_i-e_{i+1}$ $(1\le i\le n-1)$ and $\alpha_n=\sqrt2e_n$; for $\D_n$, $\alpha_i=e_i-e_{i+1}$ $(1\le i\le n-1)$ and $\alpha_n=e_{n-1}+e_n$; for $\E_k$ $(k=6,7,8)$, the vertex $\alpha_4$ has degree three, $\alpha_2$ is attached to $\alpha_4$, and $\alpha_1-\alpha_3-\alpha_4-\alpha_5-\cdots-\alpha_k$ is a path.

\begin{lemma}\label{lem:table}
Let $(\Gamma,s,t,u)$ be $(\B_n,1,2,3)$ with $n\geq4$, or $(\D_n,1,2,3)$ with $n\geq5$, or $(\E_k,1,3,4)$ with $k\in\{6,7,8\}$. Then $m_{s,t}=m_{t,u}=3$ and $m_{s,u}=2$, and $\alpha=\alpha_s$ satisfies $\mathrm{span}(\Phi_\alpha)=\alpha^\perp$, where $\Phi_\alpha=\{\gamma\in\Phi:\langle\gamma,\alpha\rangle=0\}$. In particular, $\alpha$ satisfies (H), and the orthogonal complement of $\mathrm{span}(\Phi_\alpha)$ in $V$ is $\mathbb R\alpha$. Moreover, for $\Gamma=\E_k$ the root system $\Phi_\alpha$ is irreducible.
\end{lemma}

\begin{proof}
The values of $m_{s,t}$, $m_{t,u}$ and $m_{s,u}$ are read from the Coxeter graph. We prove that $\mathrm{span}(\Phi_\alpha)=\alpha^\perp$. This implies the remaining assertions. Indeed, the orthogonal complement of $\mathrm{span}(\Phi_\alpha)$ is then $(\alpha^\perp)^\perp=\mathbb R\alpha$, because the form is nondegenerate, and the only roots in $\mathbb R\alpha$ are $\pm\alpha$, so (H) holds.

\emph{Type $\B_n$.} Here $V=\mathbb R^n$, $\alpha=e_1-e_2$, and $\alpha^\perp=\mathrm{span}(e_1+e_2,e_3,\dots,e_n)$. The roots $e_1+e_2$ and $\sqrt2\,e_p$ with $3\le p\le n$ lie in $\Phi_\alpha$, and they span $\alpha^\perp$.

\emph{Types $\D_n$ and $\E_k$.} Here $\Gamma$ is an irreducible simply laced spherical Coxeter graph of rank $r=n$ or $r=k$. All roots of $\Phi$ form one $W$-orbit. An element $w\in W$ with $w(\alpha)=\tilde\alpha$ maps $\Phi_\alpha$ onto $\Phi_{\tilde\alpha}$ and $\alpha^\perp$ onto $\tilde\alpha^\perp$, where $\tilde\alpha$ is the highest root. So it suffices to prove $\mathrm{span}(\Phi_{\tilde\alpha})=\tilde\alpha^\perp$, and, for $\E_k$, that $\Phi_{\tilde\alpha}$ is irreducible.

Since $\langle\tilde\alpha,\alpha_r\rangle\geq0$ for all simple roots $\alpha_r$, the argument in the proof of Lemma~\ref{lem:mhat-general} shows that $\Phi_{\tilde\alpha}=\Phi_J$, where $J=\{r\in S:\langle\tilde\alpha,\alpha_r\rangle=0\}$. Then $\mathrm{span}(\Phi_{\tilde\alpha})=\mathrm{span}\{\alpha_r:r\in J\}$ has dimension $|J|$. In the extended Dynkin diagram, $J$ is the set of vertices not adjacent to the additional vertex \cite[Plates IV--VII]{MR1890629}. For $\D_n$ and $\E_k$ the additional vertex has exactly one neighbour, so $|J|=r-1=\dim\tilde\alpha^\perp$. Hence $\mathrm{span}(\Phi_{\tilde\alpha})=\tilde\alpha^\perp$. For $\E_6$, $\E_7$, $\E_8$, removing the additional vertex and its neighbour from the extended diagram leaves a connected graph, of type $\A_5$, $\D_6$, $\E_7$, respectively, so $\Phi_{\tilde\alpha}=\Phi_J$ is irreducible.
\end{proof}
\medskip
\medskip

\subsection{Graph automorphisms and the main theorem}

Let $\Aut(\Gamma)$ be the group of automorphisms of the labelled graph $\Gamma$. Each $\kappa\in\Aut(\Gamma)$ acts on $V$ by $\alpha_s\mapsto\alpha_{\kappa(s)}$; this is an isometry preserving $\Phi$, and it induces the graph automorphism $w\mapsto\kappa w\kappa^{-1}$ of $W$, also denoted by $\kappa$. Let $w_0$ be the longest element of $W$. Then $-w_0$ maps $\Pi$ onto itself \cite[Chapter VI, \S1.6]{MR1890629}, so there is $\kappa_0\in\Aut(\Gamma)$, the opposition involution, with $w_0(\alpha_s)=-\alpha_{\kappa_0(s)}$ for all $s$. Moreover $\kappa_0=\id$ if and only if $w_0=-1$. For an arbitrary Coxeter graph $\Gamma$, let $\zeta_\Gamma\in\Aut(VA[\Gamma])$ be defined by $\zeta_\Gamma(\sigma_s)=\sigma_s^{-1}$ and $\zeta_\Gamma(\tau_s)=\tau_s$ for $s\in S$. It is easy to see that this is a well-defined involution. Indeed, inverting both sides of an Artin relation $\Prod_R(\sigma_t,\sigma_s,m)=\Prod_R(\sigma_s,\sigma_t,m)$ gives the same relation for $\sigma_s^{-1},\sigma_t^{-1}$, and each mixed relation has the form $w\sigma_sw^{-1}=\sigma_u$ with $w$ a word in the $\tau$'s, which implies $w\sigma_s^{-1}w^{-1}=\sigma_u^{-1}$. Since $\zeta_\Gamma$ commutes with the action of $W[\Gamma]$, we have $\zeta_\Gamma(\delta_\beta)=\delta_\beta^{-1}$ for every root $\beta$. We call $\zeta_\Gamma$ the \emph{mirror involution}.

\begin{lemma}\label{lem:graphaut}
Let $\Gamma$ be a connected spherical Coxeter graph. Then the following assertions hold:
\begin{enumerate}
\item Every $\kappa\in\Aut(\Gamma)$ defines an automorphism $\tilde\kappa$ of $VA[\Gamma]$ by $\tilde\kappa(\sigma_s)=\sigma_{\kappa(s)}$ and $\tilde\kappa(\tau_s)=\tau_{\kappa(s)}$. It satisfies $\tilde\kappa(\delta_\beta)=\delta_{\kappa(\beta)}$, $\tilde\kappa\circ\iota=\iota\circ\kappa$, $\pi_K\circ\tilde\kappa=\kappa\circ\pi_K$ and $\pi_P\circ\tilde\kappa=\kappa\circ\pi_P$.
\item The assignment $\sigma_s\mapsto\delta_{-\alpha_s}=\tau_s\sigma_s\tau_s$, $\tau_s\mapsto\tau_s$ extends to an automorphism $\zeta_1$ of $VA[\Gamma]$, and $\zeta_1=c_{\iota(w_0)}\circ\tilde\kappa_0$. In particular, $\zeta_1$ is inner if $w_0=-1$.
\item The map $\mathbb{Z}_2\times\Aut(\Gamma)\to\Out(VA[\Gamma])$, $(a,\kappa)\mapsto[\zeta_\Gamma^a\tilde\kappa]$, is an injective homomorphism.
\end{enumerate}
\end{lemma}

\begin{proof}
(1) Since $m_{\kappa(s),\kappa(t)}=m_{s,t}$, $\tilde\kappa$ permutes the defining relations, and $\widetilde{\kappa^{-1}}$ is its inverse. If $\beta=\rho(w)(\alpha_s)$, then $\tilde\kappa(\delta_\beta)=\iota(\kappa w\kappa^{-1})\sigma_{\kappa(s)}\iota(\kappa w\kappa^{-1})^{-1}=\delta_{\kappa w\kappa^{-1}(\alpha_{\kappa(s)})}=\delta_{\kappa(\beta)}$. The remaining identities are checked on generators.

(2) For $s\in S$ we have $w_0\kappa_0(s)w_0=r_{w_0(\alpha_{\kappa_0(s)})}=r_{-\alpha_s}=s$, so $c_{\iota(w_0)}(\tau_{\kappa_0(s)})=\tau_s$ and $c_{\iota(w_0)}(\sigma_{\kappa_0(s)})=\delta_{w_0(\alpha_{\kappa_0(s)})}=\delta_{-\alpha_s}$. Hence $c_{\iota(w_0)}\circ\tilde\kappa_0$ is the asserted automorphism. If $w_0=-1$, then $\kappa_0=\id$.

(3) The automorphisms $\zeta_\Gamma$ and $\tilde\kappa$ commute, and $\kappa\mapsto\tilde\kappa$ is a homomorphism, so the map is a homomorphism. Suppose $\zeta_\Gamma^a\tilde\kappa=c_g$. The homomorphism $f:VA[\Gamma]\to\mathbb{Z}$, $\sigma_s\mapsto1$, $\tau_s\mapsto0$, satisfies $f\circ c_g=f$, $f\circ\tilde\kappa=f$ and $f\circ\zeta_\Gamma=-f$, so $a=0$. Write $g=k\,\iota(v)$ with $k\in K$ and $v\in W$. Applying $\pi_K$ gives $\kappa=c_v$ on $W$, so $c_g(\tau_s)=k\,\tau_{\kappa(s)}k^{-1}$, which equals $\tilde\kappa(\tau_s)=\tau_{\kappa(s)}$ only if $\kappa(s)\cdot k=k$. Thus, $k$ is fixed by all of $W$, and $k=1$ by Corollary~\ref{corollary fix W}. Now $c_{\iota(v)}(\sigma_s)=\delta_{v(\alpha_s)}$ equals $\sigma_{\kappa(s)}=\delta_{\alpha_{\kappa(s)}}$, so $v(\Pi)=\Pi$, whence $v=1$ \cite[\S 1.8]{MR1066460} and $\kappa=\id$.
\end{proof}

\begin{remark}\label{rmk:autbn}
For $\Gamma=\B_n$ we write $\zeta_2=\zeta_{\B_n}$, so that $\zeta_2(\sigma_i)=\sigma_i^{-1}$ and $\zeta_2(\tau_i)=\tau_i$ for $1\le i\le n$. Since $w_0=z=-1$, Lemma~\ref{lem:graphaut}(2) shows that the automorphism $\zeta_1$ of $VA[\B_n]$ given by $\zeta_1(\sigma_i)=\tau_i\sigma_i\tau_i$ and $\zeta_1(\tau_i)=\tau_i$ $(1\le i\le n)$ is the inner automorphism $c_{\iota(z)}$, while $\zeta_2$ is not inner by Lemma~\ref{lem:graphaut}(3).
\end{remark}
\medskip

\begin{lemma}\label{lem:reversal}
Let $\Gamma$ be a Coxeter graph, let $H\le W[\Gamma]$ be a subgroup and let $x\in KVA[\Gamma]$ satisfy $h\cdot x=x$ for all $h\in H$. Suppose that for every root $\beta$ there is an involution $h\in H$ with $h(\beta)=-\beta$. Then $x=1$.
\end{lemma}
\begin{proof}
Suppose $x\neq1$ and let $J=\mathrm{supp}(x)$, a finite non-empty set of roots. For $h\in H$ we have $x=h\cdot x\in K[J]\cap K[h(J)]=K[J\cap h(J)]$ by Lemma~\ref{lem:VDL-intersection}, so $J\subseteq h(J)$ by minimality, and hence $h(J)=J$. Let $\beta\in J$ and choose an involution $h\in H$ with $h(\beta)=-\beta$; then $-\beta\in J$. By Lemma~\ref{decompostion-artin} and Remark~\ref{rmk:infty},
$$K[J]=K[J\setminus\{\beta\}]*_{K[J\setminus\{\pm\beta\}]}K[J\setminus\{-\beta\}],$$
and $h$ induces an automorphism of order $2$ of $K[J]$ interchanging the two factors. By Lemma~\ref{3.6}, $x\in K[J\setminus\{\pm\beta\}]$, which contradicts the minimality of $J$.
\end{proof}

\begin{lemma}[Commuting pairs]\label{lem:A}
Let $s,u\in S$ with $m_{s,u}=2$, and put $A=\delta_{\alpha_s}$, $B=\delta_{-\alpha_s}$, $\Lambda=\delta_{\alpha_u}$, $\Lambda'=\delta_{-\alpha_u}$. Then $\widehat{m}_{X,Y}=2$ for all $X\in\{A,B\}$ and $Y\in\{\Lambda,\Lambda'\}$, and $\widehat{m}_{A,B}=\widehat{m}_{\Lambda,\Lambda'}=\infty$. Hence the subgroup $\langle A,B,\Lambda,\Lambda'\rangle$ of $\mathrm{KVA}[\Gamma]$ generated by $A,B,\Lambda,\Lambda'$ is isomorphic to $F(A,B)\times F(\Lambda,\Lambda')$, where $F(x,y)$ denotes the free group on $x$ and $y$, and there is a homomorphism
$$
\varphi\colon \langle A,B,\Lambda,\Lambda'\rangle\to\mathbb{Z},\qquad A\mapsto1,\ \ B,\Lambda,\Lambda'\mapsto0 .
$$
\end{lemma}

\begin{proof}
Since $m_{s,u}=2$, the reflections $r_s$ and $r_u$ fix $\alpha_u$ and $\alpha_s$, respectively. Applying $w\in\{1,r_s,r_u,r_sr_u\}$ to the pair $(\alpha_s,\alpha_u)$ gives the pairs $(\pm\alpha_s,\pm\alpha_u)$, so $\widehat m_{X,Y}=m_{s,u}=2$ by case (b) of the definition of $\widehat M$. Moreover $\widehat m_{A,B}=\widehat m_{\Lambda,\Lambda'}=\infty$ by Remark~\ref{rmk:infty}. By Lemma~\ref{lem:VDL-intersection}, $\langle A,B,\Lambda,\Lambda'\rangle$ is the Artin group with this Coxeter matrix, which is $F(A,B)\times F(\Lambda,\Lambda')$, and $\varphi$ is well defined since it respects the commutation relations.
\end{proof}

Throughout Lemmas~\ref{lem:centraltwist}--\ref{lem:A2} below, $\Gamma$ is a spherical Coxeter graph, $X\subseteq\Phi$ is a $W$-invariant set of roots, $\mathcal{X}=\{\delta_\beta\mid\beta\in X\}$, and
$$G_X=K[\mathcal{X}]\rtimes\iota(W)\le VA[\Gamma],$$
so that $G_\Phi=VA[\Gamma]$. Note that $G_X\cap K=K[\mathcal{X}]$, and that $\sigma_s=\delta_{\alpha_s}\in G_X$ whenever $\alpha_s\in X$. For $\psi\in\Aut(G_X)$ and $s\in S$ with $\alpha_s\in X$, we write $\psi(\sigma_s)=x_s\,\iota(w_s)$ with $w_s=\pi_K(\psi(\sigma_s))$ and $x_s\in K[\mathcal{X}]$. We shall repeatedly use the following observation: if $\psi\circ\iota=\iota\circ\eta$ for some $\eta\in\Aut(W)$ and $\sigma_s$ commutes with $\iota(y)$, $y\in W$, then $\eta(y)\cdot x_s=x_s$ and $w_s$ commutes with $\eta(y)$; this follows by comparing the $K$- and $W$-components of $\psi(\sigma_s)\,\iota(\eta(y))=\iota(\eta(y))\,\psi(\sigma_s)$. In particular, $\sigma_s$ commutes with $\iota(W_{\alpha_s})$, since $\iota(y)\sigma_s\iota(y)^{-1}=\delta_{y(\alpha_s)}=\sigma_s$ for $y\in W_{\alpha_s}$. For a homomorphism $\chi:W\to\mathbb{Z}_2$ and a central involution $z\in W$ with $\chi(z)=0$, the map $\eta_\chi(w)=w\,z^{\chi(w)}$ is an automorphism of $W$, which we call a \emph{central twist}. In the simply laced case $\mathrm{Hom}(W,\mathbb{Z}_2)=\{0,\mathrm{sgn}\}$ with $\mathrm{sgn}(w)=\ell(w)\bmod2$, and $\eta_{\mathrm{sgn}}=\theta'$ is the automorphism $w\mapsto z^{\ell(w)}w$ of Proposition~\ref{proposition autW}; it exists if and only if $-1=w_0\in W$ and $\ell(w_0)=|\Phi|/2$ is even.

\begin{lemma}[Central twists]\label{lem:centraltwist}
Assume that $-1\in W$, let $\eta=\eta_\chi$ be a central twist with $z=-1$, and let $s\in S$ with $\alpha_s\in X$. Suppose that for every root $\beta$ there is an involution $y\in W_{\alpha_s}$ with $y(\beta)=\beta$ and $\chi(y)=1$. Then there is no $\psi\in\Aut(G_X)$ with $\psi\circ\iota=\iota\circ\eta$.
\end{lemma}

\begin{proof}
Suppose $\psi\circ\iota=\iota\circ\eta$. For $y\in W_{\alpha_s}$, $\sigma_s$ commutes with $\iota(y)$, so $\psi(\sigma_s)$ commutes with $\iota(\eta(y))$, and hence $\eta(y)\cdot x_s=x_s$. Given $\beta$, let $y$ be as in the hypothesis. Then $h=\eta(y)=-y$ is an involution of $\eta(W_{\alpha_s})$ with $h(\beta)=-\beta$. By Lemma~\ref{lem:reversal}, applied to $x_s\in K[\mathcal{X}]\subseteq K$ and $H=\eta(W_{\alpha_s})$, we get $x_s=1$. So $\psi(\sigma_s)=\iota(w_s)$ has finite order, which is impossible since $\sigma_s$ has infinite order (its image under the homomorphism $f$ of Lemma~\ref{lem:graphaut}(3) is $1$).
\end{proof}

For a reduced word $f=f(a,b)$ in the free group $F(a,b)$ and elements $g,h$ of a group, $f(g,h)$ denotes the element obtained by substituting $a\mapsto g$, $b\mapsto h$, and $e(f)\in\mathbb{Z}$ denotes the exponent sum of $f$. Let $e_a(f),e_b(f)$ be the exponent sums of $a,b$ in $f$, with $e(f)=e_a(f)+e_b(f)$.

\begin{lemma}\label{lemma:twoword}
    Let $\Gamma$ be a Coxeter graph and let $\alpha$ and $\beta$ be two roots such that $\beta \neq \pm \alpha$. Then $\delta_\alpha^{\ell_1}\delta_\beta^{\ell_2}=1$ if and only if $\ell_1=\ell_2=0$.
\end{lemma}
\begin{proof}
If $\ell_1=\ell_2=0$, then $\delta_\alpha^{\ell_1}\delta_\beta^{\ell_2}=1$. Conversely, assume $\delta_\alpha^{\ell_1}\delta_\beta^{\ell_2}=1$. Set $\ell_i = 2t_i+\epsilon_i$, where $t_i \in \mathbb Z$ and $\epsilon_i \in \{0,1\}.$ Then, 
$$
\pi_P(\delta_\alpha^{\ell_1}\delta_\beta^{\ell_2})=r_\alpha^{\epsilon_1}r_\beta^{\epsilon_2}=1.
$$
If exactly one of $\epsilon_1,\epsilon_2$ equals $1$, then $r_\alpha=1$ or $r_\beta=1$, which is impossible. If $\epsilon_1=\epsilon_2=1$, then $r_\alpha=r_\beta$, which forces $\beta=\pm\alpha$, contrary to the hypothesis. Hence, $\epsilon_1=\epsilon_2=0$ and $\delta_\alpha^{\ell_1}\delta_\beta^{\ell_2} = (\delta_\alpha^2)^{t_1}(\delta_\beta^2)^{t_2}=1$. Since $K[\{\delta_\alpha,\delta_\beta\}]$ is an Artin group, by \cite{MR1839284}, the subgroup generated by $\{\delta_\alpha^2,\delta_\beta^2\}$ is a free group on $\{\delta_\alpha^2,\delta_\beta^2\}$ if $\hat m_{\alpha,\beta}\neq 2$,
and is a free abelian group on $\{\delta_\alpha^2,\delta_\beta^2\}$ if $\hat m_{\alpha,\beta}=2$. Therefore,  $t_1=t_2=0$, and hence $\ell_1=\ell_2=0$. This completes the proof of the lemma.
\end{proof}

\begin{lemma}\label{lem:SL2}
Let $\mathcal{A}=\langle a_1,a_2,a_3\mid a_ia_ja_i=a_ja_ia_j \text{ for } i\neq j\rangle$ be the Artin group of type $\tilde \A_2$, and let $p,q\in\mathbb{Z}$. If $a_1^pa_2^qa_3^p= a_3^pa_2^qa_1^p$, then $p(p+q)=0$.
\end{lemma}
\begin{proof}
The assignment $a_1,a_2\mapsto P=\left(\begin{smallmatrix}1&1\\0&1\end{smallmatrix}\right)$, $a_3\mapsto Q=\left(\begin{smallmatrix}1&0\\-1&1\end{smallmatrix}\right)$ defines a homomorphism $\mathcal{A}\to \SL_2(\mathbb{Z})$, since $PQP=QPQ$. With $s=p+q$, the two elements are mapped to
$$P^{s}Q^p=\begin{pmatrix}1-sp&s\\-p&1\end{pmatrix}\quad\text{and}\quad Q^pP^{s}=\begin{pmatrix}1&s\\-p&1-sp\end{pmatrix},$$
which are equal only if $sp=0$.
\end{proof}

\begin{lemma}[Two Coxeter images]\label{lem:Br}
Let $\psi\in\Aut(G_X)$ satisfy $\psi\circ\iota=\iota$, let $s,t\in S$ with $m_{s,t}=3$ and $\alpha_s\in X$, and suppose $x_s=f(\delta_{\alpha_s},\delta_{-\alpha_s})$ with $e(f)$ odd. Then $\psi(\sigma_t)=\big(st\cdot x_s\big)\,\iota(st\,w_s\,ts)$, and for each $v\in\{w_s,\ r_sw_s\}$ the elements $v$ and $v'=st\,v\,ts$ satisfy $vv'v=v'vv'$.
\end{lemma}

\begin{proof}
The mixed relation for $m_{s,t}=3$ gives $\sigma_t=\iota(st)\sigma_s\iota(st)^{-1}$ (note that $st(\alpha_s)=\alpha_t$, so $\alpha_t\in X$), which yields the first assertion. The homomorphisms $\pi_K\circ\psi$ and $\pi_P\circ\psi$ from $G_X$ to $W$ restrict to the identity on $\iota(W)$, and they map $\sigma_s$ to $w_s$ and to $\pi_P(x_s)w_s=r_s^{e(f)}w_s=r_sw_s$, respectively, as $\pi_P(\delta_{\pm\alpha_s})=r_s$. They map $\sigma_t$ to the conjugates of these elements by $st$, and the braid relation $\sigma_s\sigma_t\sigma_s=\sigma_t\sigma_s\sigma_t$ gives the claim.
\end{proof}

\begin{lemma}[Distance two]\label{lem:98}
Let $\psi\in\Aut(G_X)$ satisfy $\psi\circ\iota=\iota$. Let $s,u\in S$ with $m_{s,u}=2$ and $\alpha_s\in X$, and assume there is $g\in W$ with $g(\alpha_s)=\alpha_u$ and $g(\alpha_u)=\varepsilon\alpha_s$ for some $\varepsilon\in\{\pm1\}$. Suppose $x_s=f(\delta_{\alpha_s},\delta_{-\alpha_s})$ with $e(f)$ odd. Then $w_s(\alpha_u)\ne-\alpha_u$.
\end{lemma}
\begin{proof}
Put $A=\delta_{\alpha_s}$, $B=\delta_{-\alpha_s}$, $\Lambda=\delta_{\alpha_u}$ and $\Lambda'=\delta_{-\alpha_u}$. Since $g(\alpha_s)=\alpha_u$, we have $\sigma_u=\iota(g)\sigma_s\iota(g)^{-1}$, and since $\psi\circ\iota=\iota$ we get $\psi(\sigma_u)=(g\cdot x_s)\iota(w_u)$ with $w_u=gw_sg^{-1}$ and $g\cdot x_s=f(\delta_{\alpha_u},\delta_{-\alpha_u})=f(\Lambda,\Lambda')$. Suppose $w_s(\alpha_u)=-\alpha_u$. Then $w_s\cdot f(\Lambda,\Lambda')=f(\Lambda',\Lambda)$. Moreover $g^{-1}(\alpha_s)=\varepsilon\alpha_u$, so $w_u(\alpha_s)=g\,w_s(\varepsilon\alpha_u)=-\varepsilon\,g(\alpha_u)=-\alpha_s$, and hence $w_u\cdot f(A,B)=f(B,A)$. Apply $\psi$ to $\sigma_s\sigma_u=\sigma_u\sigma_s$ and compare $KVA[\Gamma]$-components:
$$
f(A,B)\,f(\Lambda',\Lambda)=f(\Lambda,\Lambda')\,f(B,A)\quad\text{in }K[\{A,B,\Lambda,\Lambda'\}].
$$
Apply the homomorphism $\varphi$ of Lemma~\ref{lem:A}. The left side goes to $e_a(f)$ and the right side to $e_b(f)$. So $e_a(f)=e_b(f)$ and $e(f)=2e_a(f)$ is even, a contradiction.
\end{proof}

\begin{lemma}[The $A_2$ configuration]\label{lem:A2}
Let $\psi\in\Aut(G_X)$ satisfy $\psi\circ\iota=\iota$, let $s,t\in S$ with $m_{s,t}=3$ and $\alpha_s\in X$, and suppose that $x_s=f(\delta_{\alpha_s},\delta_{-\alpha_s})$ with $e(f)=\pm1$ and $w_s\in\{1,r_s\}$. Then $w_s=1$ and $\psi(\sigma_s)=\delta_{c\alpha_s}^{\epsilon}$ for some $c,\epsilon\in\{\pm1\}$.
\end{lemma}

\begin{proof}
Put $A,B,C,D,E,F=\delta_\beta$ for $\beta=\alpha_s,-\alpha_s,\alpha_t,-\alpha_t,\alpha_s+\alpha_t,-(\alpha_s+\alpha_t)$, respectively; these six elements lie in $K[\mathcal{X}]$, since $X$ is $W$-invariant. The six roots form $\Phi_{\{s,t\}}=\Phi\cap\mathrm{span}(\alpha_s,\alpha_t)$, a root system of type $\A_2$ in which two roots have inner product $-1$ precisely when they are distinct and lie both in $\{\alpha_s,\alpha_t,-(\alpha_s+\alpha_t)\}$ or both in $\{-\alpha_s,-\alpha_t,\alpha_s+\alpha_t\}$. Two roots of $\Phi_{\{s,t\}}$ with inner product $-1$ form a simple system of $\Phi_{\{s,t\}}$, and the corresponding reflections generate a group of order $6$, while two distinct roots with inner product $\geq 0$ do not form a simple system, since the roots of a simple system have pairwise non-positive inner products and a simple system of a root system of type $\A_2$ consists of two roots at angle $2\pi/3$ \cite[\S 1.3]{MR1066460}. Hence, by Lemma~\ref{lem:mhat-general}, $\hat m=3$ for any two of $A,C,F$ and for any two of $B,D,E$, and $\hat m=\infty$ for all other pairs; for the antipodal pairs $\{A,B\}$, $\{C,D\}$, $\{E,F\}$ this is Remark~\ref{rmk:infty}. By Lemma~\ref{decompostion-artin}, applied with $\mathcal{Y}=\emptyset$,
$$K[\{A,\dots,F\}]=\mathcal{G}_1*\mathcal{G}_2,\qquad \mathcal{G}_1=K[\{A,C,F\}],\quad \mathcal{G}_2=K[\{B,D,E\}],$$
and $\mathcal{G}_1$ and $\mathcal{G}_2$ are Artin groups of type $\tilde \A_2$.
\par

We have $st(\alpha_s)=\alpha_t$, $s(\alpha_t)=t(\alpha_s)=\alpha_s+\alpha_t$ and $t(\alpha_s+\alpha_t)=\alpha_s$. By Lemma~\ref{lem:Br}, $\psi(\sigma_t)=x_t\,\iota(w_t)$ with $x_t=st\cdot x_s=f(C,D)$ and $w_t=st\,w_s\,ts$; thus $w_t=1$ if $w_s=1$, and $w_t=stst s=t=r_t$ if $w_s=r_s$, using $sts=tst$. Applying $\psi$ to $\sigma_s\sigma_t\sigma_s=\sigma_t\sigma_s\sigma_t$ and moving all elements of $\iota(W)$ to the right, we get
\begin{equation}\label{w1-1}
x_s\,(w_s\cdot x_t)\,(w_sw_t\cdot x_s)\;=\;x_t\,(w_t\cdot x_s)\,(w_tw_s\cdot x_t)\quad\text{in } K[\mathcal{X}].
\end{equation}
Write $p=e_a(f)$ and $q=e_b(f)$, so that $p+q=e(f)=\pm1$.
\par

\emph{$w_s=r_s$ is impossible.} In this case $w_s=s$ and $w_t=t$, and the computation of the action of $s$, $t$, $st$ and $ts$ on the six roots above shows that \eqref{w1-1} reads
$$f(A,B)\,f(E,F)\,f(C,D)=f(C,D)\,f(E,F)\,f(A,B).$$
The retraction of $\mathcal{G}_1*\mathcal{G}_2$ onto $\mathcal{G}_1$ that kills $\mathcal{G}_2$ maps $f(A,B)$, $f(E,F)$ and $f(C,D)$ to $A^p$, $F^q$ and $C^p$, respectively, so $A^pF^qC^p=C^pF^qA^p$ in $\mathcal{G}_1$. By Lemma~\ref{lem:SL2}, applied with $(a_1,a_2,a_3)=(A,F,C)$, we get $p(p+q)=0$. Similarly, the retraction onto $\mathcal{G}_2$ gives $B^qE^pD^q=D^qE^pB^q$ in $\mathcal{G}_2$, and Lemma~\ref{lem:SL2}, applied with $(a_1,a_2,a_3)=(B,E,D)$, gives $q(p+q)=0$. Since $p+q=\pm1$, we get $p=q=0$, a contradiction.
\par

\emph{The case $w_s=1$.} Then $w_t=1$, and \eqref{w1-1} reads $f(A,B)\,f(C,D)\,f(A,B)=f(C,D)\,f(A,B)\,f(C,D)$ in $\mathcal{G}_1*\mathcal{G}_2$. Write the reduced word $f$ as a product of $r\geq1$ syllables, that is, non-trivial powers of $a$ and $b$ alternately. Since $a$ is sent to $A$ or $C$, which lie in $\mathcal{G}_1$, and $b$ is sent to $B$ or $D$, which lie in $\mathcal{G}_2$, the words $f(A,B)$ and $f(C,D)$ are in reduced form in $\mathcal{G}_1*\mathcal{G}_2$, with $r$ syllables each. Suppose that $r\geq2$. At each junction between two consecutive factors of either side, the two adjacent syllables either lie in different free factors, or lie in the same free factor and merge into an element $\delta_\mu^k\delta_\nu^l$ with $\{\mu,\nu\}=\{\pm\alpha_s,\pm\alpha_t\}$ suitably signed, $\mu\neq\pm\nu$ and $k,l\neq0$, which is non-trivial by Lemma~\ref{lemma:twoword}. Since $r\ge2$, merges at different junctions involve different syllables, and after merging consecutive syllables still lie in different free factors. Hence the reduced form of the left-hand side begins with the first syllable of $f(A,B)$, which is a non-trivial power of $A$ or of $B$, while that of the right-hand side begins with the corresponding power of $C$ or of $D$. By the uniqueness of reduced forms in a free product (Theorem~\ref{thm:normalform} with trivial amalgamated subgroup), these first syllables coincide, so that $A^k=C^k$ or $B^k=D^k$ for some $k\neq0$, which contradicts Lemma~\ref{lemma:twoword}. Hence $r=1$, that is, $f=a^{k}$ or $f=b^{k}$ with $k=e(f)=\pm1$. Therefore $\psi(\sigma_s)=x_s=\delta_{c\alpha_s}^{\epsilon}$ with $c,\epsilon\in\{\pm1\}$.
\end{proof}

Although the first part of the following result is well-known to experts, we provide a proof for completeness.

\begin{lemma}[Abelianisation]\label{lem:910}
Let $\Gamma_{\mathrm{odd}}$ be the graph on $S$ with an edge $\{s,t\}$ if and only if $m_{s,t}$ is odd, and let $\mathcal C$ be its set of connected components. Then
$$
H_1(VA[\Gamma];\mathbb{Z})\cong\mathbb{Z}^{(\mathcal C)}\oplus(\mathbb{Z}_2)^{(\mathcal C)},
$$
with $[\sigma_s]=[\sigma_t]$ if and only if $s,t$ lie in the same component, and the classes $\varepsilon_C=[\sigma_s]$ $(s\in C)$ form a basis of the free part. Moreover $[\delta_\beta]=[\sigma_s]$ whenever $\beta\in W\alpha_s$. Consequently, if $\psi\in\mathrm{Aut}(VA[\Gamma])$, $\psi(\sigma_s)=x_s\,\iota(w_s)$ and $x_s=f(\delta_{\alpha_s},\delta_{-\alpha_s})$ for some $f\in F(a,b)$, then $e(f)=\pm1$.
\end{lemma}

\begin{proof}
The group $H_1(VA[\Gamma];\mathbb{Z})$ is the abelian group generated by the classes $[\sigma_s]$ and $[\tau_s]$ for $s\in S$, subject to the abelianisations of the defining relations. Let $s\neq t$ with $m=m_{s,t}<\infty$.
\par

The relation $\mathrm{Prod}_{\mathrm R}(\sigma_t,\sigma_s,m)=\mathrm{Prod}_{\mathrm R}(\sigma_s,\sigma_t,m)$ has two sides of length $m$. If $m$ is even, each side contains $\sigma_s$ and $\sigma_t$ exactly $m/2$ times, so the relation becomes trivial. If $m$ is odd, one side contains $\sigma_s$ exactly $(m+1)/2$ times and $\sigma_t$ exactly $(m-1)/2$ times, and the other side the reverse, so the relation becomes $[\sigma_s]=[\sigma_t]$. In the same way, the relation $\mathrm{Prod}_{\mathrm R}(\tau_t,\tau_s,m)=\mathrm{Prod}_{\mathrm R}(\tau_s,\tau_t,m)$ becomes trivial if $m$ is even and $[\tau_s]=[\tau_t]$ if $m$ is odd, and $\tau_s^2=1$ becomes $2[\tau_s]=0$.
\par

The mixed relation $\mathrm{Prod}_{\mathrm R}(\tau_s,\tau_t,m-1)\,\sigma_s=\sigma_u\,\mathrm{Prod}_{\mathrm R}(\tau_s,\tau_t,m-1)$, where $u=s$ if $m$ is even and $u=t$ if $m$ is odd, has the same word in the $\tau$'s on both sides, so it becomes $[\sigma_s]=[\sigma_u]$. This is trivial if $m$ is even, and it is $[\sigma_s]=[\sigma_t]$ if $m$ is odd.
\par

Hence no relation links the classes $[\sigma_s]$ with the classes $[\tau_s]$, and
$$
H_1(VA[\Gamma];\mathbb{Z})=A\oplus B,
$$
where $A$ is generated by the classes $[\sigma_s]$ subject only to $[\sigma_s]=[\sigma_t]$ for the edges $\{s,t\}$ of $\Gamma_{\mathrm{odd}}$, and $B$ is generated by the classes $[\tau_s]$ subject only to $[\tau_s]=[\tau_t]$ for these edges and to $2[\tau_s]=0$. Therefore $A\cong\mathbb{Z}^{(\mathcal C)}$, with basis the classes $\varepsilon_C=[\sigma_s]$ $(s\in C)$ and with $[\sigma_s]=[\sigma_t]$ if and only if $s,t$ lie in the same component, and $B\cong(\mathbb{Z}_2)^{(\mathcal C)}$. Since $A$ is free abelian and $B$ is a $2$-group, $B$ is the torsion subgroup $T$ of $H_1(VA[\Gamma];\mathbb{Z})$, and $H_1(VA[\Gamma];\mathbb{Z})/T\cong A$.
\par

If $\beta=\rho(w)(\alpha_s)$, then $\delta_\beta=\iota(w)\sigma_s\iota(w)^{-1}$ is conjugate to $\sigma_s$, so $[\delta_\beta]=[\sigma_s]$. In particular $[\delta_{-\alpha_s}]=[\sigma_s]$, since $-\alpha_s=\rho(s)(\alpha_s)$.
\par

Now let $\psi$, $x_s$, $f$ be as in the statement, and let $C$ be the component of $\Gamma_{\mathrm{odd}}$ containing $s$. Let $e_a(f)$ and $e_b(f)$ be the exponent sums of $a$ and $b$ in $f$, so that $e(f)=e_a(f)+e_b(f)$. Then
$$
[x_s]=e_a(f)[\delta_{\alpha_s}]+e_b(f)[\delta_{-\alpha_s}]=e(f)\,[\sigma_s]=e(f)\,\varepsilon_C ,
$$
and $[\iota(w_s)]\in T$, because $\iota(w_s)$ is a product of elements $\tau_r$ and $2[\tau_r]=0$. Let $\psi_*$ be the automorphism of $H_1(VA[\Gamma];\mathbb{Z})$ induced by $\psi$. It preserves the torsion subgroup $T$, so it induces an automorphism $\overline{\psi}$ of $H_1(VA[\Gamma];\mathbb{Z})/T\cong A$, and $[\psi(\sigma_s)]=[x_s]+[\iota(w_s)]$ gives $\overline{\psi}(\varepsilon_C)=e(f)\,\varepsilon_C$. Applying $\overline{\psi}^{-1}$, we get
$$
\varepsilon_C=e(f)\,\overline{\psi}^{-1}(\varepsilon_C).
$$
Since $\varepsilon_C$ is a basis element of the free abelian group $A$, its coordinate along $\varepsilon_C$ equals $1$, and this coordinate is divisible by $e(f)$. Hence, we have $e(f)=\pm1$.
\end{proof}

\begin{lemma}[Short roots of $\B_n$]\label{lem:Bshort}
Let $n\geq3$ and let $\psi\in\mathrm{Aut}(VA[\B_n])$ satisfy $\psi\circ\iota=\iota$ and $\psi(\sigma_i)=\sigma_i$ for $1\le i\le n-1$. Then $\psi=\mathrm{id}$.
\end{lemma}

\begin{proof}
Put $S=\delta_{\alpha_n}$, $S'=\delta_{-\alpha_n}$, $A=\delta_{\alpha_1}$, $B=\delta_{-\alpha_1}$, $\Delta=\delta_{e_{n-1}-e_n}=\sigma_{n-1}$ and $\Delta'=\delta_{e_{n-1}+e_n}=b_n\cdot\Delta$. The roots orthogonal to $\alpha_n$ are $\pm e_i\pm e_j$ and $\pm\sqrt2\,e_i$ with $i,j\le n-1$; they form an irreducible system of type $\B_{n-1}$ spanning $\alpha_n^\perp$, and $W_{\alpha_n}=W[\B_{n-1}]$. Since $\sigma_n$ commutes with $\iota(W_{\alpha_n})$, Lemmas~\ref{lem:stab} and~\ref{lem:910} give $\psi(\sigma_n)=v\,\iota(w_n)$ with $v\in F(S,S')$, $e(v)=\pm1$ and $w_n\in C_W(W_{\alpha_n})=\langle b_n\rangle\times Z(W[\B_{n-1}])=\{1,\,b_n,\,z,\,b_nz\}$ (the non-trivial central element of $W_{\alpha_n}=W[\B_{n-1}]$ is $b_nz$, which acts as $-1$ on $\mathrm{span}(e_1,\dots,e_{n-1})$). We first exclude the last three possibilities for $w_n$, so that $\psi(\sigma_n)=v$, and then show that $v=S$.
\par

If $w_n\in\{z,b_nz\}$, then $w_n(\alpha_1)=-\alpha_1$, so $\sigma_1\sigma_n=\sigma_n\sigma_1$ gives $A\,v=v\,B$. By Lemma~\ref{lem:A} with $(s,u)=(1,n)$, $\langle A,B,S,S'\rangle\cong F(A,B)\times F(S,S')$, and projecting onto the first factor gives $A=B$, which is false.
\par

Let $w_n\in\{1,b_n\}$. By Remark~\ref{rmk:mhat}, the only finite values of $\widehat m$ among $\Delta,\Delta',S,S'$ are $\widehat m_{\Delta,S}=\widehat m_{\Delta',S'}=4$, so $K[\{\Delta,\Delta',S,S'\}]=K[\{\Delta,S\}]*K[\{\Delta',S'\}]$ by Lemma~\ref{decompostion-artin}. Put $P=K[\{\Delta,S\}]$, the Artin group of type $\B_2$, and $v'=b_n\cdot v$. Applying $\psi$ to $\sigma_{n-1}\sigma_n\sigma_{n-1}\sigma_n=\sigma_n\sigma_{n-1}\sigma_n\sigma_{n-1}$ and moving $\iota(b_n)$ to the right gives
$$
\Delta\,v\,\Delta'\,v'=v\,\Delta'\,v'\,\Delta\quad\text{if }w_n=b_n,\qquad (\Delta v)^2=(v\Delta)^2\quad\text{if }w_n=1 .
$$
If $w_n=b_n$, the retraction onto $P$ that kills $\Delta'$ and $S'$ maps $v,v'$ to $S^{j_1},S^{j_2}$ with $j_1+j_2=e(v)=\pm1$, so $\Delta S^{\pm1}=S^{\pm1}\Delta$ in $P$. This fails in the dihedral quotient of order $8$.
\par

If $w_n=1$, then $K[\{\Delta,S,S'\}]=P*\langle S'\rangle$, and no element $S^i\Delta^{\pm1}S^j$ of $P$ is trivial (use the abelianisation of $P$). Suppose $v\notin\langle S\rangle$ and write $v=v_1\cdots v_q$ in reduced form in $P*\langle S'\rangle$, with syllables in $\langle S\rangle$ and $\langle S'\rangle$. If $q=1$, then $v={S'}^{k}$ with $k\neq0$, and the two sides of $(\Delta v)^2=(v\Delta)^2$ begin in different free factors. If $q\ge2$, the first syllable of $(\Delta v)^2$ is $\Delta v_1$ or $\Delta$, while that of $(v\Delta)^2$ is $v_1$, because the junction products $\Delta v_1$ and $v_q\Delta v_1$ are non-trivial when they occur. In either case, we get a contradiction. So $v=S^k$ with $k=e(v)=\pm1$. If $k=-1$, project to $P/\llangle(\Delta S)^2\rrangle=\langle x,y\mid y^2=1\rangle\cong\mathbb{Z}*\mathbb{Z}_2$ with $x=\Delta$, $y=\Delta S$. There $S^{-1}=yx$, and the relation becomes $(x\,yx)^2=(yx\,x)^2$, whose sides are reduced words beginning with $x$ and $y$ respectively, a contradiction. Hence $\psi(\sigma_n)=S=\sigma_n$, and $\psi$ fixes all generators of $VA[\B_n]$. This completes the proof.
\end{proof}

\begin{theorem}\label{thm:outer-spherical}
Let $\Gamma$ be one of $\B_n$ $(n\geq5)$, $\D_n$ $(n\geq5)$, $\E_6$, $\E_7$, $\E_8$. Then the homomorphism of Lemma~\ref{lem:graphaut}(3) is an isomorphism
$$
\mathrm{Out}(VA[\Gamma])\cong\mathbb{Z}_2\times\mathrm{Aut}(\Gamma).
$$
More explicitly:
\begin{enumerate}
\item $\mathrm{Out}(VA[\B_n])\cong\mathbb{Z}_2$, generated by the class of $\zeta_\Gamma$; here $\zeta_1=c_{\iota(z)}$ is inner.
\item $\mathrm{Out}(VA[\D_n])\cong\mathbb{Z}_2\times\mathbb{Z}_2$, generated by the classes of $\zeta_\Gamma$ and of $\widetilde\kappa$, where $\widetilde\kappa$ interchanges $\sigma_{n-1}\leftrightarrow\sigma_n$ and $\tau_{n-1}\leftrightarrow\tau_n$ and fixes the other generators. For $n$ odd, $[\widetilde\kappa]=[\zeta_1]$, while for $n$ even $\zeta_1$ is inner.
\item $\mathrm{Out}(VA[\E_6])\cong\mathbb{Z}_2\times\mathbb{Z}_2$, generated by the classes of $\zeta_\Gamma$ and of the graph automorphism $\widetilde\kappa_0$, and $[\widetilde\kappa_0]=[\zeta_1]$.
\item $\mathrm{Out}(VA[\E_7])\cong\mathrm{Out}(VA[\E_8])\cong\mathbb{Z}_2$, generated by the class of $\zeta_\Gamma$; here $\zeta_1=c_{\iota(w_0)}$ is inner.
\end{enumerate}
\end{theorem}

\begin{proof}
By Lemma~\ref{lem:graphaut}(3), it suffices to show that every $\psi\in\mathrm{Aut}(VA[\Gamma])$ is a product of an inner automorphism, a power of $\zeta_\Gamma$, a graph automorphism $\widetilde\kappa$ and a power of $\zeta_1$. By Lemma~\ref{lem:graphaut}(2), the latter is inner if $w_0=-1$, and is equal to $\widetilde\kappa_0$ modulo inner automorphisms if $w_0\neq-1$. The assertions about $\kappa_0$ in (1)--(4) follow from $w_0=-1$ for $\B_n$, for $\D_n$ with $n$ even, $\E_7$ and $\E_8$, from $w_0\neq-1$ for $\D_n$ with $n$ odd and $\E_6$, and from $\mathrm{Aut}(\B_n)=1$ (the two end vertices of $\B_n$ are distinguished by the label $4$).
\par

 By Corollary~\ref{rmk:injtsn}, $\psi\circ\iota=c_g\circ\iota\circ\eta_1$ with $g\in VA[\Gamma]$ and $\eta_1\in\mathrm{Aut}(W)$. By Proposition~\ref{proposition autW}, $\eta_1=c_v\circ\kappa\circ\eta$ with $v\in W$, $\kappa\in\mathrm{Aut}(\Gamma)$ and $\eta\in\{\mathrm{id},\theta,\theta',\theta\theta'\}$. Note that $\eta\in\{\mathrm{id},\theta\}$ for $\B_n$ with $n$ odd, $\eta\in\{\mathrm{id},\theta,\theta',\theta\theta'\}$ for $\B_n$ with $n$ even, $\eta\in\{\mathrm{id},\theta'\}$ for $\D_n$ with $n$ even and for $\E_8$, and $\eta=\mathrm{id}$ for $\D_n$ with $n$ odd, $\E_6$ and $\E_7$. If $\eta\neq\mathrm{id}$, then $\eta(w)=w\,z^{\chi(w)}$ with $z=w_0=-1$, where $\chi=m\circ\pi$, $\ell$, $\ell+m\circ\pi$ modulo $2$ for $\eta=\theta$, $\theta'$, $\theta\theta'$, respectively. Since $\iota\circ c_v\circ\kappa=c_{\iota(v)}\circ\widetilde\kappa\circ\iota$, the automorphism $\psi'=\widetilde\kappa^{-1}\circ c_{g\iota(v)}^{-1}\circ\psi$ satisfies $\psi'\circ\iota=\iota\circ\eta$. Replacing $\psi$ by $\psi'$, we may assume $\psi\circ\iota=\iota\circ\eta$. Fix $(s,t,u)$ as in Lemma~\ref{lem:table}, and put $\alpha=\alpha_s$.
\par

\emph{The case $\eta\neq\mathrm{id}$.} We verify the hypothesis of Lemma~\ref{lem:centraltwist}: given a root $\beta$, we take for $y$ a reflection $r_\gamma$ with $\gamma\perp\alpha$, $\gamma\perp\beta$ and $\chi(r_\gamma)=1$. For $\B_n$, every reflection has odd length, the reflections in the short roots $\sqrt2\,e_p$ have trivial underlying permutation, and those in the long roots $e_p\pm e_q$ have underlying permutation $(p\ q)$. Hence it suffices to take $\gamma$ short for $\chi\in\{\ell,\ \ell+m\circ\pi\}$ (for $\chi=\ell$ any reflection works), while $\gamma$ must be long for $\chi=m\circ\pi$. At most two of the indices $3,\dots,n$ occur in $\beta$ and $n-2\geq3$, so some $p\in\{3,\dots,n\}$ does not occur, and $\gamma=\sqrt2\,e_p$ works in the first case. In the second case, if two indices $3\le p<q\le n$ do not occur in $\beta$, put $\gamma=e_p-e_q$; otherwise $n=5$ and $\beta=\varepsilon_1e_p+\varepsilon_2e_q$ with $\{p,q\}\subseteq\{3,4,5\}$, and we put $\gamma=\varepsilon_1e_p-\varepsilon_2e_q$. For $\D_n$ with $n\ge6$ even and $\beta=\pm e_i\pm e_j$, choose $3\le p<q\le n$ with $p,q\notin\{i,j\}$, which is possible as $n-4\ge2$, and put $\gamma=e_p-e_q$. For $\E_8$, if $\beta=\pm\alpha$, then any $\gamma\in\Phi_\alpha$ works. Otherwise, replacing $\beta$ by $-\beta$ if necessary, $\langle\alpha,\beta\rangle\in\{0,-1\}$. By Lemma~\ref{lem:mhat-general}, there are $w\in W$ and $s',t'\in S$ with $w(\alpha)=\alpha_{s'}$ and $w(\beta)=\alpha_{t'}$. The vertices $s',t'$ together with their neighbours form at most $7$ of the $8$ vertices of $\E_8$, since only one vertex has degree three. Choose a vertex $r$ outside this set and put $\gamma=w^{-1}(\alpha_r)$. Thus, no $\psi$ with $\psi\circ\iota=\iota\circ\eta$ and $\eta\neq\mathrm{id}$ exists.
\par

\emph{The case $\eta=\mathrm{id}$.} Since $\sigma_s$ commutes with $\iota(W_\alpha)$, we get $y\cdot x_s=x_s$ for all $y\in W_\alpha$ and $w_s\in C_W(W_\alpha)$. By Lemmas~\ref{lem:table} and~\ref{lem:stab}, $x_s=f(\delta_\alpha,\delta_{-\alpha})$ for a reduced word $f$, and $w_s=r_s^{\,a}\,y$ with $a\in\{0,1\}$ and $y\in Z(W_\alpha)$. By Lemma~\ref{lem:910}, $e(f)=\pm1$. Let $V_u$ be the irreducible summand of $\alpha^\perp$ containing $\alpha_u$. By Lemma~\ref{lem:stab}(3), $y$ acts on $V_u$ by a sign, and $w_s(\alpha_u)=y(\alpha_u)$. Put $g=tust$; then $g(\alpha_s)=\alpha_u$ and $g(\alpha_u)=\alpha_s$ by a computation in the parabolic subgroup of type $\A_3$ generated by $s,t,u$, so by Lemma~\ref{lem:98} the sign is $+1$.
\par

For $\E_k$, $\Phi_\alpha$ is irreducible by Lemma~\ref{lem:table}, so $V_u=\alpha^\perp$ and $y=1$ by Lemma~\ref{lem:stab}(3) and $w_s\in\{1,r_s\}$.
\par

For $\B_n$ and $\D_n$, $\alpha^\perp=\mathbb{R}\beta_0\oplus V_u$ with $\beta_0=e_1+e_2$ and $V_u=\mathrm{span}(e_3,\dots,e_n)$; here $V_u$ is irreducible, being spanned by a root system of type $\B_{n-2}$ $(n-2\geq2)$, respectively $\D_{n-2}$ $(n-2\geq3$, with $\D_3=\A_3)$. So $y\in\{1,r_{\beta_0}\}$. The element $v_0=r_sr_{\beta_0}$ acts as $-1$ on $\mathrm{span}(e_1,e_2)$ and as $+1$ on $\mathrm{span}(e_3,\dots,e_n)$. As $st(e_1\pm e_2)=e_2\pm e_3$, the element $v_0'=st\,v_0\,ts$ acts as $-1$ on $\mathrm{span}(e_2,e_3)$ and as $+1$ on the other coordinates. So $v_0$ and $v_0'$ are distinct commuting involutions, and $v_0v_0'v_0=v_0'\neq v_0=v_0'v_0v_0'$. If $w_s\in\{r_{\beta_0},r_sr_{\beta_0}\}$, then $v_0\in\{w_s,r_sw_s\}$, contradicting Lemma~\ref{lem:Br}. Hence $w_s\in\{1,r_s\}$ again.
\par

In both cases, Lemma~\ref{lem:A2} gives $\psi(\sigma_s)=\delta_{c\alpha_s}^{\,\epsilon}$ with $c,\epsilon\in\{\pm1\}$. Let $s'$ be a vertex in the component of $s$ in $\Gamma_{\mathrm{odd}}$, and let $g'\in W$ with $g'(\alpha_s)=\alpha_{s'}$. Then $\sigma_{s'}=\iota(g')\sigma_s\iota(g')^{-1}$, so $\psi(\sigma_{s'})=\delta_{c\alpha_{s'}}^{\,\epsilon}$, and $\psi(\tau_{s'})=\tau_{s'}$ for all $s'\in S$. Put $\zeta=\zeta_1^{(1-c)/2}\zeta_\Gamma^{(1-\epsilon)/2}$ and $\psi_1=\zeta^{-1}\circ\psi$. Then $\psi_1\circ\iota=\iota$ and $\psi_1$ fixes $\sigma_{s'}$ for all $s'$ in the component of $s$ in $\Gamma_{\mathrm{odd}}$. If $\Gamma$ is simply laced, $\Gamma_{\mathrm{odd}}=\Gamma$ is connected, so $\psi_1=\mathrm{id}$. If $\Gamma=\B_n$, then $\psi_1$ fixes $\sigma_1,\dots,\sigma_{n-1}$, and $\psi_1=\mathrm{id}$ by Lemma~\ref{lem:Bshort}. In both cases $\psi=\zeta_1^{(1-c)/2}\zeta_\Gamma^{(1-\epsilon)/2}$, which completes the proof.
\end{proof}

As a consequence, we deduce the following result.

\begin{theorem}\label{thm:auto-spherical}
Let $\Gamma$ be one of $\B_n$ $(n\geq5)$, $\D_n$ $(n\geq5)$, $\E_6$, $\E_7$, $\E_8$. Then 
$$
\Aut(VA[\Gamma]) \cong \Inn(VA[\Gamma]) \rtimes \mathrm{Out}(VA[\Gamma])\cong  VA[\Gamma] \rtimes \big(\mathbb{Z}_2\times\mathrm{Aut}(\Gamma) \big).
$$
\end{theorem}

\begin{corollary}\label{corollary charVA}
Let $\Gamma$ be one of $\B_n$ $(n\geq5)$, $\D_n$ $(n\geq5)$, $\E_6$, $\E_7$, $\E_8$. Then $PVA[\Gamma]$ and $KVA[\Gamma]$ are characteristic subgroups of $VA[\Gamma]$.
\end{corollary}
\begin{proof}
Both subgroups are normal, so they are invariant under inner automorphisms. Moreover, $\pi_K\circ\zeta_\Gamma=\pi_K$ and $\pi_P\circ\zeta_\Gamma=\pi_P$, and, for $\kappa\in\Aut(\Gamma)$, $\pi_K\circ\tilde\kappa=\kappa\circ\pi_K$ and $\pi_P\circ\tilde\kappa=\kappa\circ\pi_P$ by Lemma~\ref{lem:graphaut}(1). Hence $\zeta_\Gamma$ and $\tilde\kappa$ preserve both kernels. The result follows from Theorem~\ref{thm:outer-spherical}, since every automorphism of $VA[\Gamma]$ is of the form $c_g\circ\zeta_\Gamma^{a}\circ\tilde\kappa$ with $g\in VA[\Gamma]$, $a\in\{0,1\}$ and $\kappa\in\Aut(\Gamma)$.
\end{proof}
\medskip

\section{Automorphisms of twisted virtual braid groups}\label{sec:TVB}

We begin by recalling the definition of twisted virtual braid groups \cite{MR4812005}.

\begin{definition}\label{defntvbn}
For each $n \ge 2$, the twisted virtual braid group $TVB_n$ is the group generated by the set 
$$\{\sigma_1, \ldots, \sigma_{n-1} \} \cup \{\rho_1, \ldots, \rho_{n-1} \} \cup  \{r_1, \ldots, r_n \}$$ 
and admitting the following defining relations:
    \begin{align}
        \sigma_i \sigma_j & = \sigma_j \sigma_i  & \text{ for } & |i-j| > 1, \label{TVB1}\\
        \sigma_i \sigma_{i+1} \sigma_i & = \sigma_{i+1} \sigma_i \sigma_{i+1} & \text{ for } & 1 \le i\le n-2, \label{TVB2}\\
        \rho_i^2 & = 1  & \text{ for } & 1\le i\le n-1, \label{TVB3}\\
        \rho_i \rho_j & = \rho_j \rho_i & \text{ for } & |i-j| > 1, \label{TVB4}\\
        \rho_i \rho_{i+1} \rho_i & = \rho_{i+1} \rho_i \rho_{i+1} & \text{ for } & 1 \le i \le n-2, \label{TVB5}\\
        \sigma_i \rho_j & =\rho_j \sigma_i &  \text{ for } & |i-j| >1, \label{TVB6}\\
        \rho_i \sigma_{i+1} \rho_i & = \rho_{i+1} \sigma_i \rho_{i+1} & \text{ for } & 1 \le i \le n-2, \label{TVB7}\\
        r_i^2 & = 1 & \text{ for } & 1 \le i \le n, \label{TVB8}\\  
        r_i r_j & = r_j r_i   & \text{ for } & 1 \le  i,j\le n, \label{TVB9} \\
        r_j \rho_i & = \rho_i r_j & \text{ for } & j\neq i, i+1, \label{TVB10}\\
        \sigma_ir_j & = r_j\sigma_i & \text{ for } & j\neq i, i+1, \label{TVB11}\\
        r_{i+1} \rho_i & = \rho_{i} r_i & \text{ for } & 1 \le i\le n-1, \label{TVB12} \\
        \rho_{i} \sigma_i \rho_{i} & = r_{i+1} r_i \sigma_{i} r_i r_{i+1} & \text{ for } &  1 \le i \le n-1. \label{TVB13}
    \end{align} 
  \end{definition}

\medskip

Consider the natural homomorphism $\varphi_{K} : TVB_n \to \TS_n$ given by
$$\sigma_i \mapsto 1, \quad \rho_i \mapsto s_i \quad \textrm{and} \quad r_j \mapsto  t_j$$
for all $1 \le i \le n-1$ and $1 \le j \le n$. We denote its kernel by $KTVB_n$. By abuse of notation, we also denote by $\varphi_K$ the composition of $\varphi_K$ with the standard isomorphism $\TS_n\cong W[\B_n]$.
\par

Similarly, we denote by $\iota$ both the homomorphism $W[\B_n]\to TVB_n$ given by $b_i\mapsto\rho_i$ for $i\le n-1$ and $b_n\mapsto r_n$, and the homomorphism $\TS_n\to TVB_n$ given by $s_i\mapsto\rho_i$ and $t_j\mapsto r_j$. Since $\varphi_K\circ\iota=\id$, we have $TVB_n=KTVB_n\rtimes\iota(\TS_n)$. In particular, $\iota$ is injective, so $\TS_n$ is isomorphic to the subgroup of $TVB_n$ generated by $\{\rho_1,\ldots,\rho_{n-1}\}\cup\{r_1,\ldots,r_n\}$. Recall also that $\TS_n\cong(\mathbb Z_2)^n\rtimes S_n$, where $(\mathbb Z_2)^n=\langle t_1,\ldots,t_n\rangle$ and $S_n$ permutes the indices of the $t_j$. Under the embedding $\Theta$ of Theorem~\ref{prop:tvbnvabn} below, this map $\iota$ corresponds to $\iota_W\colon W[\B_n]\to VA[\B_n]$. From Theorem~\ref{prop:tvbnvabn} onwards, $\iota$ denotes $\iota_W$. In this section, $r_j$ always denotes the bar on the $j$-th strand, and never a reflection of $W[\B_n]$.
\par

Consider the following elements of $\mathrm{TVB}_n$:

$$
\begin{aligned}
 &x_{i, i+1}=\sigma_i \quad \textrm{for} \quad 1 \le i \le n-1, \\
 & x_{i+1, i}=\rho_i \sigma_i \rho_i \quad \textrm{for} \quad 1 \le i \le n-1, \\
& x_{i, j}=\rho_{j-1} \rho_{j-2} \cdots \rho_{i+1} \sigma_{i} \rho_{i+1} \cdots \rho_{j-2} \rho_{j-1} \quad \textrm{for} \quad 1 \leq i < j \leq n, \\
& x_{j, i}=\rho_{j-1} \rho_{j-2} \cdots \rho_{i+1} \rho_i \sigma_i \rho_i \rho_{i+1} \cdots \rho_{j-2} \rho_{j-1} \quad \textrm{for} \quad 1 \leq i < j \leq n.
\end{aligned}
$$

\begin{proposition}[{\cite[Proposition 4.8]{MR4926128}}]\label{prop:BKNP}
The group $KTVB_n$ is generated by the set 
$$\{x_{ij} \mid 1 \leq i\neq j \leq n \} \cup \{x^{r_i}_{ij},\, x^{r_j}_{ij} \mid 1 \leq i< j \leq n\},$$ 
where $x^{r}=r\,x\,r$.
\end{proposition}

\begin{theorem}\label{prop:tvbnvabn}
For each $n\geq2$, there is an injective homomorphism $\Theta:TVB_n\to VA[\B_n]$ given by
$$
\Theta(\sigma_i)=\sigma_i, \qquad \Theta(\rho_i)=\tau_i \qquad \text{and} \qquad \Theta(r_j)=\iota(t_j)=\tau_j\tau_{j+1}\cdots\tau_{n-1}\tau_n\tau_{n-1}\cdots\tau_j
$$
for $1\le i\le n-1$ and $1\le j\le n$. Its image $U$ is the subgroup generated by $\{\sigma_1,\dots,\sigma_{n-1},\tau_1,\dots,\tau_n\}$, and is a retract of $VA[\B_n]$. More precisely, the quotient map $q:VA[\B_n]\to VA[\B_n]/\llangle\sigma_n\rrangle$ restricts to an isomorphism $U\to VA[\B_n]/\llangle\sigma_n\rrangle$, so that
$$
TVB_n \cong VA[\B_n]/\llangle \sigma_n\rrangle \quad \text{and}\quad VA[\B_n]=\llangle\sigma_n\rrangle\rtimes U.
$$
\end{theorem}

\begin{proof}
We first prove that $\Theta$ is well-defined. Recall that $\iota(w)\delta_\beta\iota(w)^{-1}=\delta_{w(\beta)}$. Relations \eqref{TVB3}--\eqref{TVB5}, \eqref{TVB8}--\eqref{TVB10} and \eqref{TVB12} become, after renaming $\rho_i\mapsto s_i$ and $r_j\mapsto t_j$, defining relations of $\TS_n$. Hence, they hold for the elements $\tau_i=\iota_W(b_i)$ and $\iota_W(t_j)$ by Remark~\ref{tsncongwbn}. Relations \eqref{TVB1} and \eqref{TVB2} are \eqref{VBA1} and \eqref{VBA2}. Relation \eqref{TVB6} is \eqref{VBM1}. Relation \eqref{TVB7} holds since both sides are mapped to $\delta_{s_i(\alpha_{i+1})}=\delta_{s_{i+1}(\alpha_i)}=\delta_{e_i-e_{i+2}}$. Relation \eqref{TVB11} holds since $t_j(\alpha_i)=\alpha_i$ for $j\neq i,i+1$. Relation \eqref{TVB13} holds since both sides are mapped to $\delta_{-\alpha_i}$, as $s_i(\alpha_i)=t_it_{i+1}(\alpha_i)=-\alpha_i$.

\par
Define $\Psi:VA[\B_n]\to TVB_n$ on generators by $\Psi(\sigma_i)=\sigma_i$ and $\Psi(\tau_i)=\rho_i$ for $i\leq n-1$, and $\Psi(\sigma_n)=1$, $\Psi(\tau_n)=r_n$. The Coxeter relations of type $\B_n$ among the $\Psi(\tau_i)$ hold in $\TS_n\cong W[\B_n]$. The Artin relations hold since the $\sigma_i$ satisfy the braid relations of type $\A_{n-1}$ and $\Psi(\sigma_n)=1$. Relation \eqref{VBM1} follows from \eqref{TVB6} and, for $j=n$, from \eqref{TVB11}. Relation \eqref{VBM2} is equivalent to \eqref{TVB7}, and \eqref{VBM3} is trivial. For \eqref{VBM4}, we must show that $\sigma_{n-1}$ commutes with $r_n\rho_{n-1}r_n=\rho_{n-1}r_{n-1}r_n$ (by \eqref{TVB12}). This follows from \eqref{TVB13} for $i=n-1$, which says that $\sigma_{n-1}$ commutes with $\rho_{n-1}r_nr_{n-1}$.

\par
By \eqref{TVB12}, $\rho_jr_{j+1}\rho_j=r_j$, so $\Psi(\iota(t_j))=r_j$. Hence, $\Psi\circ\Theta=\id_{TVB_n}$, and $\Theta$ is injective with image $U$. Since $\Psi(\sigma_n)=1$, $\Psi$ factors through $q$ as $\bar\Psi$. The composite $q\circ\Theta\circ\bar\Psi$ is the identity on the generators of $VA[\B_n]/\llangle\sigma_n\rrangle$, since $q(\iota(t_n))=q(\tau_n)$. Hence, $q|_U$ is an isomorphism with inverse $\Theta\circ\bar\Psi$. The endomorphism $\Theta\circ\Psi$ of $VA[\B_n]$ is a retraction onto $U$ with kernel $\llangle\sigma_n\rrangle$, which gives the semidirect product decomposition.
\end{proof}

\begin{corollary}\label{cor:WP}
For each $n\geq 2$, the twisted virtual braid group $TVB_n$ has a solvable word problem.
\end{corollary}
\begin{proof}
By \cite[Theorem 5.1]{MR4753773}, the virtual Artin group $VA[\Gamma]$ has a solvable word problem whenever $\Gamma$ is of spherical (or affine) type. By Theorem~\ref{prop:tvbnvabn}, $\Theta$ embeds $TVB_n$ as a finitely generated subgroup into $VA[\B_n]$, and hence $TVB_n$ has a solvable word problem.
\end{proof}

\begin{proposition}\label{prop:ktvbn}
The group $KTVB_n$ is an Artin group isomorphic to the standard parabolic subgroup of $KVA[\B_n]$ generated by the elements $\delta_\beta$, where $\beta$ runs over the long roots $\pm e_p \pm e_q$, $p\neq q$, with Coxeter matrix the restriction of $\widehat M$. In particular, $KTVB_n$ is torsion-free. Under the homomorphism $\Theta$, the generators of Proposition~\ref{prop:BKNP} correspond as follows:
$$x_{i,j} \mapsto \delta_{e_i-e_j}, \qquad x_{i,j}^{r_i} \mapsto \delta_{-e_i-e_j}, \qquad x_{i,j}^{r_j}\mapsto \delta_{e_i+e_j}.$$
Moreover, $\Theta(KTVB_n)=K_L:=K[\mathcal{L}_{\mathrm{long}}]$, where $\mathcal{L}_{\mathrm{long}}=\{\delta_\beta\mid\beta\text{ long}\}$, and $U=K_L\rtimes\iota(W[\B_n])$.
\end{proposition}

\begin{proof}
Since $\pi_K\circ\Theta=\varphi_K$ under the identification $\TS_n\cong W[\B_n]$, we have $\Theta(KTVB_n)=U\cap KVA[\B_n]$. Let $N=K[\mathcal{L}_{\mathrm{long}}]$, where $\mathcal{L}_{\mathrm{long}}=\{\delta_\beta\mid\beta \text{ long}\}$. Since the $W[\B_n]$-orbit of $\alpha_1$ is the set of long roots, every $\delta_\beta$ with $\beta$ long is of the form $\iota(w)\sigma_i\iota(w)^{-1}$, so $N\subseteq U$. The group $N$ contains $\sigma_1,\dots,\sigma_{n-1}$ and is normalised by $\iota(W[\B_n])$, which permutes $\mathcal{L}_{\mathrm{long}}$, and hence $N$ is normal in $U$ and $U=N\cdot\iota(W[\B_n])$. As $N\cap\iota(W[\B_n])\subseteq KVA[\B_n]\cap\iota(W[\B_n])=1$, we get $U=N\rtimes\iota(W[\B_n])$, and therefore $U\cap KVA[\B_n]=N$. By Lemma~\ref{lem:VDL-intersection}, $N$ is the Artin group on $\mathcal{L}_{\mathrm{long}}$ with Coxeter matrix the restriction of $\widehat M$, and it is torsion-free as a subgroup of the torsion-free group $KVA[\B_n]$ \cite[Corollary 6.5]{MR4753773}. The formulas for the generators follow from $x_{i,j}=\iota(w)\sigma_k\iota(w)^{-1}$ for suitable $w$ and $k$, together with $t_i(e_i-e_j)=-e_i-e_j$ and $t_j(e_i-e_j)=e_i+e_j$.
\end{proof}

\begin{proposition}\label{proposition cd KVABn}
The subgroup of $KTVB_n$ generated by $\{x_{i,j} \mid 1\leq i\neq j\leq n\}$ is canonically isomorphic to the kure virtual braid group $KVA[\A_{n-1}]$. Moreover,
$$
\mathrm{cd}(KTVB_n)=\mathrm{vcd}(TVB_n)=n-1.
$$
\end{proposition}

\begin{proof}
The values of $\widehat m$ on the roots $e_i-e_j$ computed in $\B_n$ (Remark~\ref{rmk:mhat}) coincide with those computed in $\A_{n-1}$, which gives the first assertion. Consequently,
$$
n-1=\mathrm{cd}(KVA[\A_{n-1}])\leq \mathrm{cd}(KTVB_n)\leq \mathrm{cd}(KVA[\B_n])=n,
$$
where both equalities follow from \cite[Corollary 6.5]{MR4753773}, applied to $\Gamma=\A_{n-1}$ and $\Gamma=\B_n$.
\par

It remains to show that $\mathrm{cd}(KTVB_n)\leq n-1$. By \cite[Theorem 6.3]{MR4753773}, the group $KVA[\B_n]$ satisfies the $K(\pi,1)$-conjecture. Hence so does its standard parabolic subgroup $KTVB_n$ \cite{MR2995171}. Therefore $\mathrm{cd}(KTVB_n)$ is the maximal cardinality of a spherical subset of its standard generators \cite{MR1368655}.
\par

Let $X$ be such a spherical subset. By Remark~\ref{rmk:mhat}, two long roots $\beta,\gamma$ with $\widehat m_{\beta,\gamma}=2$ have disjoint sets of indices, and if $\widehat m_{\beta,\gamma}=3$, then they share exactly one index. Let $\beta\in X$. Since $\beta$ involves only two indices, any three neighbours of $\beta$ in $X$ include two that share an index of $\beta$. These two do not commute. On the other hand, any two neighbours of a vertex in a spherical Coxeter graph commute. Hence every vertex of $X$ has at most two neighbours. Since $X$ is spherical, each connected component of $X$ is of type $\A_k$ for some $k$. Such a component involves exactly $k+1$ indices, and distinct components involve disjoint sets of indices. Since there are only $n$ indices, $|X|\leq n-1$. The set $\{\delta_{\alpha_1},\dots,\delta_{\alpha_{n-1}}\}$ attains this bound, so $\mathrm{cd}(KTVB_n)=n-1$. Finally, $KTVB_n$ is torsion-free and has finite index in $TVB_n$. Hence $\mathrm{vcd}(TVB_n)=\mathrm{cd}(KTVB_n)=n-1$.
\end{proof}

Consider the following automorphisms of the twisted virtual braid group.

\begin{enumerate}
    \item $\zeta_1:TVB_n \to TVB_n$ defined by $\zeta_1(\sigma_i)=\rho_i\sigma_i\rho_i$,  $\zeta_1(\rho_i)=\rho_i$ for $1 \le i \le n-1$ and $\zeta_1(r_j)=r_j$ for $1 \le j \le n$.
        \item $\zeta_2:TVB_n \to TVB_n$ defined by $\zeta_2(\sigma_i)=\sigma_i^{-1}$, $\zeta_2(\rho_i)=\rho_i$ for $1 \le i \le n-1$ and $\zeta_2(r_j)=r_j$ for $1 \le j \le n$.
        \end{enumerate}

These are the restrictions to $U\cong TVB_n$ of the automorphisms of $VA[\B_n]$ with the same names, which preserve $U$. Let $\omega=r_1r_2\cdots r_n=\Theta^{-1}(\iota(z))$. Then $\omega$ is central in $\iota(\TS_n)$, and by \eqref{TVB11} and \eqref{TVB13},
$$\omega\,\sigma_i\,\omega^{-1}=r_ir_{i+1}\sigma_ir_{i+1}r_i=\rho_i\sigma_i\rho_i.$$
Hence, $\zeta_1=c_{\omega}$ is \emph{inner}. Geometrically, conjugation by $\omega$ corresponds to placing a bar on every strand at the top and at the bottom of the braid, and sliding these bars through the braid by the twisted moves converts every classical crossing $\sigma_i$ into a braid equivalent to $\rho_i\sigma_i\rho_i$. In contrast, $\zeta_2$ is not inner, since the homomorphism $f:TVB_n\to\mathbb{Z}$ with $f(\sigma_i)=1$ and $f(\rho_i)=f(r_j)=0$ satisfies $f\circ\zeta_2=-f$. Geometrically, $\zeta_2$ is the mirror image that switches all classical crossings.

\begin{theorem}\label{thm:TVBn-outer}
For each $n\geq 5$, the outer automorphism group of the twisted virtual braid group $TVB_n$ is isomorphic to $\mathbb Z_2$ and is generated by the class of $\zeta_2$.
\end{theorem}

\begin{proof}
We identify $TVB_n$ with $U=K_L\rtimes\iota(W[\B_n])$, where $K_L=K[\mathcal{L}_{\mathrm{long}}]$ (Theorem~\ref{prop:tvbnvabn} and Proposition~\ref{prop:ktvbn}). Let $X$ be the set of long roots. Then $X$ is $W[\B_n]$-invariant, it contains $\alpha_1,\dots,\alpha_{n-1}$, $K_L=K[\mathcal{X}]$ is torsion-free, and $U=G_X$ in the notation of Section~\ref{sec:VAAA}. We write $W=W[\B_n]$ and follow the proof of Theorem~\ref{thm:outer-spherical} for $\Gamma=\B_n$, with $(s,t,u)=(1,2,3)$ and $\alpha=\alpha_1$; note that $\alpha_1,\alpha_2,\alpha_3$ and all roots $w(\alpha_i)$ $(w\in W$, $i\le n-1)$ are long.
\par

Let $\psi\in\Aut(U)$. The homomorphism $\psi\circ\iota:W\to K_L\rtimes W$ is injective, so by Corollary~\ref{rmk:injtsn}, applied with $X$, we have $\psi\circ\iota=c_g\circ\iota\circ\eta_1$ with $g\in K_L$ and $\eta_1\in\Aut(W)$. By Proposition~\ref{proposition autW}, $\eta_1=c_v\circ\eta$ with $v\in W$ and $\eta\in\{\id,\theta,\theta',\theta\theta'\}$ (the last two only for $n$ even). Since $\iota\circ c_v=c_{\iota(v)}\circ\iota$ and $g\iota(v)\in U$, after replacing $\psi$ by $c_{g\iota(v)}^{-1}\circ\psi$ we may assume that $\psi\circ\iota=\iota\circ\eta$. For $1\le i\le n-1$ write $\psi(\sigma_i)=x_i\,\iota(w_i)$ with $x_i\in K_L$ and $w_i=\pi_K(\psi(\sigma_i))$.
\par

\emph{The case $\eta\neq\id$.} In the proof of Theorem~\ref{thm:outer-spherical} for $\B_n$ it is shown that, for every root $\beta$, there is an involution $y\in W_{\alpha_1}$ with $y(\beta)=\beta$ and $\chi(y)=1$; this is a statement about $W$ only. Hence Lemma~\ref{lem:centraltwist}, applied to $G_X=U$ and $s=1$, shows that this case does not occur.
\par

\emph{The case $\eta=\id$.} The abelianisation of $U$ is generated by the classes of $\sigma_1,\dots,\sigma_{n-1}$ and $\tau_1,\dots,\tau_n$. The classes $[\tau_i]$ have order at most $2$, and $[\sigma_i]=[\sigma_1]$ for all $i$, since $\sigma_{i+1}=\iota(b_ib_{i+1})\,\sigma_i\,\iota(b_ib_{i+1})^{-1}$ by \eqref{VBM2}. The restriction to $U$ of the homomorphism $f:VA[\B_n]\to\mathbb{Z}$, $\sigma_i\mapsto1$, $\tau_i\mapsto0$, maps $\sigma_1$ to $1$. Hence the torsion-free quotient of the abelianisation of $U$ is infinite cyclic, generated by the class of $\sigma_1$, and every $\delta_\beta$ with $\beta$ long, being conjugate to $\sigma_1$ by an element of $\iota(W)\subseteq U$, has the same class. Since $\sigma_1$ commutes with $\iota(W_{\alpha})$, Lemmas~\ref{lem:table} and~\ref{lem:stab} give $x_1=f_1(A,B)$ for a reduced word $f_1\in F(a,b)$, where $A=\delta_{\alpha_1}$ and $B=\delta_{-\alpha_1}$, and $w_1\in C_W(W_\alpha)$. The automorphism of the torsion-free quotient of the abelianisation induced by $\psi$ maps $[\sigma_1]$ to $e(f_1)[\sigma_1]$, because $[\iota(w_1)]$ is a torsion class. Hence $e(f_1)=\pm1$. The remaining arguments in the case $\eta=\id$ of the proof of Theorem~\ref{thm:outer-spherical} for $\B_n$ use only Lemmas~\ref{lem:stab}, \ref{lem:Br}, \ref{lem:98} and~\ref{lem:A2}, which hold for $\psi\in\Aut(G_X)$ and $s=1$ since $\alpha_1\in X$, together with computations in $W$. They give $\psi(\sigma_1)=\delta^{\epsilon}_{c\alpha_1}$ with $c,\epsilon\in\{\pm1\}$, and hence, by conjugating with elements of $\iota(W)$, $\psi(\sigma_i)=\delta^{\epsilon}_{c\alpha_i}$ for $1\le i\le n-1$. Moreover $\psi(\tau_i)=\tau_i$ for $1\le i\le n$. Since $U$ is generated by $\sigma_1,\dots,\sigma_{n-1},\tau_1,\dots,\tau_n$ (Theorem~\ref{prop:tvbnvabn}), $\psi$ is the restriction to $U$ of $\zeta_1^{(1-c)/2}\zeta_2^{(1-\epsilon)/2}$, where $\zeta_1,\zeta_2\in\Aut(VA[\B_n])$ are the automorphisms of Remark~\ref{rmk:autbn}, both of which preserve $U$.
\par

Finally, as observed before the theorem, $\zeta_1|_U$ is inner and $\zeta_2|_U$ is not inner. As $\zeta_2$ is an involution commuting with $\zeta_1$, it follows that $\Out(U)\cong\mathbb{Z}_2$, generated by the class of $\zeta_2|_U$, which corresponds to $\zeta_2\in\Aut(TVB_n)$.
\end{proof}

Next, we determine the abelianisation of $TVB_n$.

\begin{proposition}
Let $n,m\geq2$. Then $H_1(TVB_n; \mathbb{Z})\cong\mathbb{Z}\oplus\mathbb{Z}_2\oplus\mathbb{Z}_2$. Consequently, $TVB_n$ is isomorphic neither to $VB_m$ nor to $VA[\B_m]$. Furthermore, $TVB_n\cong TVB_m$ if and only if $n=m$.
\end{proposition}

\begin{proof}
In the abelianisation of $TVB_n$, relations \eqref{TVB2} identify all classes $[\sigma_i]$, \eqref{TVB5} identifies all $[\rho_i]$, \eqref{TVB12} identifies all $[r_j]$, \eqref{TVB3} and \eqref{TVB8} give $2[\rho_1]=2[r_1]=0$, \eqref{TVB13} gives $2[\rho_i]=2[r_i]+2[r_{i+1}]$, which already holds, and the remaining relations become trivial. Hence $H_1(TVB_n; \mathbb{Z})$ is generated by $[\sigma_1],[\rho_1],[r_1]$ subject only to $2[\rho_1]=2[r_1]=0$. Since $VB_m=VA[\A_{m-1}]$, the same computation applied to Definition~\ref{def_virtual_artin_group} gives $H_1(VB_m; \mathbb{Z})\cong\mathbb Z\oplus\mathbb Z_2$. Further, by Lemma \ref{lem:910}, we have $H_1(VA[\B_m]; \mathbb{Z})\cong\mathbb{Z}^2\oplus\mathbb{Z}_2\oplus\mathbb{Z}_2.$ The groups $H_1(TVB_n; \mathbb{Z})$ and $H_1(VB_m; \mathbb{Z})$ have torsion subgroups of different orders, and $H_1(TVB_n; \mathbb{Z})$ and $H_1(VA[\B_m]; \mathbb{Z})$ have different free ranks. Hence, $TVB_n\not\cong VB_m$ and $TVB_n\not\cong VA[\B_m]$. 
Since $TVB_n\cong KTVB_n\rtimes W[\B_n]$ and $KTVB_n$ is torsion-free, every finite subgroup of $TVB_n$ embeds in $W[\B_n]$. Hence, the maximal order of a finite subgroup of $TVB_n$ is $2^n\,n!$, which determines $n$. Thus, $TVB_n\cong TVB_m$ implies that $n=m$.
\end{proof}
\medskip

Recall that the centre of $VA[\Gamma]$ is trivial for every Coxeter graph $\Gamma$ \cite[Corollary 3.4]{MR4753773}. Since $TVB_n$ is not presented as a virtual Artin group, this result does not apply directly, and we prove the analogous statement for twisted virtual braid groups.

\begin{proposition}\label{prop:centre}
For each $n\geq2$, the centre of $TVB_n$ is trivial.
\end{proposition}
\begin{proof}
Identify $TVB_n$ with $U=K_L\rtimes\iota(W[\B_n])$ (Theorem~\ref{prop:tvbnvabn} and Proposition~\ref{prop:ktvbn}). Let $g=k\,\iota(w)$ be central, with $k\in K_L$ and $w\in W[\B_n]$. Then $w=\pi_K(g)$ is central in $W[\B_n]$, that is, $w\in\{1,z\}$. For every $s\in\{b_1,\dots,b_n\}$, the relation $\iota(s)g\iota(s)=g$ gives $(s\cdot k)\,\iota(sws)=k\,\iota(w)$, and hence $s\cdot k=k$. Thus, $k$ is fixed by all of $W[\B_n]$, and $k=1$ by Corollary~\ref{corollary fix W}. Now $g=\iota(w)$ commutes with $\sigma_1=\delta_{\alpha_1}$, so $w(\alpha_1)=\alpha_1$. Since $z(\alpha_1)=-\alpha_1$, we get $w=1$.
\end{proof}

\begin{corollary}\label{cor:Aut}
For each $n\geq5$, $\Aut(TVB_n)\cong TVB_n\rtimes\mathbb{Z}_2$, where the generator of $\mathbb{Z}_2$ acts by $\zeta_2$. Moreover, $KTVB_n$ and $TVB_n\cap PVA[\B_n]$ are characteristic subgroups of $TVB_n$.
\end{corollary}

\begin{proof}
The involution $\zeta_2$ is not inner, so $\langle\zeta_2\rangle\cap\Inn(TVB_n)=1$. By Proposition~\ref{prop:centre}, $Z(TVB_n)$  is trivial. Hence, by Theorem ~\ref{thm:TVBn-outer}, we obtain $\Aut(TVB_n)=TVB_n\rtimes\langle\zeta_2\rangle$. The last assertion follows as in Corollary~\ref{corollary charVA}, since $\pi_K\circ\zeta_2=\pi_K$ and $\pi_P\circ\zeta_2=\pi_P$ on $TVB_n$.
\end{proof}
\medskip

\section*{Declarations}

\noindent\textbf{Acknowledgements.} PK thanks BIMSA for the institute postdoctoral fellowship. MS acknowledges support from the ARG MATRICS grant (No. ANRF/ARGM/2025/000406/MTR). The authors thank Komal Negi for her interest in the work.
\bigskip

\noindent\textbf{AI Declaration.}  
In the preparation of this manuscript, the authors used LLM-based tools for language refinement and assistance in identifying potential inconsistencies in the exposition. All mathematical results and proofs were developed by the authors and independently verified. The authors have carefully reviewed the manuscript and assume full responsibility for its content.
\bigskip

\noindent\textbf{Authors' Contributions.} Both the authors have contributed equally.
\bigskip

\noindent\textbf{Competing Interests.} There are no competing interests.

\bigskip


\medskip
\begin{thebibliography}{99}

\bibitem{MR4926128} V. G. Bardakov, T. A. Kozlovskaya, K. Negi, and M. Prabhakar, {\it Twisted virtual braid group}, J. Knot Theory Ramifications 34 (2025), no. 9, Paper No. 2550028, 21 pp.

\bibitem{MR4117062} P. Bellingeri and L. Paris, {\it Virtual braids and permutations}, Ann. Inst. Fourier (Grenoble) 70 (2020), no.~3, 1341--1362. 

\bibitem{MR4753773} P. Bellingeri, L. Paris, and A.-L. Thiel, {\it Virtual Artin groups}, Proc. Lond. Math. Soc. (3) 126 (2023), no.~1, 192--215.

\bibitem{MR1890629} N. Bourbaki, {\it Lie groups and Lie algebras. Chapters 4--6}, translated from the 1968 French original by Andrew Pressley, Elements of Mathematics (Berlin), Springer-Verlag, Berlin, 2002.

\bibitem{MR2443243} M.~O. Bourgoin, {\it Twisted link theory}, Algebr. Geom. Topol. 8 (2008), no.~3, 1249--1279. 

\bibitem{MR1368655} R. Charney and M. W. Davis, {\it Finite $K(\pi,1)$s for Artin groups}, in: Prospects in topology (Princeton, NJ, 1994), Ann. of Math. Stud. 138, Princeton Univ. Press, Princeton, NJ, 1995, 110--124. 

\bibitem{MR1839284} J. Crisp and L. Paris, {\it The solution to a conjecture of Tits on the subgroup generated by the squares of the generators of an Artin group}, Invent. Math. 145 (2001), no.~1, 19--36. 


\bibitem{MR0647210} V. V. Deodhar, {\it On the root system of a Coxeter group}, Comm. Algebra 10 (1982), no.~6, 611--630. 

\bibitem{DKNS} N. K. Dhanwani, P. Kumar, T. K. Naik, and M. Singh, {\it Linear representations, crystallographic quotients, and twisted conjugacy of virtual Artin groups}, arXiv:2409.10270 (2024).


\bibitem{thesis} W. N. Franzsen, {\it Automorphisms of Coxeter groups}, Ph.D. thesis, School of Mathematics and Statistics, University of Sydney, 2001.

\bibitem{GGP} J. G\'alvez Mateos, F. Gavazzi, and L. Paris, {\it Parabolic subgroups and word problem in virtual Artin groups},  arXiv:2602.23819 (2026).

\bibitem{MR5059913} F. Gavazzi, {\it On decomposability of virtual Artin groups}, J. Algebra 700 (2026), 27--68. 

\bibitem{GM} F. Gavazzi and A. Martin, {\it A Deligne complex for virtual Artin groups}, preprint, arXiv:2607.24367 (2026).

\bibitem{MR2995171} E. Godelle and L. Paris, {\it $K(\pi,1)$ and word problems for infinite type Artin--Tits groups, and applications to virtual braid groups}, Math. Z. 272 (2012), no.~3-4, 1339--1364. 

\bibitem{MR1066460} J. E. Humphreys, {\it Reflection groups and Coxeter groups}, Cambridge Stud. Adv. Math. 29, Cambridge University Press, Cambridge, 1990. 

\bibitem{MR2351010} S. Kamada, {\it Braid presentation of virtual knots and welded knots}, Osaka J. Math. 44 (2007), no.~2, 441--458. 

\bibitem{MR1721925} L. H. Kauffman, {\it Virtual knot theory}, European J. Combin. 20 (1999), no.~7, 663--690. 

\bibitem{VDL} H. van der Lek, {\it The homotopy type of complex hyperplane complements}, Ph.D. thesis, Katholieke Universiteit Nijmegen, 1983. 

\bibitem{MR4812005} K. Negi, M. Prabhakar, and S. Kamada, {\it Twisted virtual braids and twisted links}, Osaka J. Math. 61 (2024), no.~4, 569--590. 

\bibitem{MR1466966} J.-P. Serre, {\it Galois cohomology}, translated from the French by Patrick Ion, Springer-Verlag, Berlin, 1997, x+210 pp.

\bibitem{MR0607504} J.-P. Serre, {\it Trees}, translated from the French by John Stillwell, Springer-Verlag, Berlin--New York, 1980. 

\end{thebibliography}
\end{document}